\documentclass[11pt,a4paper]{article}
\usepackage{iftex}
\ifPDFTeX
  \usepackage[T1]{fontenc}
  \usepackage{lmodern}
\fi
\usepackage[margin=27mm]{geometry}
\usepackage{amsmath,amsthm,amssymb}
\usepackage{booktabs,enumitem,microtype}
\usepackage[hidelinks]{hyperref}

\newtheorem{theorem}{Theorem}[section]
\newtheorem{lemma}[theorem]{Lemma}
\newtheorem{proposition}[theorem]{Proposition}
\newtheorem{corollary}[theorem]{Corollary}
\newtheorem{conjecture}[theorem]{Conjecture}
\theoremstyle{definition}
\newtheorem{problem}[theorem]{Problem}
\theoremstyle{remark}
\newtheorem{remark}[theorem]{Remark}
\numberwithin{equation}{section}
\newcommand{\ceil}[1]{\left\lceil #1\right\rceil}
\newcommand{\floor}[1]{\left\lfloor #1\right\rfloor}
\newcommand{\ones}{\mathbf{1}}

\newcommand{\Z}{\mathbb Z}
\newcommand{\cN}{\mathcal N}
\newcommand{\II}{\mathrm I}
\newcommand{\LI}{\mathrm{LI}}
\newcommand{\doi}[1]{\href{https://doi.org/#1}{\nolinkurl{#1}}}
\DeclareMathOperator{\diam}{diam}
\setlist{itemsep=2pt,topsep=4pt}
\allowdisplaybreaks[1]
\title{Hypergraph Transversals, Finite Geometry,\\and Total Domination}
\author{Erfang Shan\thanks{Email: \href{mailto:efshan@shu.edu.cn}{\nolinkurl{efshan@shu.edu.cn}}}\\[0.35em]
  \normalsize Department of Mathematics, Shanghai University}
\date{}
\hypersetup{
  pdftitle={Hypergraph Transversals, Finite Geometry, and Total Domination},
  pdfkeywords={Tuza constants, hypergraph transversals, finite geometry, total domination, matching number},
  pdfauthor={Erfang Shan}
}

\begin{document}
\maketitle

\begin{abstract}\normalsize
We study the transversal number $\tau$ of a hypergraph with $n$
vertices and $m$ edges. For intersecting hypergraphs of minimum
edge size at least five we prove $44\tau\le9n+7m$ and classify the
three nonempty equality cases. We determine the maximum of
$\tau/(n+m)$ for intersecting $r$-uniform hypergraphs through $r=10$,
and for every $r$ under a maximum degree bound $D\le4$.
We identify the limiting
coefficient for each fixed $D\ge2$ by a fractional set cover problem.
For intersecting families of minimum edge size at least $r$,
we also prove $2r\tau\le3n$
if $D\le3$ and $7r\tau\le12n$ if $D\le4$, with all equality cases.
As $\min\{r,D\}$ tends to infinity the maximum of $\tau/(n+m)$ is asymptotic to
$(\log\min\{r,D\})/r$.

For linear intersecting hypergraphs we prove the sharp bound
$(r+1)\tau\le n+m$ when $2m\le3r+8$ or $8\tau\le5r+14$ and determine
equality. We treat all $r\le8$ without these restrictions.
The estimate $\tau\le(1+o(1))rm/(r+m-1)$ proves the asymptotic
form of V\'azquez-\'Avila's conjecture and yields the sharp
bound for $m\le(2-\epsilon)r$ when $0<\epsilon<2$ is fixed and $r$
is sufficiently large. At any limiting density $m/n\to\rho\in[0,1]$,
the sharp leading terms for $\tau/(n+m)$ are $(\log r)/((1+\rho)r)$
under linearity alone or pairwise intersection alone and $1/((1+\rho)r)$ under both
linearity and pairwise intersection. In the latter class we determine all possible limits
of $m/r$ when $r\tau/(n+m)\to1$. They are the nonnegative
integers and $+\infty$. We also study finite
projective spaces and hypergraphs of matching number two. For
connected bipartite graphs of minimum degree at least five and
diameter at most three we prove $\gamma_t(G)\le4|V(G)|/11$
and characterize equality.

\smallskip
\noindent\textbf{Key words.}
Hypergraph transversal, intersecting hypergraph, Tuza constant,
matching number, finite projective plane, total domination.

\smallskip
\noindent\textbf{2020 Mathematics Subject Classification.}
05C65, 05C69, 05B05, 05B25, 05D05, 05C15.
\end{abstract}

\clearpage
\begingroup
\setcounter{tocdepth}{2}
\small
\tableofcontents
\endgroup
\clearpage
\section{Introduction}

The transversal number \(\tau\) of a hypergraph is the smallest
number of vertices needed to meet every edge. Chv\'atal and
McDiarmid~\cite{CM1992} proved an upper bound in terms of the number
of vertices \(n\) and the number of edges \(m\). Alon~\cite{Alon1990}
determined the leading term of the best coefficient in
\(\tau\le c(n+m)\) at large uniformity. For \(5\)-uniform
hypergraphs, Thomass\'e and Yeo~\cite{TY2007} conjectured that
\(\tau\le4n/11\) when \(m=n\). The Henning--Yeo conjecture
asks for \(44\tau\le9n+7m\) throughout the range of \(m/n\).
Dorfling and Henning~\cite{DH2015} established the general bound
\(44\tau\le10n+7m\).

In an intersecting hypergraph every edge is a transversal.
The problem of Erd\H{o}s and Lov\'asz~\cite{EL1975} asks for the
fewest edges of an intersecting \(r\)-uniform hypergraph with
\(\tau=r\). Kahn~\cite{Kahn1994} established linear growth for this
minimum, and Bar\'at~\cite{Barat2021} found its exact value at \(r=5\).
Bu\'ci\'c, Jain, and Sivashankar~\cite{BJS2026} imposed a further
bound on the number of vertices, and Cambie et al.~\cite{CKLLT2026}
studied maximum order under constraints on intersecting families.
We ask how large \(\tau\) can be across the range of \((n,m)\),
and how the restrictions of intersection and linearity determine
the sharp constants and their extremal structures.

Section~\ref{sec:main} proves the conjectured Henning--Yeo inequality
for intersecting hypergraphs with all edge sizes at least five.
Among the nonempty equality examples, the eleven-point biplane
has \(m/n=1\) and exactly two hypergraphs have \(m/n=3/5\). Together they force both coefficients.
The proof uses a deletion that preserves the inequality and counts
incidence rectangles in the remaining hypergraph or its edge
complements. Reversing the deletions and counting extensions of
small subsets in the complements forces the biplane parameters and
the design. The same section gives the sharp regular bounds and
the equality cases for minimum edge sizes below five.

Section~\ref{sec:general-r} determines the exact coefficients of
$\tau\le C(n+m)$ for minimum edge sizes five through ten.
We first treat eight directly. For the common proof we either delete
two maximum-degree vertices meeting disjoint sets of edges or use
the fractional matching bound of F\"uredi~\cite{Furedi1981} on their
incidence sets. The resulting recurrence combines local covering,
rank and degree estimates. The doubled designs also give
$c_8\ge1/7$ and $c_{10}\ge4/33$ without any intersection assumption.
The same section
shows that, for each fixed uniformity, the entire set of admissible
nonnegative pairs \((a,b)\) in \(\tau\le an+bm\) is cut out by
finitely many rational inequalities. The proof reduces a family
to one in which deleting any edge lowers the transversal number,
then applies a set-pairs inequality to bound its size.
Two further questions arise when $r$ is allowed to vary. How does
a bound on the vertex degrees change the largest possible value of
$\tau/(n+m)$? How much smaller can this maximum become if any two
edges must meet in exactly one vertex?

\paragraph{Degree restrictions.}
Write $c^{\II}_{r,D}$ for the optimum over intersecting $r$-uniform
hypergraphs of maximum degree at most $D$.
Theorems~\ref{thm:degree} and~\ref{thm:four} determine it for all
$r$ when $D\le4$. In particular,
\[
 c^{\II}_{r,3}=\frac{3}{2r+6}\quad(r\ge5),\qquad
 c^{\II}_{r,4}=\frac{3}{\lceil7r/4\rceil+7+e_r}\quad(r\ge8),
\]
where $e_r$ is the indicator of $r\equiv1\pmod4$.
The first value is attained on six edge labels. The second comes
from complements of Fano lines on seven labels. Counting incidences
with these lines explains the extra vertex in one residue class.
For every fixed $D\ge2$, Theorem~\ref{thm:gap} expresses the limit
of $r c^{\II}_{r,D}$ as the supremum of a ratio of integral and
fractional cover numbers. The same theorem determines the leading
term when $D$ and $r$ grow together.

\paragraph{Linear intersection.}
The optimum for intersecting $r$-uniform hypergraphs is asymptotic
to $(\log r)/r$. Under linear intersection it is asymptotic to $1/r$.
Section~\ref{sec:geometry} studies the inequality conjectured by
V\'azquez-\'Avila~\cite[Conjecture~1.1]{Vazquez2026}
\begin{equation}\label{eq:target}
 (r+1)\tau\le n+m .
\end{equation}
Theorem~\ref{thm:sparse} proves it for every $r$ if either
$2m\le3r+8$ or $8\tau\le5r+14$ and classifies equality in both
ranges. An ingredient is the estimate $4\tau\le m+r+3$ in the
first range, obtained from a maximum matching of triples of edge
labels. For the unrestricted edge count, Theorem~\ref{thm:profile}
gives $\tau\le(1+o(1))rm/(r+m-1)$ by colouring copies of dual edges.
When $m/r$ is bounded, Theorem~\ref{thm:separation} and
Corollary~\ref{cor:stability} show that a sequence of
counterexamples to \eqref{eq:target} with $r\to\infty$ can have a limiting ratio only
at an integer $j\ge2$. Along such a sequence almost all pairs of
edge labels must lie in dual blocks of size $j+1$.

There are two natural ways to measure the number of edges.
Theorems~\ref{thm:asymptotic} and~\ref{thm:plane-density}
show that prescribing a limiting ratio $m/n\to\rho\in[0,1]$
multiplies both leading coefficients by $1/(1+\rho)$. The two
bounds are attained along sequences in which all vertex degrees
are asymptotic to their mean, even at exact rational densities
$\rho>0$. If only linearity is imposed and disjoint edges are
allowed, the same density calculation as for intersecting families
gives the sharp leading term $(\log r)/((1+\rho)r)$ for every
fixed $\rho\ge0$. Both restrictions together are responsible for
the change of order.

Theorem~\ref{thm:reg-switch} gives exactly $d$-regular examples
under either condition alone with $r\tau/n\sim\log d$ whenever
$\log d=\Theta(\log r)$. In the linear construction we may also
prescribe an arbitrarily large lower bound on incidence girth.
At $d=r$ the two constructions yield the corresponding sharp
asymptotics for total domination in regular bipartite graphs
of diameter three or of large girth
(Corollary~\ref{cor:bothsides}).

Among linear intersecting families with
$r\tau/(n+m)\to1$, the possible limits of $m/r$ are exactly the
nonnegative integers and $+\infty$ (Theorem~\ref{thm:spectrum}).

\paragraph{Relation to the first version.}
The first version treated the intersecting coefficients through
$r=7$, proved \eqref{eq:target} for $r\le7$ and for $m\le r+1$,
and obtained the two leading terms above. Fong~\cite{Fong2026}
subsequently resolved the case $r=8$ of Problem~8.3 of that version.
The present version includes a unified proof through eight and
settles equality in that case. The results on bounded degree, the
larger exact ranges, the estimate in terms of $m$ and the stability
conclusion are proved in detail here. The proofs of the intersecting
coefficients at eight, nine and ten include all local counting
arguments and the integer recurrence.

\paragraph{Geometric and graph applications.}

The case \(m=n\) provides a link to finite geometry. For linear
intersecting \(r\)-uniform hypergraphs with at least one edge and
\(r\ge3\), the incidence identities force the full point--line
structure of a projective plane. The proof gives a direct
derivation of this case of the de Bruijn--Erd\H{o}s incidence
theorem. Section~\ref{sec:graphs} applies these bounds to total
domination. Equality in the symmetric bounds for minimum edge sizes
six through ten forces $m<n$, which makes the corresponding graph
bounds strict under the component hypothesis on open neighborhoods.
Section~\ref{sec:remaining} extends the deletion method to matching
number two. At maximum degree four we reduce a possible violation
of $44\tau\le9n+7m$ to four parameter triples. This gives bounds
for both regular classes beyond the intersecting case.

\section{Preliminaries and related results}\label{sec:prelim}

All hypergraphs are finite and have nonempty edges. Unless specified
otherwise, they are simple, so distinct edges have different vertex
sets. Isolated vertices are allowed. A hypergraph is nonempty if it
has at least one edge. Write \(H=(V,E)\), \(n=n(H)=|V|\), and
\(m=m(H)=|E|\). A set \(T\subseteq V\) meeting every edge is a
\emph{transversal}, and \(\tau(H)\) denotes its minimum size. The
degree of a vertex is the number of edges containing it. We write
\(d_H(v)\) for the degree and \(\Delta(H)\) for the maximum degree.
If every vertex has degree \(d\), the hypergraph is \(d\)-regular.
The matching number \(\nu(H)\) is the maximum size of a family of
pairwise disjoint edges. An \(r\)-uniform hypergraph has edges of size
\(r\). It is intersecting if any two distinct edges meet and linear
if any two distinct edges share at most one vertex.
Components refer to connectivity in the incidence graph. A symmetric
\(2\)-\((v,k,\lambda)\) design has \(v\) points and \(v\) blocks
of size \(k\), with every point pair in \(\lambda\) blocks. In the case
\(\lambda=2\) it is a biplane. Its block hypergraph has the blocks as edges.

Thomass\'e and Yeo~\cite{TY2007} introduced the \(4/11\) target
for \(5\)-uniform hypergraphs with \(m=n\) and gave a sharp example
on eleven vertices. For clarity we give the source numbering
from Chapter~18 of Henning and Yeo~\cite{HY2013}.

\begin{conjecture}[Thomass\'e--Yeo, Conjecture 18.5 in \cite{HY2013}]\label{conj:balanced}
If \(H\) is a \(5\)-uniform hypergraph with \(n\) vertices and
\(n\) edges, then \(\tau(H)\le4n/11\).
\end{conjecture}

\begin{conjecture}[Henning--Yeo, Conjecture 18.6 in \cite{HY2013}]\label{conj:weighted}
If \(H\) is a \(5\)-uniform hypergraph with \(n\) vertices and
\(m\) edges, then \(44\tau(H)\le9n+7m\).
\end{conjecture}

Henning~\cite[Conjecture~9]{H2009} attributes the bound
\(44\tau\le9n+7m\) to Henning and Yeo. The coefficients in such
a bound multiply the vertex and edge counts.

\subsection{Transversal bounds at small uniformities}

Chv\'atal and McDiarmid~\cite{CM1992} proved
\begin{equation}\label{eq:CM}
 \tau(H)\le\frac{n+\lfloor r/2\rfloor m}{\lfloor3r/2\rfloor}
 \qquad(H\text{ is }r\text{-uniform}).
\end{equation}
This gives \(3\tau\le n+m\) and \(4\tau\le n+m\) at uniformities
two and three. The latter bound also follows from Tuza~\cite{Tuza1990}.
Thomass\'e and Yeo~\cite{TY2007} proved \(21\tau\le5n+4m\) for
\(4\)-uniform hypergraphs. Table~\ref{tab:small-k} compares the
balanced cases.

\begin{table}[htbp]
\centering\small
\begin{tabular}{@{}cccc@{}}
\toprule
\(r\)&Upper bound on \(\tau\)&When \(m=n\)&Balanced example \((n,m,\tau)\)\\
\midrule
2&\((n+m)/3\)&\(2n/3\)&\((3,3,2)\)\\
3&\((n+m)/4\)&\(n/2\)&\((4,4,2)\)\\
4&\((5n+4m)/21\)&\(3n/7\)&\((7,7,3)\)\\
5&\((9n+7m)/44\) (conjectured)&\(4n/11\)&\((11,11,4)\)\\
\bottomrule
\end{tabular}
\caption{Known bounds at uniformities two through four, and
the weighted conjecture at uniformity five.}
\label{tab:small-k}
\end{table}

The examples in the first two rows are the triangle and the
complete \(3\)-uniform hypergraph on four vertices. For the third
row, take the complements of the lines of the Fano plane.
Every two points lie on a line and thus miss its complementary
edge, whereas a noncollinear triple meets every complementary edge.
The final example is the biplane of Lemma~\ref{lem:biplane}.
Henning and Yeo~\cite{HY2016four} also proved
\(\tau\le n/4+m/6\) for \(4\)-uniform hypergraphs with
maximum degree at most three. Each coefficient pair \((a,b)\)
in the table satisfies \(a+rb=1\), which accounts for the usefulness
of deleting vertices of degree at least \(r\).

The Tuza constant \(c_r\) is the supremum of \(\tau/(n+m)\)
over nonempty \(r\)-uniform hypergraphs. The values for \(r=1,2,3,4\)
are \(1/2,1/3,1/4,2/9\), respectively
\cite{Alon1990,CM1992,LC1990,Tuza1990}. Alon~\cite{Alon1990} proved
\(c_r\sim(\log r)/r\), and Lu and Wang~\cite{LW2024} improved
bounds at higher uniformities. Henning and Yeo~\cite{HY2025}
proved \(1/6\le c_6\le1/6+1/210\) and restated their conjecture
that \(c_6=1/6\).
For linear \(r\)-uniform hypergraphs, Dorfling and
Henning~\cite{DH2014} proved \((r+1)\tau\le n+m\) when the
maximum degree is at most two, and Henning and Yeo~\cite{HY2017}
obtained further degree-two results. The same inequality holds
for all linear \(4\)-uniform hypergraphs but fails for sufficiently
large \(r\) in the unrestricted linear class~\cite{HY2020}.
It was stated for all linear families by Henning and
Yeo~\cite[Conjecture~2 and Theorem~5]{HY-linear-pre}, who
also gave a counterexample at $r=166$.

Write $q_r$ for the optimal coefficient over all linear $r$-uniform
hypergraphs, allowing disjoint edges. The lower bound of Henning and
Yeo~\cite{HYLower2021} implies
$q_r\sim c_r$. For $0<a<1$ it gives
\[
 q_r\ge\frac{a(1-a)^r}{(1-a)^r+a\log(e/a)}.
\]
It is useful to see how this bound bears on the earlier conjecture.
It implies $q_r>1/(r+1)$ for every $r\ge60$. Indeed, substitute
$a=5/(3r)$ and clear the positive denominator. It suffices to show
\[
 (2r/5+1)\bigl(1-5/(3r)\bigr)^r>1+\log(3r/5).
\]
The factor $(1-5/(3r))^r$ is increasing in $r>5/3$. The
derivative of its logarithm is $\log(1-z)+z/(1-z)>0$ with
$z=5/(3r)$, since this expression vanishes at $z=0$ and has
derivative $z/(1-z)^2$ with respect to $z$. At $r=60$ the
factor equals $(35/36)^{60}>23/125$, by integer comparison.
Thus the left side exceeds $(2r/5+1)23/125$. At $r=60$ this
linear function is $23/5>1+\log36$, as
$\sum_{i=0}^8(18/5)^i/i!>36$. Its slope $46/625$ exceeds
$1/r$ throughout $r\ge60$, which proves the assertion.
This calculation gives a sufficient range, leaving the least
uniformity of failure undetermined by this argument.

For the asymptotic comparison, put $L=\log r$, $\ell=\log L$ and
$a=(L-3\ell)/r$. For large $r$
we have $0<a<1$ and
\[
 r\log(1-a)=-L+3\ell+O(L^2/r),\quad
 (1-a)^r\sim L^3/r,\quad a\log(e/a)\sim L^2/r .
\]
Thus $rq_r\ge L-3\ell-1+o(1)$, since the ratio of the two terms
in the denominator, smaller to larger, is $(1+o(1))/L$.
The reverse first-order estimate follows from $q_r\le c_r$.

\subsection{Bounds for uniform and regular hypergraphs}

Dorfling and Henning~\cite{DH2015} proved
\(44\tau\le10n+7m\) for general \(5\)-uniform hypergraphs.
Eustis, Henning, and Yeo~\cite{EHY2016} improved the
degree-dependent estimates using \(\tau=n-\alpha\), where
\(\alpha\) is the independence number. Henning and Yeo~\cite{HY2025}
proved
\begin{equation}\label{eq:sixhyper}
 2821\tau(H)\le571n+375m \qquad\text{for \(6\)-uniform \(H\)} .
\end{equation}

Write \(\theta_{d,k}\) for the supremum of \(\tau/n\) over nonempty
\(d\)-regular \(k\)-uniform hypergraphs.
Henning and Yeo~\cite[Conjectures~13 and~19]{HY2024} conjectured
\(\theta_{3,k}\le3/(2k)\) and \(\theta_{4,k}\le12/(7k)\).
The case of degree three and uniformity six is the
Tuza--Vestergaard theorem~\cite{HLY2023}. The case of degree four
and uniformity six follows from \cite[Corollary~13]{HY2025},
which gives \(\theta_{4,6}\le2/7\). For \(k=5\) the two targets
are \(3/10\) and \(12/35\). The first is also the specialization
of Conjecture~\ref{conj:weighted} at degree three.
Theorem~\ref{thm:reg-all} proves both bounds for all uniformities
under pairwise intersection, with the corresponding upper bounds on
the degrees. At uniformity five a sharper estimate is possible
for the second class. Corollary~\ref{cor:regular-five} proves that the coefficient
\(3/10\) is sharp in both intersecting classes.

Uyar~\cite{Uyar2026} reports
\(92625\tau\le23373n+11542m\) for minimum edge size at least five,
and \(1012662\tau\le226387n+112325m\) for minimum edge size at least
six. The public manuscript uses a published degree-four bound as
an input to its Lean verification.

\subsection{Other related progress}

For linear intersecting \(r\)-uniform hypergraphs,
V\'azquez-\'Avila~\cite[p.~2519, Conjecture~1.1 and Theorem~1.6]{Vazquez2026}
denoted $c_r^{\LI}$ by $i_r$, conjectured that $i_r=1/(r+1)$ for
$r\ge2$, and proved $i_r<2/(r+3)$.
V\'azquez-\'Avila and Becerra Solis also considered this coefficient
in a 2026 conference contribution~\cite{VB2026}.
Campbell~\cite{Campbell2026} proved the sharp bound
\(14\tau\le3(n+m)+1\) for connected \(4\)-uniform hypergraphs
with infinitely many equality examples, settling a question of
Erd\H{o}s and Tuza concerning that class.

If \(g(r)\) denotes the minimum number of edges of an intersecting
\(r\)-uniform hypergraph with \(\tau=r\), Sivashankar~\cite[Theorem~1]{Sivashankar2026}
proved \(g(r)\ge3r-4\) and
\(g(r)\ge((41-\sqrt{19})/12-o(1))r\).
Wang, Wang, and Yue~\cite[Theorem~1.1]{WWY2026} showed that the
minimum number of edges is of order \(r^2\) if every \((r-1)\)-set
must miss at least \(r\) edges, with lower bound \(r^2+1\) for
sufficiently large \(r\). Our count in
Theorem~\ref{thm:r-double-count} allows every transversal number
through \(r\). 

\section{Basic lemmas}\label{sec:tools}

Write $d_H(v)$ for the number of edges containing $v$, and
$d=\Delta(H)$ for the maximum vertex degree. When $H$ is clear we write $d(v)=d_H(v)$. For a vertex $v$, let
\[
 H-v=\bigl(V(H)\setminus\{v\},
               \{e\in E(H):v\notin e\}\bigr).
\]
Thus $H-v$ retains every other vertex, even if it is isolated.
The sizes of the surviving edges are unchanged.

\begin{lemma}\label{lem:deletion}
If $d_H(v)=d$, then $n(H-v)=n(H)-1$, $m(H-v)=m(H)-d$, and
$\tau(H)\le1+\tau(H-v)$. In particular, if $H-v$ satisfies
\eqref{eq:main}, then
\begin{equation}\label{eq:deletion-slack}
 44\tau(H)\le 9n(H)+7m(H)-7(d-5).
\end{equation}
\end{lemma}
\begin{proof}
Adjoining $v$ to a transversal of $H-v$ meets every edge deleted
from $H$, as each of those edges contains $v$. Substituting
$n(H-v)=n(H)-1$ and $m(H-v)=m(H)-d$ gives
\[
 44\tau(H)\le 44+44\tau(H-v)
 \le 44+9(n(H)-1)+7(m(H)-d),
\]
which is \eqref{eq:deletion-slack}.
\end{proof}

\begin{lemma}\label{lem:pair}
An intersecting family of $q$ nonempty edges has a transversal of
size at most $\lceil q/2\rceil$. Consequently, if $H$ is
intersecting with $\tau(H)=t\ge2$ and $\Delta(H)=d$, then
\begin{equation}\label{eq:pair-bound}
 m(H)\ge d+2t-3 .
\end{equation}
\end{lemma}
\begin{proof}
Partition the edges into pairs and, when $q$ is odd, one singleton.
For every pair choose a point in the intersection of its two edges,
and for the singleton choose one of its points. For the second claim,
first select a vertex of degree $d$ and then apply the pairing bound
to the $m(H)-d$ edges that avoid it. This gives
$t\le1+\lceil (m(H)-d)/2\rceil$. Since $m(H)-d$ is an integer,
the inequality requires $m(H)-d\ge 2(t-1)-1=2t-3$.
\end{proof}

\begin{lemma}\label{lem:rectangle}
Let $B_1,\ldots,B_\ell$ be sets on a finite ground set $V$.
For distinct points $x,y\in V$, let $\lambda_{xy}$ count the sets
containing both of them. Then
\begin{equation}\label{eq:rectangle}
 \sum_{\{x,y\}\subseteq V}\binom{\lambda_{xy}}2
 =\sum_{1\le i<j\le\ell}\binom{|B_i\cap B_j|}{2}.
\end{equation}
For any nonnegative integer $s$,
\begin{equation}\label{eq:binom}
 \binom{s}{2}\ge s-1.
\end{equation}
\end{lemma}
\begin{proof}
Both sides of \eqref{eq:rectangle} count a pair of distinct rows
and a pair of distinct columns forming an all-one submatrix in
the point--set incidence matrix. The inequality
\eqref{eq:binom} follows from $(s-1)(s-2)\ge0$ for every
nonnegative integer $s$.
\end{proof}

\begin{lemma}\label{lem:linear-incidence}
For a linear \(r\)-uniform hypergraph,
\begin{equation}\label{eq:CS}
 n\ge\frac{r^2m}{m+r-1}
 \qquad (m\ge1).
\end{equation}
If the hypergraph is also intersecting, then
\begin{equation}\label{eq:linear-identities}
 \sum_x\binom{d(x)}2=\binom m2,\qquad
 \sum_{x\in e}(d(x)-1)=m-1 \quad(e\in E(H)).
\end{equation}
In this case \(m\le 1+r(d-1)\) and \(n\ge 1+(r-1)d\).
\end{lemma}
\begin{proof}
For a fixed vertex \(x\), there are \(\binom{d(x)}2\)
unordered pairs of distinct edges that both contain \(x\).
Each pair of edges is counted at most once in the sum over
\(x\) by linearity. Therefore
\(\sum_x\binom{d(x)}2\le\binom m2\). If \(H\) is also
intersecting, every pair of edges is counted once, giving the
first identity in \eqref{eq:linear-identities}.

The incidences \((x,e)\) with \(x\in e\) number \(rm\) by
edges and \(\sum_x d(x)\) by vertices. Since
\(d(x)^2=d(x)+2\binom{d(x)}2\), we have
\[
 \sum_x d(x)^2=\sum_x d(x)+2\sum_x\binom{d(x)}2
     \le rm+2\binom m2=rm+m(m-1).
\]
Applying Cauchy--Schwarz gives
\[
 (rm)^2=\left(\sum_{x\in V}d(x)\right)^2
 \le n\sum_{x\in V}d(x)^2\le nm(r+m-1).
\]
Division by \(m(r+m-1)>0\) gives \eqref{eq:CS}. The sum includes
isolated vertices with degree zero. For the second identity in \eqref{eq:linear-identities}, fix
an edge \(e\). At each vertex \(x\in e\) there are \(d(x)-1\)
edges through \(x\) other than \(e\). In the intersecting case,
each of the \(m-1\) other edges meets \(e\), and linearity gives
a unique vertex of intersection. Therefore the sum of
\(d(x)-1\) over \(x\in e\) is exactly \(m-1\). Each summand is
at most \(d-1\), and there are \(r\) of them, so
\(m-1\le r(d-1)\). Finally, choose a vertex of degree \(d\).
Its \(d\) incident edges have that vertex in common, and after
removing it their \(d\) sets of \(r-1\) remaining vertices
are pairwise disjoint by linearity. Their union, together
with the chosen vertex, has size \(1+(r-1)d\), so \(n\) is
at least that large.
\end{proof}

\section{Sharp bounds and equality for intersecting hypergraphs}\label{sec:main}

\subsection{Minimum edge size at least five}

\begin{theorem}\label{thm:main}
Let $H$ be an intersecting hypergraph in which every edge has size
at least five. Then
\begin{equation}\label{eq:main}
  44\tau(H)\le 9n(H)+7m(H).
\end{equation}
If $H$ has at least one edge, equality holds precisely for the
following three hypergraphs, up to isomorphism.
\begin{enumerate}[label=\textup{(\roman*)}]
\item The block hypergraph of the symmetric $2$-$(11,5,2)$ design.
\item The hypergraph obtained from the biplane by deleting a point
      and all five blocks containing it.
\item The hypergraph on ten vertices defined in \eqref{eq:other-example}
      by their incidences with six labeled edges.
\end{enumerate}
The two ten-vertex hypergraphs are $3$-regular and $5$-uniform
with transversal number three. The biplane has transversal number four.
\end{theorem}

\begin{proof}[Proof of the inequality in Theorem~\ref{thm:main}]
We induct on $n=n(H)$. If $H$ has no edges, the inequality holds
because $\tau(H)=0$. If some vertex has degree at least five,
$H-v$ is an intersecting hypergraph on fewer vertices with all
edges of size at least five. Apply the induction hypothesis
and Lemma~\ref{lem:deletion}.

We may therefore assume that $d=\Delta(H)\le4$. Set $m=m(H)$,
$t=\tau(H)$, and $s=\min_{e\in E(H)}|e|$. If $t=1$, then
$9n+7m\ge9\cdot 5+7=52>44t$. Assume $t\ge2$. There must be
at least two edges, and their intersection forces $d\ge2$.
A smallest edge is a transversal, and counting point--edge
incidences gives $sm\le dn$. Together with Lemma~\ref{lem:pair},
these observations give
\begin{equation}\label{eq:constraints}
 t\le s,\qquad sm\le dn,\qquad m\ge d+2t-3 .
\end{equation}

\paragraph{Maximum degree two or three.}
If $d=2$, then $n\ge5m/2$ and $m\ge2t-1$, so
\[
 9n+7m\ge \frac{59}{2}m
 \ge \frac{59}{2}(2t-1)
 =44t+\frac{30t-59}{2}>44t .
\]
The last inequality uses $t\ge2$. If $d=3$, then $n\ge5m/3$
and $m\ge2t$. Hence $9n+7m\ge22m\ge44t$.

\paragraph{Maximum degree four and minimum edge size at least six.}
Here $n\ge sm/4$ and $m\ge2t+1$. Thus
\[
 9n+7m-44t
 \ge \left(\frac{9s}{4}+7\right)(2t+1)-44t
 =\left(\frac{9s}{2}-30\right)t+\frac{9s}{4}+7.
\]
If $s=6$, the right side is $41/2-3t\ge5/2$ because $t\le6$.
If $s\ge7$, both terms on the right are positive.

\paragraph{Maximum degree four and minimum edge size five.}
By \eqref{eq:constraints},
$2\le t\le5$, $m\ge2t+1$, and $n\ge\lceil5m/4\rceil$.
Let $L(m)=9\lceil5m/4\rceil+7m$. Since $L(m)$ is strictly
increasing and $L(m)\le9n+7m$, we obtain all possible triples
with $9n+7m\le44t$ as follows.
\begin{itemize}
\item If $t=2$, then $m\ge5$ and $L(5)=98>88$.
\item If $t=3$, then $m\ge7$ and $L(8)=146>132$.
  Thus $m=7$, and $9\le n\le (132-49)/9=83/9$ forces $n=9$.
\item If $t=4$, then $m\ge9$ and $L(10)=187>176$.
  Thus $m=9$, and $12\le n\le (176-63)/9=113/9$ forces $n=12$.
\item If $t=5$, then $m\ge11$ and $L(13)=244>220$.
  If $m=11$, then $14\le n\le (220-77)/9=143/9$, so
  $n\in\{14,15\}$. If $m=12$, then
  $15\le n\le (220-84)/9=136/9$, so $n=15$.
\end{itemize}
We now exclude these five triples.

\smallskip
\noindent\emph{The triples $(t,n,m)=(4,12,9),(5,14,11),(5,15,11)$.}
Select a vertex $v$ of degree four.
In the first case, the five edges in $H-v$ have at least $25$
incidences on eleven vertices. Since $25>2\cdot11$, some vertex
$w$ belongs to at least three remaining edges. After selecting
$v$ and $w$, at most two edges remain. One more point meets them
by Lemma~\ref{lem:pair}, giving a transversal of size at most
three. In the other two cases, the seven edges in $H-v$ have
at least $35$ incidences on at most fourteen vertices.
Since $35>2\cdot14$, another vertex $w$ meets at least three
of these edges. After selecting $v$ and $w$, at most four edges
remain, so two further points suffice. The resulting transversal
has size at most four.

\smallskip
\noindent\emph{The triple $(t,n,m)=(3,9,7)$.}
Let $B_i=V(H)\setminus e_i$ for $1\le i\le7$. Each $B_i$ has
size at most four. The $B_i$ cover every pair of points because
no pair is a transversal of $H$. Write $r_x$ for the number of
$B_i$ containing $x$ and $\lambda_{xy}$ for the number containing
both $x$ and $y$. We have $r_x=7-d_H(x)\ge3$ and
\[
 27\le R:=\sum_x r_x=\sum_i |B_i|\le28.
\]
If $R=27$, all nine points have replication number three and
the block sizes are $4,4,4,4,4,4,3$. If $R=28$, one point has
replication number four and the others have replication number
three, while every block has size four.

All point pairs have $\lambda_{xy}\ge1$. For any $x$ with
$r_x=3$ we have
\[
 \sum_{y\ne x}\lambda_{xy}
 =\sum_{i:x\in B_i}(|B_i|-1)\le9 .
\]
All eight terms on the left are positive integers, so each is at
most two. Every pair has an endpoint of replication number three,
and hence $1\le\lambda_{xy}\le2$ for all pairs. The left side of
\eqref{eq:rectangle} is therefore
\[
 \sum_{\{x,y\}}(\lambda_{xy}-1)
 =\sum_i\binom{|B_i|}{2}-\binom92.
\]
By \eqref{eq:binom}, the right side of \eqref{eq:rectangle} is at least
\[
 \sum_{i<j}|B_i\cap B_j|-\binom72
 =\sum_x \binom{r_x}{2}-\binom72 .
\]
For $R=27$, these expressions give the exact left side
$6\binom42+\binom32-\binom92=3$ and the right-side lower
bound $9\binom32-\binom72=6$. For $R=28$, they give the
exact left side $7\binom42-\binom92=6$ and the right-side
lower bound $\binom42+8\binom32-\binom72=9$. Both
possibilities contradict \eqref{eq:rectangle}.

\smallskip
\noindent\emph{The triple $(t,n,m)=(5,15,12)$.}
The total incidence count is at least $5m=60$ and at most
$4n=60$. Consequently, all edges have size five and all vertices
have degree four. If two vertices have codegree zero, they meet
eight distinct edges. Two further points meet the four remaining
edges, contrary to $t=5$. Therefore all codegrees
$\lambda_{xy}$ in $H$ are positive. For each vertex $x$,
\[
 \sum_{y\ne x}(\lambda_{xy}-1)=4\cdot4-14=2,
\]
which implies $\lambda_{xy}\le3$. Summing codegree excess over
all pairs gives
\[
 \sum_{\{x,y\}}(\lambda_{xy}-1)
 =12\binom52-\binom{15}{2}=15.
\]
If $a$ and $b$ count pairs of codegrees two and three,
respectively, then $a+2b=15$ and $b\le7$. Hence the left side of
\eqref{eq:rectangle}, with $B_i=e_i$, is $a+3b=15+b\le22$.
For the right side, the degree counts and \eqref{eq:binom} give
\[
 \sum_{i<j}\binom{|e_i\cap e_j|}{2}
 \ge \sum_{i<j}|e_i\cap e_j|-\binom{12}{2}
 =15\binom42-\binom{12}{2}=24.
\]
This final contradiction completes the induction. In particular,
the inequality is strict whenever $t\ge2$, $s\ge5$, and
$d=4$.
\end{proof}

\subsection{The equality cases}\label{sec:equality}

\subsubsection{The possible parameters}

\begin{lemma}\label{lem:equality-parameters}
Suppose that an intersecting hypergraph $H$ with at least one edge
and minimum edge size at least five attains equality in
\eqref{eq:main}. Then either $H$ is a $3$-regular $5$-uniform
hypergraph with $(n,m,\tau)=(10,6,3)$, or $H$ is the block
hypergraph of a symmetric $2$-$(11,5,2)$ design.
\end{lemma}
\begin{proof}
In \eqref{eq:deletion-slack}, a degree of at least six makes the
upper bound strict. For a degree-five vertex, equality in
\eqref{eq:main} requires equality in $H-v$ and also requires
$\tau(H-v)=\tau(H)-1$. Repeatedly perform this deletion as
long as the maximum degree is at least five, obtaining
a hypergraph $F$ of maximum degree at most four.
Equality holds at every step. The final hypergraph $F$ has an
edge. Indeed, a hypergraph with no edges attains equality only
when it has no vertices. Immediately before a last deletion that
removed every remaining edge there would have been at least five
vertices, and removing one vertex would have left at least four.

The proof of the bound is strict when $\tau(F)=1$, when the
maximum degree is two, and when the maximum degree is four.
Since $\tau(F)\ge2$, the maximum degree is therefore three.
Equality in $9n(F)+7m(F)\ge22m(F)\ge44\tau(F)$ forces
$5m(F)=3n(F)$ and $m(F)=2\tau(F)$. The incidence count is at
least $5m(F)$ and at most $3n(F)$. Its equality to both values
implies that each edge has size five and each vertex has degree
three. Thus $3$ divides $\tau(F)$, and
$2\le\tau(F)\le5$ gives $(n(F),m(F),\tau(F))=(10,6,3)$.

Let $k$ be the number of deletions. The parameters of $H$ are
\[
 (n,m,\tau)=(10+k,6+5k,3+k).
\]
An edge of $F$ is a five-element edge of $H$ and is a
transversal of $H$, so $k\le2$. The case $k=0$ gives the
first alternative.

Suppose $k=2$. Then $(n,m,\tau)=(12,16,5)$.
The edge complements have size at most seven and cover all
four-element subsets of the twelve vertices. For a set $S$ of
vertices let $b(S)$ be the number of edge complements containing
it. For a triple $S$, the nine four-sets extending $S$ must each
be covered, and any complement containing $S$ covers at most four
of these extensions. Hence $b(S)\ge3$. For a fixed pair $P$,
each complement containing $P$ accounts for at most five of the
triples extending $P$. Therefore
\[
 5b(P)\ge \sum_{x\notin P} b(P\cup\{x\})\ge10\cdot3,
\]
so $b(P)\ge6$. For a fixed point $x$, a complement containing
$x$ accounts for at most six pairs through $x$, giving
\[
 6b(\{x\})\ge\sum_{y\ne x}b(\{x,y\})\ge11\cdot6.
\]
Thus $b(\{x\})\ge11$ for every point. Summing over the twelve
points gives $7m\ge12\cdot11=132$, so $m\ge19$, contrary
to $m=16$. This is an instance of the successive counting
underlying Sch\"onheim's covering bound~\cite{Schonheim1964}.

It remains to consider $k=1$. Then $(n,m,\tau)=(11,11,4)$.
Since the maximum degree of an equality case is at most five,
the $55$ required incidences force every edge to have size
five and every vertex to have degree five. The edge complements
have size six and cover every triple. Fix a pair $\{x,y\}$.
There are nine triples through this pair, and a complement
containing the pair covers four of them. At least three edge
complements must therefore contain $\{x,y\}$. Writing
$\lambda_{xy}$ for the codegree of the pair in $H$, the number
of complements containing it is
$11-(5+5-\lambda_{xy})=1+\lambda_{xy}$. Hence
$\lambda_{xy}\ge2$. The sum of the codegrees is
$11\binom52=2\binom{11}{2}$, so every pair belongs to exactly
two edges. This gives the symmetric design in the second
alternative.
\end{proof}

\subsubsection{The biplane}

\begin{lemma}\label{lem:biplane}
A symmetric $2$-$(11,5,2)$ design exists and is unique up to
isomorphism. Its block hypergraph has transversal number four
and any two blocks meet in exactly two points.
\end{lemma}
\begin{proof}
For existence, let $Q=\{1,3,4,5,9\}\subseteq\Z_{11}$ and
take the eleven translates $Q+i$ as blocks. The difference
calculation is displayed below. All entries are modulo eleven.
\[
\begin{array}{c|l}
b&\{a-b:a\in Q,\ a\ne b\}\\ \hline
1&2,3,4,8\\
3&9,1,2,6\\
4&8,10,1,5\\
5&7,9,10,4\\
9&3,5,6,7
\end{array}
\]
Each nonzero difference occurs twice. Given distinct points
$x,y$, a block containing both corresponds to an ordered pair
$(a,b)\in Q^2$ with $a-b=x-y$, with its translate uniquely
specified by $i=x-a$. Thus each point pair occurs in two
blocks. The eleven translates are distinct because a nonzero
translation generates $\Z_{11}$, and a nonempty proper subset
cannot be invariant under all translations. This is the cyclic
construction of the eleven-point biplane used in
\cite{TY2007}; see also \cite{BB2012}.

Now let $\mathcal B$ be any symmetric $2$-$(11,5,2)$ design.
Fix a point $x$. Counting occurrences of the ten pairs
containing $x$ gives $4d(x)=2\cdot10$, so $d(x)=5$.
Fix a block $B$ and let $s_C=|B\cap C|$ for the ten other
blocks $C$. Counting points, and then pairs, in these
intersections gives $\sum_{C\ne B}s_C=5\cdot4=20$ and
$\sum_{C\ne B}\binom{s_C}{2}=\binom52=10$. Thus
\[
 \sum_{C\ne B}(s_C-2)^2
 =2\sum_{C\ne B}\binom{s_C}{2}-3\sum_{C\ne B}s_C+4\cdot10
 =0.
\]
Every two blocks therefore meet in exactly two points.
Any four points of $B$ meet every block. Three distinct points
meet at most $3\cdot5-3\cdot2+1=10$ blocks by inclusion--exclusion,
because at most one block can contain the same three points.
Hence the transversal number is four.

For completeness, we give a short uniqueness argument in terms
of cycles on five labels. Fix a point $v$ and label the five
blocks through it by $1,\ldots,5$. Any two of these blocks
intersect in $v$ and one other point, and every other point is
in exactly two blocks through $v$. The ten other points thus
identify bijectively with the edges of $K_5$ on these labels.
Under this identification, the five blocks through $v$ are the
five stars, each with the point $v$ adjoined. Each of the six
blocks avoiding $v$ corresponds to a five-edge subgraph of
$K_5$. Since it meets each block through $v$ in two points, its
subgraph has degree two at every label. A simple $2$-regular
graph on five vertices is a single $5$-cycle.

Fix one such cycle $C$. There are $(5-1)!/2=12$ Hamilton cycles
in $K_5$, counting cyclic orders up to reversal and rotation.
The complement of a Hamilton cycle within the edge set of
$K_5$ is another Hamilton cycle, since it is again simple and
$2$-regular. A distinct Hamilton cycle cannot share four
edges with $C$. Otherwise it would replace one edge of $C$
by a different edge while preserving all vertex degrees,
which would require the same two endpoints. By complementing,
no Hamilton cycle shares exactly one edge with $C$. The
unique cycle disjoint from $C$ is its complement. The ten
cycles other than $C$ and its complement therefore share two
or three edges with $C$ and form five complementary pairs.
Exactly one cycle in each pair shares two edges with $C$.
Every other block avoiding $v$ must share exactly two points
with the block represented by $C$. Consequently these five
cycles are precisely the other five blocks avoiding $v$.
The labels can always be permuted to put $C$ into the same
cyclic order. This determines all blocks up to isomorphism.
\end{proof}

\subsubsection{The two ten-vertex hypergraphs}

Let $F_1$ be obtained by deleting a point $v$ of the biplane and
all the blocks containing it. Any other point occurs in exactly
two of the deleted blocks, so every surviving vertex has degree
three. There are six surviving blocks and each has size five.
They remain intersecting. By Lemma~\ref{lem:pair}, their transversal
number is at most three. A transversal of $F_1$ can be enlarged
by $v$ to a transversal of the biplane, so Lemma~\ref{lem:biplane}
gives $\tau(F_1)\ge3$.

To define $F_2$, label its edges by $0,\ldots,5$. The triples
of labels recording its vertex incidences form the multiset
\begin{equation}\label{eq:other-example}
 \mathcal T=\{012,012,015,034,034,245,245,235,135,134\},
\end{equation}
where $ijk$ denotes $\{i,j,k\}$ and each occurrence represents
a distinct vertex. The edge of label $i$ consists of the
vertices whose triples contain $i$. Each vertex has degree
three and each label occurs five times. Directly from
\eqref{eq:other-example}, the intersection sizes of pairs of
edges are as follows.
\[
\begin{array}{c|ccccc}
 &e_1&e_2&e_3&e_4&e_5\\ \hline
 e_0&3&2&2&2&1\\
 e_1& &2&2&1&2\\
 e_2& & &1&2&3\\
 e_3& & & &3&2\\
 e_4& & & & &2
\end{array}
\]
All edges are distinct and every pair intersects. Since a pair
of vertices meets all six edges precisely when their triples
are complementary, the absence of complementary triples in
$\mathcal T$ implies $\tau(F_2)\ge3$. To see this absence
directly, the complements of the distinct triples in the listed
order are $345,234,125,013,014,024,025$, none of which occurs.
The pairing bound gives $\tau(F_2)=3$. The two examples are
nonisomorphic because every edge pair meets in two points in
$F_1$, and some intersections in $F_2$ have size one.

\begin{lemma}\label{lem:ten-classification}
Every $3$-regular $5$-uniform intersecting hypergraph with ten
vertices, six edges, and transversal number three is isomorphic
to $F_1$ or $F_2$.
\end{lemma}
\begin{proof}
Label the six edges $0,\ldots,5$. Each vertex determines the
triple of labels of its incident edges. In the resulting
multiset of ten triples, each label occurs five times and
each pair of labels occurs together at least once. The
transversal number three forbids complementary triples.

Put $U=\{1,2,3,4,5\}$ and define two loopless multigraphs $X$
and $Y$ on $U$. For $i,j\in U$ with $i\ne j$, let $x_{ij}$
be the multiplicity of the triple $\{0,i,j\}$, and let
$y_{ij}$ be the multiplicity of its complement in
$\{0,\ldots,5\}$. Use these multiplicities for $ij$ in
$X$ and $Y$, respectively. Both multigraphs have five edges
counted with multiplicity, since exactly five triples contain
$0$. Their edge supports are disjoint. A label $i$ occurs
$d_X(i)$ times among triples containing $0$ and $5-d_Y(i)$
times among the other triples. Its total multiplicity five
therefore gives $d_X(i)=d_Y(i)=d_i$. Also $d_i\ge1$
because $e_0$ meets $e_i$. For distinct $i,j$, each
multiplicity is at most $d_j$, and at most one of $x_{ij}$
and $y_{ij}$ is positive. It follows that
\[
 2d_i=\sum_{j\ne i}(x_{ij}+y_{ij})
 \le\sum_{j\ne i}d_j=10-d_i ,
\]
so $1\le d_i\le3$. The common degree sum is ten, leaving
the three possible sequences $(2,2,2,2,2)$, $(3,3,2,1,1)$,
and $(3,2,2,2,1)$.

For distinct $i,j\in U$, a triple containing both labels
either contains $0$ and contributes $x_{ij}$, or corresponds
to an edge of $Y$ with neither endpoint $i$ nor $j$.
The latter edges number $5-d_i-d_j+y_{ij}$. Thus
\begin{equation}\label{eq:intersection-degrees}
 |e_i\cap e_j|=x_{ij}+y_{ij}+5-d_i-d_j\ge1.
\end{equation}

\smallskip
\noindent\emph{The sequence $(2,2,2,2,2)$.}
Each component of $X$ is a cycle, where a doubled edge counts
as a two-cycle. With five vertices $X$ is a $5$-cycle or the
disjoint union of a triangle and a doubled edge. In the latter
case, every permissible edge of $Y$ has endpoints in different
components of $X$. The degree sums of $Y$ on the two sides
would have to agree, whereas they are six and four. So $X$ is
a $5$-cycle. The support of $Y$ is contained in the complementary
$5$-cycle. If $z_1,\ldots,z_5$ are the successive multiplicities
on that cycle, with zeros allowed, then $z_i+z_{i+1}=2$
for indices modulo five. Subtraction gives $z_i=z_{i+2}$
for each $i$, and hence all $z_i=1$. This gives one
isomorphism type. In $F_1$ every pair of edges, including each
pair $e_0,e_i$, meets in exactly two points. Hence $d_i=2$
for $F_1$, so this is its type.

\smallskip
\noindent\emph{The sequence $(3,3,2,1,1)$.}
Let $a,b$ be the degree-three labels. Equation
\eqref{eq:intersection-degrees} requires $x_{ab}+y_{ab}\ge2$.
The edge $ab$ belongs to just one of $X,Y$. In the other,
the degree sum six at $a,b$ must be supplied by edges to the
remaining three labels. Their degree sum is only four, which
is impossible.

\smallskip
\noindent\emph{The sequence $(3,2,2,2,1)$.}
Use $a$ for the degree-three label, $b,c,d$ for the degree-two
labels, and $f$ for the degree-one label. The total
multiplicities from $a$ to $b,c,d$ each lie between one and
two by \eqref{eq:intersection-degrees}. If $af$ has
multiplicity zero, all three multiplicities must be two to
give total degree six at $a$ across $X$ and $Y$. They cannot
then be divided into two sums of three, since each whole
multiplicity belongs to a single multigraph. Thus $af$ has
total multiplicity one, and the other three multiplicities
are $2,2,1$. Relabeling $b,c,d$ and interchanging $X,Y$
if needed, we may take $ab$ doubled and $af$ single in $X$,
and $ac$ doubled and $ad$ single in $Y$.

In $X$ the degrees at $a,b,f$ are already full, so its
remaining two edges must double $cd$. In $Y$ the remaining
degree requirements at $b,d,f$ are $2,1,1$, respectively,
so its remaining edges are $bd$ and $bf$. With
$(a,b,c,d,f)=(1,2,3,4,5)$, the resulting triples are exactly
\eqref{eq:other-example}. The earlier interchange of $X$
and $Y$ complements all triples. The permutation
$(0\ 1)(2\ 3)(4\ 5)$ sends the multiset in
\eqref{eq:other-example} to its complement multiset
(in the displayed order the images are
$013,013,014,125,125,345,345,234,024,025$).
Thus the interchange gives the same isomorphism type.
\end{proof}

Lemma~\ref{lem:equality-parameters} gives the necessary parameters.
Lemmas~\ref{lem:biplane} and \ref{lem:ten-classification} identify
the three possibilities, and their established parameters give
$44\tau=9n+7m$ in each case. This finishes the proof of
Theorem~\ref{thm:main}.

\begin{corollary}\label{cor:components}
Suppose that every edge of \(H\) has size at least five and each
edge-containing component of \(H\) is intersecting. Then
\(44\tau(H)\le9n+7m\). In particular,
Conjecture~\ref{conj:balanced} holds on this class.
\end{corollary}
\begin{proof}
Order, size, and transversal number are additive over components.
Sum Theorem~\ref{thm:main} over the edge-containing components.
Each isolated vertex contributes nine on the right and zero on
the left. If \(m=n\), the right side is \(16n\).
\end{proof}

In the balanced intersecting \(5\)-uniform case with \(n\ge14\),
an edge already gives \(\tau\le5\le4n/11\).
Theorem~\ref{thm:main} also controls the smaller orders, all
ratios \(m/n\), and nonuniform edge sizes.

\subsection{Sharpness across densities and a partial converse}

Let $B$ denote the block
hypergraph of the biplane. A disjoint union of $a$ copies of
$B$ and $b$ copies of $F_1$, for nonnegative integers $a,b$
with $a+b>0$, has parameters
\[
 (n,m,\tau)=(11a+10b,\,11a+6b,\,4a+3b)
\]
and attains \eqref{eq:main}. Every rational $p$ in
$[3/5,1]$ is realized as $m/n$ by these unions.
For an interior $p$, choose positive integers $a,b$ with
$b/a=11(1-p)/(10p-6)$, which gives
$(11a+6b)/(11a+10b)=p$. For either endpoint, take copies of
the corresponding single type.

\begin{proposition}\label{prop:reverse}
If the balanced Thomass\'e--Yeo conjecture holds, then the
weighted Henning--Yeo conjecture holds for every $5$-uniform
hypergraph with $m\ge n$.
\end{proposition}
\begin{proof}
Let $H$ have parameters $(n,m,\tau)$ with $m\ge n$.
Take four disjoint copies of $H$ and $m-n$ disjoint copies
of $F_1$. The resulting $5$-uniform hypergraph $K$ satisfies
\[
 n(K)=4n+10(m-n)=10m-6n,\qquad
 m(K)=4m+6(m-n)=10m-6n .
\]
Also $\tau(K)=4\tau+3(m-n)$ by additivity. The balanced
conjecture applied to $K$ therefore gives
\[
 11\bigl(4\tau+3(m-n)\bigr)\le4(10m-6n).
\]
Rearranging gives $44\tau\le9n+7m$.
\end{proof}

\subsection{Regular intersecting five-uniform hypergraphs}\label{sec:regular}

\begin{corollary}\label{cor:regular-five}
Let $H$ be a nonempty intersecting $5$-uniform hypergraph that is
$d$-regular for $d\in\{3,4\}$. Then
\[
  \tau(H)\le \frac{3}{10}n(H).
\]
The coefficient is sharp for both degrees. For $d=3$, equality
holds precisely for $F_1$ and $F_2$. For $d=4$, equality holds
precisely when $n(H)=10$ and no two vertices have complementary
sets of incident edges.
\end{corollary}
\begin{proof}
Write $n=n(H)$ and $m=m(H)$. Counting incidences gives $5m=dn$.
Substituting in \eqref{eq:main} yields
\[
 \tau(H)\le\frac{45+7d}{220}\,n .
\]
For $d=3$, this is $3n/10$, and Theorem~\ref{thm:main}
gives the equality cases.

For $d=4$ the displayed bound is $73n/220$, which is already
less than the conjectured general coefficient $12n/35$.
To sharpen it, fix an edge $e$. Its five vertices each belong to
three other edges, and every other edge meets $e$. Consequently
$m-1\le15$ and $n=5m/4\le20$. Also $n$ is divisible by five.
The value $n=5$ is impossible for a simple $5$-uniform
$4$-regular hypergraph, since its vertex set would admit only
one edge. Thus $n$ is $10$, $15$, or $20$. For $n=10$ and
$n=15$, the integer upper bounds from $73n/220$ are three
and four, respectively. For $n=20$, an edge gives a transversal
of size five. This proves $\tau(H)\le3n/10$, with equality
possible only at $n=10$.

When $n=10$ there are eight edges, and a vertex meets exactly
four of them. Two vertices meet all eight precisely when their
four-element incidence sets are complementary. A single
vertex cannot be a transversal. Since $\tau(H)\le3$, equality
holds exactly under the stated condition.

For a sharp example with $d=4$, label the eight edges
$0,\ldots,7$ and use the following incidence sets for the ten
vertices.
\[
 \{0146,2467,0345,3467,1234,0156,1567,1237,0257,0235\}.
\]
Each label occurs five times. The pairwise edge intersections
have the sizes shown below.
\[
\begin{array}{c|rrrrrrr}
 i\backslash j&1&2&3&4&5&6&7\\ \hline
 0&2&2&2&2&4&2&1\\
 1&&2&2&2&2&3&2\\
 2&&&3&2&2&1&3\\
 3&&&&3&2&1&2\\
 4&&&&&1&3&2\\
 5&&&&&&2&2\\
 6&&&&&&&3
\end{array}
\]
This proves that the edges are distinct and intersecting.
The complements of the ten incidence sets, in the same order,
are $2357,0135,1267,0125,0567,2347,0234,0456,1346,1467$.
None is listed among the incidence sets, so the example
has transversal number three.
\end{proof}

\begin{remark}
The regular conjectures in \cite{HY2024} allow repeated edges.
The bound in Corollary~\ref{cor:regular-five} holds in that
convention as well. Deduplication leaves the transversal number
unchanged and can only reduce the right side of \eqref{eq:main}.
The relation $5m=dn$ and the estimate $m-1\le15$ for $d=4$
hold when edges are counted with multiplicity. For the newly
possible order $n=5$, there is only one distinct edge, so
$\tau(H)=1$. The argument for $n=10,15,20$ then applies with
incidence sets formed on the labels of the individual edge copies.
\end{remark}

The two regular constructions also give lower bounds in the
unrestricted regular classes. The degree bound of Eustis,
Henning, and Yeo~\cite{EHY2016} for a connected \(5\)-uniform
hypergraph of maximum degree at most four is
\begin{equation}\label{eq:ehy-degrees}
 \tau\le \frac15 n_1 + \frac{33}{130}n_2+
            \frac4{13}n_3+\frac{26}{75}n_4,
\end{equation}
where \(n_i\) counts the vertices of degree \(i\). Its exception
has three edges \(A\cup B,A\cup C,B\cup C\cup P\), where
\(A,B,C,P\) are disjoint sets of sizes \(3,2,2,1\), respectively.
This exception has degrees one and two, so it does not occur
as a component of a \(3\)- or \(4\)-regular hypergraph.
Applying \eqref{eq:ehy-degrees} separately to the components gives
\[
 \frac3{10}\le\theta_{3,5}\le\frac4{13},\qquad
 \frac3{10}\le\theta_{4,5}\le\frac{26}{75}.
\]
The two upper bounds exceed the corresponding conjectured
coefficients \(3/10\) and \(12/35\).

These upper bounds also hold with repeated edges. To see this,
raise the degree-two weight in \eqref{eq:ehy-degrees} to \(9/35\).
The exception has transversal number two, one vertex of degree
one, and seven of degree two. Indeed, any point of \(A\) and
any point of \(B\) meet all three edges, and their total
intersection is empty. The new weight sum is
\(1/5+7(9/35)=2\), so the modified inequality applies to
every component. The weights increase with the degree.
Deduplication preserves \(\tau\) and leaves each vertex with
degree at most its original degree. Applying the modified bound
after deduplication gives the same claimed upper bounds.

\subsection{Minimum edge size below five}\label{sec:small-edges}

For comparison with Theorem~\ref{thm:main}, we consider an
intersecting hypergraph with minimum edge size
\(s=\min_{e\in E(H)}|e|\), allowing edges of different sizes.
If every edge has size at least \(k\), choosing a \(k\)-subset
of each edge and merging repetitions gives a \(k\)-uniform
hypergraph \(H'\) with \(n(H')=n(H)\), \(m(H')\le m(H)\), and
\(\tau(H')\ge\tau(H)\). Therefore a weighted bound for all
\(k\)-uniform hypergraphs with a nonnegative edge coefficient
also holds when the minimum edge size is at least \(k\).
The reduced hypergraph can lose intersection.

\begin{proposition}\label{prop:small-bounds}
Let \(H\) be a nonempty intersecting hypergraph and let
\(t=\tau(H)\). Then
\[
 t\le\min\{s,n-s+1,\lfloor(m+1)/2\rfloor\}.
\]
The following sharp bounds also hold.
\begin{equation}\label{eq:small-bounds}
\begin{array}{c|l}
\text{Hypothesis}&\text{Bound}\\ \hline
s\ge1 & 2t\le n+m\\
s\ge2 & 3t\le n+m\\
s\ge3 & 4t\le n+m\\
s\ge4 & 21t\le5n+4m,\qquad9t\le2(n+m).
\end{array}
\end{equation}
\end{proposition}
\begin{proof}
A shortest edge meets every edge, and any \(n-s+1\) vertices
also meet every edge since their complement has size \(s-1\).
Lemma~\ref{lem:pair} gives the third bound. Taking all vertices
or one vertex per edge gives \(t\le\min\{n,m\}\), hence
\(2t\le n+m\).

The other inequalities follow by edge reduction from the general
bounds of Chv\'atal and McDiarmid~\cite{CM1992}, Thomass\'e and
Yeo~\cite{TY2007}, and Lai and Chang~\cite{LC1990}. We give direct
proofs in the intersecting case to identify the relevant
estimates. Each induction below is on \(n\), starting with
the edgeless hypergraph. Deleting a vertex and its incident edges
preserves the hypotheses on the remaining edges.

For \(s\ge2\), a vertex of degree \(d\ge2\) gives
\[
 3t\le3+3\tau(H-v)\le3+(n-1)+(m-d)\le n+m.
\]
If the maximum degree is at most one, intersection forces a
single edge, and \(n+m\ge3\).

For \(s\ge3\), a vertex of degree \(d\ge3\) gives
\(4t\le4+(n-1)+(m-d)\le n+m\).
When \(t=1\) the claim follows from \(n\ge3\).
Otherwise the remaining case has maximum degree two, and
\(3m\le2n\) and \(m\ge2t-1\). Hence
\[
 n+m\ge(5/2)m\ge 5t-5/2.
\]
For \(t\ge3\) this is greater than \(4t\). For \(t=2\)
integrality gives \(n+m\ge\lceil15/2\rceil=8\).

For \(s\ge4\), first prove \(21t\le5n+4m\). If
\(d_H(v)=d\ge4\), induction gives
\[
 21t\le21+5(n-1)+4(m-d)=5n+4m-4(d-4)\le5n+4m.
\]
For \(t=1\) we have \(5n+4m\ge24\). The remaining cases
have \(t\ge2\) and maximum degree two or three. In the first,
\(4m\le2n\) and \(m\ge2t-1\), giving
\(5n+4m\ge14(2t-1)=21t+7(t-2)\ge21t\).
In the second, \(4m\le3n\) and \(m\ge2t\), giving
\(5n+4m\ge(32/3)m\ge(64/3)t>21t\).

To prove the other bound for \(s\ge4\), if \(n\le2m\), then
\[
 \frac{2(n+m)}9-\frac{5n+4m}{21}=\frac{2m-n}{63}\ge0.
\]
If \(n>2m\) and \(t=1\), use \(n+m\ge5\). If \(n>2m\)
and \(t\ge2\), use
\(n+m>3m\ge3(2t-1)\ge9t/2\).

For \(s=1,2,3\), equality is attained by a singleton edge,
the triangle, and the complete \(3\)-uniform hypergraph on
four vertices, respectively. Let \(J_4\) have the three edges
\(A\cup B,B\cup C,C\cup A\) for disjoint two-sets \(A,B,C\).
Its parameters are \((n,m,t)=(6,3,2)\), yielding equality in both
bounds for \(s\ge4\). The complements of the Fano lines also give
equality in the weighted bound, with parameters \((7,7,3)\).
\end{proof}

Henning and Yeo~\cite{HY2008small} and Henning and
L\"owenstein~\cite{HL2012small} studied equality in symmetric
transversal bounds for connected hypergraphs with minimum prescribed
edge size. See also \cite{HL2014small} for the equality cases
of the Chv\'atal--McDiarmid bound. We give self-contained proofs
for intersecting hypergraphs, including the weighted bound
at minimum edge size four.

\begin{proposition}\label{prop:small-equality}
Let \(H\) be a nonempty intersecting hypergraph, with
\(t=\tau(H)\) and minimum edge size \(s\). The equality cases
in \eqref{eq:small-bounds} are as follows, up to isomorphism.
\begin{enumerate}[label=\textup{(\roman*)}]
\item If \(s\ge1\), equality in \(2t\le n+m\) holds precisely
for a singleton edge with no other vertex.
\item If \(s\ge2\), equality in \(3t\le n+m\) holds precisely
for a single two-edge or a triangle.
\item If \(s\ge3\), equality in \(4t\le n+m\) holds precisely
for a single three-edge, the complete \(3\)-uniform hypergraph
on four vertices, the two hypergraphs on five vertices with
complement families
\[
 \{\{1,2\},\{3,4\},\{5\}\},\qquad
 \{\{1,2\},\{1,3\},\{4,5\}\},
\]
or the family on three disjoint two-sets \(A,B,C\) with edges
\begin{equation}\label{eq:cyclic-triples}
 \{A\cup\{b\}:b\in B\}\cup\{B\cup\{c\}:c\in C\}
       \cup\{C\cup\{a\}:a\in A\}.
\end{equation}
\item If \(s\ge4\), equality in \(21t\le5n+4m\) holds precisely
for \(J_4\) and the complements of the Fano lines. Equality
in \(9t\le2(n+m)\) holds precisely for \(J_4\).
\end{enumerate}
\end{proposition}
\begin{proof}
The stricter bounds at larger minimum edge sizes force
\(s=1,2,3\), respectively, in (i)--(iii). For (i), \(t=1\),
so \(n=m=1\). For (ii), \(t=1\) gives just a single two-edge.
If \(t=2\), then \(n\ge s+t-1=3\) and \(m\ge2t-1=3\).
Equality gives \(n=m=3\). Since no vertex meets all edges,
the edge complements must cover the three vertices. Each
complement has size at most one, so the edges form a triangle.

For (iii), \(t=1\) gives a single three-edge. If \(t=2\),
then \(n+m=8\), \(n\ge4\), and \(m\ge3\). For \((n,m)=(4,4)\),
the complements of the edges must cover all four points and each
has size at most one. They are the four singleton sets.
For \((n,m)=(5,3)\), the three complements have size at most
two and cover five points. If their sizes sum to five, they
are disjoint with sizes \(2,2,1\). If their sizes sum to six,
they all have size two, with one vertex appearing twice and
the other vertices once. This gives exactly the displayed
complement families. In each family the original edges intersect
pairwise, and their common intersection is empty. Pairing gives
\(t=2\).

It remains to consider \(t=3\) in (iii). The constraints
\(n+m=12\), \(n\ge5\), and \(m\ge5\) give
\((n,m)=(5,7),(6,6),(7,5)\). In the first case, seven
complements of size at most two cannot cover ten point pairs.
In the last, Lemma~\ref{lem:pair} gives \(\Delta(H)\le2\), which
contradicts \(3m\le2n\). Thus \(n=m=6\).
Each point lies in at least three edge complements, because
each complement containing it can account for at most two of its
five pairs. There are at most eighteen incidences in total,
so all six complements have size three and every point has
multiplicity three. Each point occurs with other points six
times across the complements. It must occur twice with one
other point and once with each of the other four. The pairs
occurring twice therefore partition the points into pairs
\(A,B,C\). Each complement contains at most one such pair.
Together the three pairs occur six times, so each complement
contains exactly one complete pair.

For distinct pairs \(A,B\), the four cross pairs must each
occur once. Each complement contributing such a cross pair
is either \(A\cup\{b\}\) with \(b\in B\), or
\(B\cup\{a\}\) with \(a\in A\). It accounts for two of
the four cross pairs, so exactly two complements of these forms
are needed. Choosing one of each form would cover the pair
\(\{a,b\}\) twice. Thus both complements must use the same
complete pair. Orient the pair \(AB\) from the complete pair
towards the other pair, and do the same for \(BC\) and \(CA\).
Every complete pair occurs in just two complements, giving
outdegree one at each vertex of the resulting tournament.
The orientation is a directed three-cycle. Relabeling gives
the complement family in \eqref{eq:cyclic-triples}. Taking
complements reverses the three-cycle. Conversely, for that
family two edges of the same type share their complete pair,
and edges of successive types share the point chosen from
the next pair. All point pairs are covered by the complements.
Thus no pair is a transversal, and an edge gives \(t=3\).

For (iv), if \(s\ge5\), Theorem~\ref{thm:main} has both
coefficients strictly smaller than \(5/21\) and \(4/21\).
So equality in the weighted bound requires \(s=4\).
The case \(t=1\) is strict. For \(t=2,3,4\) we have
\[
 5n+4m=21t,\qquad n\ge t+3,\qquad m\ge2t-1 .
\]
Thus \(n\equiv t\pmod4\) and \(n\le(13t+4)/5\).
For \(t=2\), the interval for \(n\) is \([5,6]\),
forcing \((n,m)=(6,3)\). For \(t=3\) the interval is
\([6,8]\), forcing \((7,7)\), and for \(t=4\) it is
\([7,11]\), forcing \((8,11)\).

For \((6,3)\), three complements of size at most two must
cover all six points. They are three disjoint pairs, giving
\(J_4\). For \((7,7)\), seven complements of size at most
three must cover all twenty-one pairs. Each complement thus
has size three and each point pair occurs exactly once. This
is the Steiner triple system on seven points. To check uniqueness,
label the lines through point 1 by \(123,145,167\). The other
two lines through point 2 must each select a point from both
\(\{4,5\}\) and \(\{6,7\}\), and relabeling gives \(246,257\).
The remaining lines through 3 are then forced to be \(347,356\).
For \((8,11)\), the complements can cover at most
\(11\binom43=44<\binom83=56\) triples, contradicting \(t=4\).
Conversely, no vertex meets all edges of \(J_4\) and two points
from different pairs meet all edges. For the Fano complements,
any two points lie on a line and miss its complement, while a
noncollinear triple meets every edge. These two examples attain
the weighted bound.

Finally, if \(9t=2(n+m)\), then
\(21t\le5(n+m)-m\) implies \(m\le3t/2\).
With \(m\ge2t-1\) this gives \(t\le2\). Since \(t\)
is positive and even, we must have \(t=2\), \(m=3\),
and \(n=6\), so the weighted equality classification gives
\(J_4\).
\end{proof}

The Fano complements show that the minimum-size hypothesis in
Theorem~\ref{thm:main} is essential: \(44t=132>112=9n+7m\).
For minimum edge sizes one through five, balanced extremal
examples are supplied by a singleton, the triangle, the complete
\(3\)-uniform hypergraph on four vertices, the Fano complements,
and the biplane, respectively.

\section{Transversal bounds at general uniformity}\label{sec:general-r}

For \(r\ge1\), let \(\mathcal I_r\) be the class of nonempty
intersecting \(r\)-uniform hypergraphs, and define
\begin{equation}\label{eq:cr}
 c_r^{\II}=\sup_{H\in\mathcal I_r}
       \frac{\tau(H)}{n(H)+m(H)}.
\end{equation}
Removing isolated vertices preserves \(\tau\), so the supremum
can be computed on hypergraphs with no isolates.
Proposition~\ref{prop:small-bounds} gives
\(c_1^{\II}=1/2\), \(c_2^{\II}=1/3\), \(c_3^{\II}=1/4\),
and \(c_4^{\II}=2/9\). All logarithms are natural.

The single-edge example has ratio $1/(r+1)$. Every member of
$\mathcal I_r$ with at least this ratio satisfies
$n+m\le(r+1)\tau\le r(r+1)$. Hence the supremum is attained,
as are the suprema in all subclasses containing a single edge.

\subsection{Relations among the order, size, and transversal number}

\begin{theorem}\label{thm:r-double-count}
Let \(H\in\mathcal I_r\), and set \(t=\tau(H)\). Then
\(n\ge r+t-1\), and for each integer \(0\le j<t\),
\begin{equation}\label{eq:missing}
 m\binom{n-r}{j}\ge(2t-2j-1)\binom nj.
\end{equation}
In particular, \(m\ge 2t-1\) and
\begin{equation}\label{eq:r-explicit}
 t\le\min\left\{r,\min_{0\le j\le n-r}
    \left\lfloor j+\frac12+\frac m2
        \frac{\binom{n-r}{j}}{\binom nj}\right\rfloor\right\}.
\end{equation}
\end{theorem}
\begin{proof}
Any \(n-r+1\) vertices meet every edge, giving \(n\ge r+t-1\).
For a fixed \(j\)-set \(S\), remove \(S\) and all edges that
meet it. A transversal of the residual hypergraph extends by
\(S\) to a transversal of \(H\). Thus the residual edges
require at least \(t-j\) vertices, and by Lemma~\ref{lem:pair}
there are at least \(2(t-j)-1\) of them. Count all pairs
\((S,e)\) with \(|S|=j\), \(e\in E(H)\), and \(S\cap e=\varnothing\).
Counting by \(S\) gives at least \((2t-2j-1)\binom nj\)
pairs and counting by \(e\) gives exactly \(m\binom{n-r}{j}\).
The case \(j=0\) yields the bound on \(m\).
For \(j<t\), divide by \(\binom nj\) and solve for \(t\),
then take the floor since \(t\) is an integer. For \(j\ge t\),
the expression in the floor is already at least \(j\). Hence
the bound holds throughout \(0\le j\le n-r\). An edge is
itself a transversal, giving the other entry \(r\) in the minimum.
\end{proof}

We take \(\binom ab=0\) for \(b>a\ge0\). For \(j=t-1\),
the denominator in the resulting lower bound is positive and
\eqref{eq:missing} becomes the covering bound
\[
 m\ge\frac{\binom n{t-1}}{\binom{n-r}{t-1}}.
\]
For \(t=r\) this is the elementary bound for the Erd\H{o}s--Lov\'asz
minimum-edge problem. Bu\'ci\'c, Jain, and Sivashankar~\cite{BJS2026}
studied sharper bounds under ground-set restrictions in that
regime. The inequalities in Theorem~\ref{thm:r-double-count}
hold for all \(t\le r\).

\begin{corollary}\label{cor:r-maxdegree}
If \(H\in\mathcal I_r\), then
\[
 \tau(H)\le\min\left\{r,\left\lfloor\frac{m+1}{2}\right\rfloor,
  \left\lfloor\frac{m-\lceil rm/n\rceil+3}{2}\right\rfloor\right\}.
\]
\end{corollary}
\begin{proof}
There are \(rm\) incidences, so \(\Delta(H)\ge\lceil rm/n\rceil\).
Select a maximum-degree vertex and pair the remaining edges.
The number of points used is at most
\(1+\lceil(m-\Delta(H))/2\rceil\). Combine this with
Theorem~\ref{thm:r-double-count}.
\end{proof}

\subsection{Sharp symmetric bounds from five to ten}\label{sec:range}
Write $t=\tau(H)$, $d=\Delta(H)$ and, for $m>0$, $k=\min_{e\in E(H)}|e|$.
A lower bound on $k$ need not be attained by every edge.
To double the points of a hypergraph, replace each point by two distinct
copies and put both copies in every edge formerly containing that point.
Projecting any transversal to the original points, and conversely
choosing one copy of each point of an original transversal, proves
that doubling preserves the transversal number.

\begin{theorem}\label{thm:range}
Let $H$ be an intersecting hypergraph with $m>0$, possibly with isolated
vertices. If $k\ge r$, then $t\le C_r(n+m)$ with the following sharp constants.
The last column gives one example in each row.
\[
\begin{array}{c|c|c|c}
r & C_r & \text{inequality} & (n,m,t)\\ \hline
5 & 3/16 &16t\le3(n+m)&(10,6,3)\\
6 & 1/6  &6t\le n+m&(9,3,2)\\
7 & 3/20 &20t\le3(n+m)&(14,6,3)\\
8 & 1/7  &7t\le n+m&(14,7,3)\\
9 & 1/8  &8t\le n+m&(12,4,2)\\
10& 4/33 &33t\le4(n+m)&(22,11,4)
\end{array}
\]
Every example can be taken $r$-uniform, so $c_r^{\II}=C_r$.
For $r=7$ the equality triples are precisely $(14,6,3)$ and $(13,7,3)$.
For $r=8$ and $r=10$ the nonempty equality examples are unique up to
isomorphism. For $r=8$ double each point in the hypergraph of
complements of Fano lines. For $r=10$ double each point in the
block hypergraph of the symmetric $2$-$(11,5,2)$ design.
\end{theorem}

We begin with a direct proof for $r=8$.
The proof also explains why the doubled Fano configuration is forced.
We then give a common recurrence for all six bounds. In the recurrence,
either two maximum-degree vertices have disjoint incidence sets or
all maximum-degree incidence sets form an intersecting family. This
alternative is useful when the one-vertex estimate loses a unit
through rounding.

\subsubsection{Incidence sets and deletion}\label{sec:rows}
Label the edges by $[m]=\{1,\ldots,m\}$ and write $S_x=\{i:x\in e_i\}$.
Suppose $t\ge s$. Deleting $j<s$ vertices and all edges meeting them
leaves an intersecting family with transversal number at least $s-j$.
Indeed, adjoining the deleted vertices to a transversal of the
surviving edges covers the original family. No surviving edge is shortened.
Pairing the surviving edges and taking one common vertex from each
pair, with one vertex of a possible unpaired edge, gives
\begin{equation}\label{eq:union}
 \left|\bigcup_{x\in X} S_x\right|\le m-2(s-j)+1,\qquad |X|=j<s .
\end{equation}
The cases $j=0,1$ and the degree sum give, for $s\ge2$,
\begin{equation}\label{eq:start}
 m\ge2s-1,\qquad 2\le d\le m-2s+3,\qquad km\le nd .
\end{equation}
There are at least two intersecting edges, so $d\ge2$. Each edge
is itself a transversal and every set of $n-k+1$ vertices meets
every edge. Thus $t\le k$ and $n\ge k+t-1$.

For counting purposes only, choose $r\le k$ vertices in each edge,
retaining all column labels even if two chosen sets coincide.
Let $T_x\subseteq S_x$ be the resulting rows. Inequality
\eqref{eq:union} still holds for the $T_x$, since its left side
can only decrease. If $|T_x|=d$, then $T_x=S_x$. The number $p$
of such rows satisfies
\begin{equation}\label{eq:prows}
 rm=\sum_x|T_x|\le dp+(d-1)(n-p),\qquad p\ge rm-(d-1)n .
\end{equation}
The chosen subsets may cease to intersect. All uses of intersection
and all recursive deletions below refer to the original edges.

\subsubsection{A direct proof at minimum edge size eight}\label{sec:eight}
We prove the bound and uniqueness together by induction on $n$.
The edgeless case of the inequality is immediate. If $t=1$ then
$n+m\ge9>7t$. If $d\ge6$, delete a maximum-degree vertex $v$.
Induction gives
\[
 7t\le7+7\tau(H-v)\le7+n-1+m-d\le n+m.
\]
Equality requires $d=6$, $\tau(H-v)=t-1$ and equality in $H-v$.
We return to this possibility after identifying the low-degree example.

Suppose $2\le d\le5$, $2\le t\le k$ and $n+m\le7t$. Set $q=m-2t$.
By \eqref{eq:start} and $(1+k/d)(2t+q)\le7t$,
\begin{equation}\label{eq:q8}
 d-3\le q\le\frac{(5d-2k)t}{d+k}.
\end{equation}
For $d=2$, $n+m\ge5(2t-1)>7t$. For $d=3$ we have
$n+m\ge(11/3)2t>7t$. When $d=4$, positivity of the upper bound
requires $k\le9$. At $k=8,9$ the bounds using $t\le k$ are
$8/3,18/13$, respectively. Thus $q=1,2$ and $t\ge3q$.
When $d=5$ we have $q\ge2$, hence $k\le12$. For $k=8,\ldots,12$
the respective upper bounds are
\[
 72/13,\quad 63/14,\quad 50/15,\quad 33/16,\quad 12/17 .
\]
Since $q\le9t/13$, the choices $q=2,3,4,5$ require
$t\ge3,5,6,8$, respectively. The last choice requires $k=t=8$.

After $j$ deletions let $m_j,d_j$ be the number of surviving edges
and the current maximum degree, and put $q_j=m_j-2(t-j)$.
Deleting a vertex of current degree $a$ gives $q_{j+1}=q_j+2-a$.
Whenever $t-j\ge2$, \eqref{eq:start} gives $d_j\le q_j+3$.
In particular, if $q_j=-1$ then $8m_j\le2(n-j)$ and
\begin{equation}\label{eq:minus8}
 n+m\ge j+4[2(t-j)-1]+2t+q=10t+q-7j-4 .
\end{equation}
Delete a vertex of degree $d$ and distinguish the following four outcomes.

\paragraph{The case $q_1=-1$.}
Here $(d,q)=(4,1)$ or $(5,2)$. Inequality \eqref{eq:minus8} gives
$n+m\ge10t-10$ or $10t-9$, respectively. Since $t\ge3$ and
$n+m\le7t$, both imply $t=3$. In the first case $m=7$ and
$8m/4\le n\le21-7$, so $n=14$. In the second $m=8$ and
$\lceil64/5\rceil\le n\le21-8$, so $n=13$.

\paragraph{The case $q_1=0$.}
Here $(d,q)=(4,2)$ or $(5,3)$, $m_1=2t-2$ and $d_1\le3$.
For $(5,3)$ we get
$n+m\ge2t+4+8(2t-2)/3=(22t-4)/3>7t$ since $t\ge5$.
For $(4,2)$ we have $t\ge6$. If $d_1\le2$ then
$n+m\ge2t+3+4(2t-2)=10t-5>7t$. Otherwise delete a degree-three
vertex to obtain $q_2=-1$ and $n+m\ge10t-16>7t$.

\paragraph{The case $q_1=1$.}
Here $(d,q)=(5,4)$, $t\ge6$, $m_1=2t-1$ and $d_1\le4$.
If $d_1\le3$, then $n+m\ge2t+5+8(2t-1)/3=(22t+7)/3>7t$.
Otherwise a degree-four deletion gives $q_2=-1$ and
$n+m\ge10t-14>7t$.

\paragraph{The case $q_1=2$.}
Here $(d,q)=(5,5)$, $t=8$, $m=21$ and $n\le35$. There remain
16 edges on at most 34 vertices, so $4=\lceil128/34\rceil\le d_1\le5$.
A degree-five deletion would leave 11 edges on at most 33 vertices
with $q_2=-1$, forcing $88\le66$. A degree-four deletion leaves
12 edges on at most 33 vertices with $q_2=0$, so
$3=\lceil96/33\rceil\le d_2\le3$. Deleting a degree-three vertex
leaves nine edges on at most 32 vertices with $q_3=-1$, forcing
$72\le64$.

\paragraph{Complementary blocks.}
For both remaining parameter triples, $(13,8,3)$ and $(14,7,3)$, we have $n+m=7t$.
Since $t=3$, every pair is contained in an edge complement.
At $(13,8,3)$ enlarge the complements to eight five-element blocks.
Each point lies in at least $\lceil12/4\rceil=3$ blocks. There are 40
incidences, so twelve points occur three times and one occurs four
times. Each of the twelve meets each other point exactly once in the
blocks. The exceptional point would have $4\cdot4=16$ co-occurrences
with the other twelve, a contradiction.

At $(14,7,3)$ each complement has at most six points and each point
occurs at least $\lceil13/5\rceil=3$ times. Since $14\cdot3=7\cdot6$,
all complements have size six and each point occurs three times.
Let $a_{xy}$ count complementary blocks through $x,y$ and let
$b_{ij}$ be the size of the intersection of complementary blocks $i,j$.
Then $\sum_{y\ne x}(a_{xy}-1)=3\cdot5-13=2$.
At most one partner of $x$ has $a_{xy}=3$, so the number $u$ of
unordered pairs with this property is at most seven. Counting
incidence rectangles gives
\[
 14+u=\sum_{x<y}\binom{a_{xy}}2
 =\sum_{i<j}\binom{b_{ij}}2
 \ge\sum_{i<j}(b_{ij}-1)=14\binom32-\binom72=21.
\]
Indeed $\binom a2=a-1+\mathbf1_{\{a=3\}}$ for $a=1,2,3$.
Thus $u=7$. The points split into pairs with identical incidence rows.
Each such pair uses up the excess two of both its members, so
points of different pairs occur together exactly once. Contracting
the pairs gives seven triples on seven points, with every pair on a
unique triple. To see uniqueness, write the lines through 0 as
$012,034,056$. Each other line takes one point of each of the pairs
$12,34,56$. Relabel to obtain $135$, after which pair uniqueness
forces $146,236,245$. This is the Fano plane.

Conversely, double the points of the Fano plane and take the complements
of the enlarged lines. The eight-element edges intersect since $16>14$.
Any two points project into a line, so some edge avoids both.
A triple meets all edges exactly when its projections are three
noncollinear points. Thus $t=3$ and the number of minimum transversals is
\[
 \left(\binom73-7\right)2^3=224.
\]
To finish the induction, equality with $d=6$ would leave this very
hypergraph after the first deletion. Each of its 224 transversals
would have to miss at least one of the six edges through the deleted
vertex, since the original transversal number would be four.
Each new edge contains at least seven old vertices and hence avoids
at most $\binom73=35$ old triples. The total is at most
$6\cdot35=210<224$. This proves both the bound and uniqueness for $r=8$.

\subsubsection{Two vertices of maximum degree}\label{sec:two}
\begin{lemma}\label{lem:frac}
Let $\mathcal B$ be an intersecting family of $d$-sets, $d\ge2$,
allowing multiplicities, in which each label occurs at most $r$ times.
Then
\[
 |\mathcal B|\le r(d-1)+\floor{r/d}.
\]
If $d=3$ and $|\mathcal B|>2r$, its distinct members are precisely
the seven lines of a Fano plane.
\end{lemma}
\begin{proof}
We give the intersecting case of the fractional matching bound of
F\"uredi~\cite{Furedi1981}, including the structure needed below.
Combine equal members and assign nonnegative weights $w_B$ to the
distinct sets so that $\sum_{B\ni i}w_B\le1$ at every label $i$.
The multiplicity of each set divided by $r$ is a feasible choice.
Let $W$ be the maximum total weight. The feasible set is a nonempty
bounded polytope, so there is an optimal extreme point.

Let $p$ be the number of positive coordinates and $h$ the number
of tight label constraints. Then $h\ge p$. Otherwise the homogeneous
system of those $h$ constraints has a nonzero solution on the
$p$ coordinates. Perturbing the positive weights by sufficiently
small multiples of this vector in both directions preserves
nonnegativity and all constraints, contradicting extremality.
If $W\le d-1$ the result follows. Otherwise, each positive member $B$
satisfies
\[
 d\ge \sum_{i\in B}\sum_{C\ni i}w_C
    =\sum_C|B\cap C|w_C\ge W+(d-1)w_B .
\]
Thus $w_B<1/(d-1)$ and each tight label occurs in at least $d$
positive members. There are $dp$ incidences, so $dp\ge dh\ge dp$.
Consequently $h=p$, all labels used by the positive members are
tight and each occurs in exactly $d$ such members. All other
positive members meet a fixed one, whence $p-1\le d(d-1)$.
Adding the tight constraints now gives $dW=p$. Thus
$|\mathcal B|/r\le W\le d-1+1/d$, which proves the first assertion.

If $d=3$ and $|\mathcal B|>2r$, then $6<3W=p\le7$. Equality in the
intersection count shows that the seven positive triples meet
pairwise in exactly one label. Their $7\binom32=\binom72$ pairs
form a Fano plane. Any triple meeting all seven lines must itself
be a line. At most two labels of the plane hit at most five lines,
and three noncollinear labels hit only $3\cdot3-3=6$ lines.
This also accounts for members of weight zero.
\end{proof}

\begin{proposition}\label{prop:branch}
Let $k\ge r$ and $t\ge s\ge2$. If some maximum-degree vertices $x,y$
have disjoint incidence sets, deleting them leaves exactly $m-2d$
edges and transversal number at least $s-2$. Otherwise
\begin{equation}\label{eq:cap}
 n\ge\ceil{\frac{rm-r(d-1)-\floor{r/d}}{d-1}} .
\end{equation}
\end{proposition}
\begin{proof}
In the first case the two sets of deleted edges are disjoint.
In the second, the $p$ rows of size $d$ in \eqref{eq:prows}
are unchanged maximum-degree rows and are pairwise intersecting.
Each label occurs in at most $r$ of them. Combining
Lemma~\ref{lem:frac} with \eqref{eq:prows} proves \eqref{eq:cap}.
\end{proof}

\subsubsection{Local bounds for the recurrence}\label{sec:local}
Assume $k\ge r$ and $t\ge s$. To prove a lower bound $n\ge N$ it
suffices to exclude $n=N-1$, since we may add isolated vertices.
We shall use the following bounds $B_r(s,m)$, setting unlisted
entries to zero.
\begin{equation}\label{eq:local}
\begin{array}{c|rrrrrr}
(s,m)&(3,7)&(3,8)&(4,11)&(4,12)&(5,10)&(5,12)\\ \hline
r=6&0&0&0&0&0&19\\
r=7&0&0&0&0&0&22\\
r=9&17&16&21&20&36&29\\
r=10&0&17&0&0&0&31
\end{array}
\end{equation}

\paragraph{Pairs covered by complements.}
When $s=3$, the complements of the original edges cover all vertex
pairs, so the same holds for the complements of the selected $r$-sets.
Call the latter complements blocks. Let $b_x$ be the number of blocks
containing $x$ and $\lambda_{xy}$ the number containing $x$ and $y$.

Suppose first that $(r,m,n)=(9,7,16)$. Each block has size seven,
$6b_x\ge15$ and $\sum b_x=49$. Thus fifteen points occur three times
and one occurs four times. For each point,
$\sum_{y\ne x}(\lambda_{xy}-1)=6b_x-15$, which is three or nine.
No pair occurs more than three times. Each point of degree three
has at most one partner of codegree three, and the point of degree four
has at most four. Thus there are at most $\floor{(15+4)/2}=9$
such pairs. If $b_{ij}$ is the size of the intersection of two blocks,
then
\[
 \sum_{x<y}\binom{\lambda_{xy}}2
 \le 7\binom72-\binom{16}2+9=36,\qquad
 \sum_{i<j} b_{ij}=15\binom32+\binom42=51 .
\]
For nonnegative integers $u$, $\binom u2\ge2u-3$ because the difference
is $(u-2)(u-3)/2$. Hence $\sum_{i<j}\binom{b_{ij}}2\ge102-3\binom72=39$.
The two sums count the same incidence rectangles, a contradiction.

Now let $m=8$ and let $(r,n)$ be $(9,15)$ or $(10,16)$.
Every block has size six. Since $5b_x\ge n-1$, we have $b_x\ge3$.
The sum of the degrees is 48, so at least twelve points in the first
case and all sixteen in the second have degree three. Select nine of
these points. For each, the excess $15-(n-1)$ in the pair count is
at most one. Let $B$ be the $9\times8$ block-incidence matrix of the
selected points, and let $J$ denote an all-ones matrix of the required
size. The matrix $BB^{\mathsf T}-J$ has diagonal entries two,
nonnegative off-diagonal entries and off-diagonal row sums at most one.
The inequality $2|uv|\le u^2+v^2$ bounds its quadratic form below
by $\sum_i u_i^2$. Adding back the positive semidefinite matrix $J$
gives a Gram matrix of rank nine, impossible with eight columns.

\paragraph{A rank bound on eleven labels.}
Let $(r,s,m,n)=(9,4,11,20)$. If $d\ge6$, deletion leaves at most
five edges and transversal number at least three. By \eqref{eq:start}
there must be five edges of maximum degree at most two, giving
$45\le2\cdot19$. Since $99>4\cdot20$, we have $d=5$.
Selecting nine vertices per edge gives 99 incidences. Thus the
rows are nineteen five-sets $T_1,\ldots,T_{19}$ and one four-set $Z$.
Any two rows have union of size at most eight by \eqref{eq:union}.
Consequently $|T_i\cap T_j|\ge2$ for $i\ne j$ and
$c_i=|T_i\cap Z|\ge1$, with $\sum_i c_i=4\cdot8=32$.

Let $B$ be the matrix of the nineteen five-sets and $A=BB^{\mathsf T}-2J$.
Since $B\ones=5\ones$, we have
$A=B(I-2J_{11}/25)B^{\mathsf T}$ and $\operatorname{rank} A\le11$.
The diagonal of $A$ is three, its off-diagonal entries $a_{ij}$ are
nonnegative, and their sum in row $i$ is $R_i=5\cdot8-c_i-2\cdot18=4-c_i\le3$.
Join $i,j$ when $i\ne j$ and $a_{ij}>0$. For a real vector $z$,
\begin{equation}\label{eq:null}
 z^{\mathsf T}Az=\sum_i(3-R_i)z_i^2+
 \sum_{i<j}a_{ij}(z_i+z_j)^2 .
\end{equation}
For $Az=0$ we have $z_i=0$ when $R_i<3$, and adjacent coordinates
are negatives of one another. Each component therefore contributes
at most one dimension to the kernel. Any contributing component
has at least two vertices, all with $c_i=1$. The nullity is at least
$19-11=8$, so at least sixteen $c_i$ equal one. The others are at most
four, giving $\sum_i c_i\le16+3\cdot4=28<32$.

\paragraph{Twelve edges and $s=4$.}
Let $(r,n)=(9,19)$ or $(10,21)$, so $n=2r+1$. The second case
will be needed for equality. If $d\ge7$, deletion leaves exactly
five edges of maximum degree at most two as above, forcing
$5r\le4r$. As $12r>5(2r+1)$, we have $d=6$. There are at least
$12r-5(2r+1)=2r-5$ vertices of degree six. Deleting any one of
them leaves six edges on $2r$ vertices with transversal number at least
three and maximum degree at most three. Since $6r=3(2r)$, all remaining
vertices have degree three. Thus any two original degree-six vertices
share exactly three edges. Their incidence vectors have Gram matrix
$3I+3J$, positive definite of order at least $2r-5\ge13$, although
they have only twelve coordinates.

\paragraph{Ten edges and $s=5$.}
Let $r=9$ and $n=35$. Inequality \eqref{eq:start} and $90>2\cdot35$
force $d=3$. Two degree-three vertices must share an edge, since
otherwise they cover six edges and two further points cover the last four.
By \eqref{eq:prows}, selecting nine vertices per edge retains at least
$90-2\cdot35=20$ unchanged degree-three rows. By Lemma~\ref{lem:frac} these are
the lines of a Fano plane, with multiplicities. Every original degree-three
row meets all seven lines and hence is itself one of them.

Call the seven labels of the plane internal and the other three
external. Write $90+u$ for the original incidence total, $u\ge0$.
There are at least $20+u$ degree-three vertices. Each internal
edge meets each external edge, necessarily at a degree-two vertex.
The $7\cdot3=21$ pairs require 21 distinct such vertices. The
internal edges therefore contain at least $3(20+u)+21=81+3u$
incidences, but the three external edges leave at most $63+u$.

\paragraph{Twelve edges and $s=5$.}
We first prove $n\ge3r+1$ for every $r\ge3$. Suppose $n=3r$.
If $d\ge5$, there must be exactly seven residual edges after deletion,
with transversal number at least four and maximum degree at most two.
Then $7r\le2(3r-1)$, a contradiction. Thus $d\le4$, and $12r=4n$
forces $4$-regularity and $r$-uniformity. Every pair of vertices lies
in an edge, since otherwise two vertices meet eight edges and
the last four can be paired. For each vertex, the sum of its
codegrees with the other $3r-1$ vertices is $4(r-1)$. At least
$2(3r-1)-4(r-1)=2r+2$ of these codegrees equal one.
There are at least $3r(r+1)$ unordered pairs of codegree one.

On any edge these pairs form a triangle-free graph. Three rows
meeting pairwise only on that edge would have union of size
$1+3\cdot3=10$, and the remaining two edges intersect, contradicting
$t\ge5$. A triangle-free graph on $c$ vertices has at most
$\floor{c^2/4}$ edges. Indeed if it has $a$ edges and degrees $d_i$,
adjacent degree sums are at most $c$, so
$4a^2\le c\sum_i d_i^2\le c^2a$. Thus there are at most
$12\floor{r^2/4}\le3r^2$ pairs of codegree one, a contradiction.
This proves the entries at $r=6,7,10$.

For $r=9$ we also have to exclude $n=28$. The same deletion gives
$63\le54$ if $d\ge5$, and $108>3\cdot28$ gives $d=4$.
After choosing nine vertices per edge we retain $p\ge108-3\cdot28=24$
four-sets. Any two intersect by \eqref{eq:union}. Write $c_i$ for the
number containing label $i$. On these $c_i$ rows form a graph $G_i$
by joining two rows with intersection exactly $\{i\}$. As before
each $G_i$ is triangle-free. For a pair of rows with intersection
size $\lambda\ge1$ we have $\lambda+\mathbf1_{\{\lambda=1\}}\ge2$.
Summing gives
\begin{equation}\label{eq:mantel}
 p(p-1)\le\sum_{i=1}^{12}\left(\binom{c_i}{2}+|E(G_i)|\right)
 \le\sum_{i=1}^{12}g(c_i),\qquad
 g(c)=\binom c2+\floor{c^2/4}.
\end{equation}
At most $28-p\le4$ of the nine points in a column are outside
the retained rows, so $5\le c_i\le9$. The values $g(5),\ldots,g(9)$
are $16,24,33,44,56$. Consequently $g(c)\le10c-34$ in this interval,
with equality only at 5 and 9. Since $\sum_i c_i=4p$,
\[
 p(p-1)\le40p-408,\qquad (p-17)(p-24)\le0 .
\]
Hence $p=24$ and equality holds throughout. Exactly three columns have
$c_i=5$ and the other nine have $c_i=9$, since $\sum c_i=96$.
Every pair of rows meets in one or two labels. Each nine-vertex $G_i$
has twenty edges and minimum degree at least four. A vertex of degree
at most three would leave at least seventeen edges on eight vertices,
exceeding sixteen.

The three smaller columns involve at most fifteen rows. Choose a row
avoiding them. All four of its labels are in the larger columns. If it
meets $a$ of the other 23 rows in one label, then
$a+2(23-a)=4\cdot8=32$, so $a=14$. But each of the four graphs
contributes at least four neighbours meeting it only at the given label.
The four sets of neighbours are disjoint, giving $a\ge16$.
This completes the proof of \eqref{eq:local}.

\subsubsection{The finite recurrence}\label{sec:dp}
Let $L_r(s,m)$ be a lower bound for $n$ when $k\ge r$, $t\ge s$
and there are exactly $m$ edges. We do not require the bound to be
attainable. Put $L_r(0,m)=0$ for $m\ge0$, $L_r(s,m)=+\infty$
for $s\ge1$ and $m<2s-1$, and $L_r(1,m)=r$ for $m\ge1$.
For $s\ge2$ and $m\ge2s-1$, consider each integer $2\le d\le m-2s+3$
and put
\[
 A_d=\max\{r+s-1,\ceil{rm/d},1+L_r(s-1,m-d)\}.
\]
For $d\in\{3,4\}$ with $m\ge2d$ put
\[
 P_d=\max\left\{A_d,\min\left\{2+L_r(s-2,m-2d),
     \ceil{\frac{rm-r(d-1)-\floor{r/d}}{d-1}}\right\}\right\}.
\]
For all other choices put $P_d=A_d$. Define
\begin{equation}\label{eq:rec}
 L_r(s,m)=\max\left\{B_r(s,m),\min_{2\le d\le m-2s+3}P_d\right\}.
\end{equation}
Induction on $s$ proves $n\ge L_r(s,m)$. For the actual maximum
degree $d$, the three terms of $A_d$ follow from $n\ge r+s-1$,
the incidence count and a single deletion. Proposition~\ref{prop:branch}
gives two alternatives, so their minimum is a valid lower bound.
It suffices to use this improvement for $d=3,4$. Taking the minimum
over all possible $d$ and then using \eqref{eq:local} proves the assertion.

For example, take $(r,s,m)=(9,7,17)$. The preceding levels give
$L_9(6,13)=39$ and $L_9(5,9)=41$. At $d=4$ we obtain
\[
 A_4=\max\{15,39,40\}=40,\qquad
 P_4=\max\{40,\min\{43,\ceil{(153-29)/3}\}\}=42 .
\]
For $d=2,3,5,6$ the values of $P_d$ are $77,51,45,51$.
Thus $L_9(7,17)=42$, a gain of two vertices over single deletion.

Put $M_r(s)=\min_{2s-1\le m\le180}(m+L_r(s,m))$.
The values needed are as follows. A dash denotes an unused entry.
\[
\begin{array}{c|rrrrrrrrrr}
r\backslash s&1&2&3&4&5&6&7&8&9&10\\ \hline
5&6&11&16&22&28&-&-&-&-&-\\
6&7&12&18&25&31&38&-&-&-&-\\
7&8&14&20&27&34&41&48&-&-&-\\
8&9&15&21&29&36&43&52&59&-&-\\
9&10&16&24&32&40&48&56&64&72&-\\
10&11&18&25&33&42&50&59&67&76&84
\end{array}
\]
\[
\begin{array}{c|rrrrrrrrrrr}
s&11&12&13&14&15&16&17&18&19&20&21\\ \hline
M_{10}(s)&93&101&109&118&126&135&143&151&160&168&177
\end{array}
\]
For reproducibility the following Python code evaluates the complete
recurrence and prints the minimizing edge counts. It uses only integers.
The value $10000$ replacing infinity cannot affect any displayed minimum,
the largest of which is 177.
{\small
\begin{verbatim}
from functools import lru_cache
B = {5:{}, 6:{(5,12):19}, 7:{(5,12):22}, 8:{},
     9: {(3,7):17, (3,8):16, (4,11):21, (4,12):20,
         (5,10):36, (5,12):29}, 10: {(3,8):17, (5,12):31}}
def up(a,b):
    return -(-a//b)
@lru_cache(None)
def L(r,s,m):
    if s == 0: return 0
    if m < 2*s-1: return 10000
    if s == 1: return r
    best = 10000
    for d in range(2,m-2*s+4):
        a = max(r+s-1,up(r*m,d),1+L(r,s-1,m-d))
        if d in (3,4) and m >= 2*d:
            h = up(r*m-r*(d-1)-r//d,d-1)
            a = max(a,min(h,2+L(r,s-2,m-2*d)))
        best = min(a,best)
    return max(best,B[r].get((s,m),0))
for r,last in [(5,5),(6,6),(7,7),(8,8),(9,9),(10,21)]:
    for s in range(1,last+1):
        a = [(m+L(r,s,m),m) for m in range(2*s-1,181)]
        v = min(a)[0]
        print(r,s,v,[m for x,m in a if x == v])
\end{verbatim}
}

\paragraph{Derivation of the bounds.}
Start with $k\ge10$. For $1\le t\le21$, the case $m>180$ is immediate
since $4m>720>33\cdot21$. Otherwise the tables give
$4(n+m)\ge4M_{10}(t)\ge33t$, with possible equality only for $t=4$.
For $t\ge22$ use induction on $n$, with the preceding range already
proved and the empty case immediate. If $d\ge8$, deleting a
maximum-degree vertex gives
\[
 33t\le33+4(n-1+m-d)\le4(n+m)-3.
\]
If $3\le d\le7$, then $m\ge2t$ by \eqref{eq:start} and $k\ge t\ge22$,
so $n+m\ge(1+22/7)2t=58t/7>33t/4$. For $d=2$,
$n+m\ge12(2t-1)>33t/4$.

For $r=9,8,7,6,5$ in descending order, when $1\le t\le r$
we have $n+m\ge M_r(t)\ge t/C_r$ if $m\le180$.
For $m>180$ all these inequalities are strict. If $t>r$, then
$k\ge t\ge r+1$, so the already established bound at $r+1$ is
strictly stronger. This proves all six inequalities for variable
edge sizes. The row at $r=8$ gives a second proof of its inequality.

\paragraph{Parameters left by the recurrence.}
At $r=7$, only $t=3$ permits equality. The minimizing values
$m=6,7,8$ give $(n,m)=(14,6),(13,7),(12,8)$.
At $r=10$ we must have $t=4$ and $m=11$ or 12, giving
$(n,m)=(22,11)$ or $(21,12)$. The latter was excluded in
Section~\ref{sec:local}. For later use, the following lists give,
in order of the indicated $t$, the largest edge count for which
the recurrence permits equality. They follow from the minimizing
indices printed by the code, before further structural exclusions.
\begin{equation}\label{eq:edge-max}
\begin{array}{c|c|l}
 r&t&\text{largest candidate }m\\ \hline
6&2,3&4,8\\
7&3&8\\
8&3&8\\
9&2,3,4,5,6,7,8,9&4,9,14,16,21,24,28,28\\
10&4&12
\end{array}
\end{equation}
In every entry $2m<t/C_r$. Hence every nonempty equality example
in the last five rows of Theorem~\ref{thm:range} satisfies $m<n$.

\subsubsection{The doubled biplane and the other sharp examples}\label{sec:doubled}

Suppose $k\ge10$ and equality holds. We have $(n,m,t)=(22,11,4)$.
If $d\ge6$, deletion leaves exactly five edges and maximum degree
at most two by \eqref{eq:start}, forcing $50\le42$. Thus $d\le5$.
Since $22\cdot5=11\cdot10$, the hypergraph is $5$-regular and
$10$-uniform. Let $B$ be the matrix of the 22 incidence rows.
Any two rows meet in at least two labels by \eqref{eq:union}.
The matrix $A=BB^{\mathsf T}-2J$ has rank at most eleven because
$B\ones=5\ones$. Its diagonal entries are three and each off-diagonal
row sum is $5\cdot9-2\cdot21=3$. By \eqref{eq:null}, the graph of
positive off-diagonal entries has at least eleven components
contributing to the kernel, each on at least two vertices.
The 22 vertices must therefore split into eleven two-vertex components.
The unique positive off-diagonal entry in each row is three.
Consequently the two rows in each component have five common labels
and coincide. Rows of different components meet in exactly two labels.

Contracting the pairs gives eleven points and eleven blocks of size
five, each pair of points occurring in two blocks. By
Lemma~\ref{lem:biplane} this is the unique eleven-point biplane.
Conversely its double has transversal number four, so
$4(n+m)=4\cdot33=33t$. This proves uniqueness at $r=10$.

For $r=9$, partition twelve points into four triples and take their
complements. These nine-sets intersect. Each point misses one edge,
but any two points in distinct triples meet every edge.
Thus $(n,m,t)=(12,4,2)$. At $r=6$, take three disjoint triples
$A,B,C$ and the edges $A\cup B,B\cup C,C\cup A$, the generalized
triangle of~\cite[Section~6.1]{HY2025}. There is no common point
and two points from distinct triples suffice, so $(n,m,t)=(9,3,2)$.

At $r=5$ we can go further and identify equality using the two
coefficients of Theorem~\ref{thm:main}.
If \(5m\ge3n\), then
Theorem~\ref{thm:main} gives
\[
 44t\le9n+7m\le\frac{33}{4}(n+m).
\]
If \(5m<3n\) and \(t=1\), use \(n+m\ge6\).
If \(5m<3n\), \(t\ge2\), and \(d\ge3\), then
Lemma~\ref{lem:pair} gives \(m\ge2t\), and
\(3(n+m)>8m\ge16t\). If \(d=2\), the degree sum and pairing
give \(n+m\ge(7/2)m\ge(7/2)(2t-1)\).
For \(t\ge3\) this is greater than \(16t/3\), and for \(t=2\)
integrality gives \(n+m\ge11>32/3\).
A nonempty intersecting hypergraph of maximum degree one has
one edge and \(t=1\).

Thus all estimates for \(5m<3n\) are strict. For equality
both inequalities in the display must be equalities.
The right one requires \(5m=3n\), so Theorem~\ref{thm:main}
leaves only the two examples \(F_1,F_2\) with \((n,m,t)=(10,6,3)\).
Both attain the bound.

For minimum edge size six, the symmetric upper bound is smaller
than $(9n+7m)/44$ precisely when $m<5n$, since
$3(9n+7m)-22(n+m)=5n-m$. For minimum edge size at least seven,
both coefficients $9/44$ and $7/44$ exceed $3/20$.

\subsubsection{The equality parameters at seven}\label{sec:seven-ex}
\begin{lemma}\label{lem:r67-cover}
The covering bound of Horsley~\cite{Horsley2017} in the case \(v=12,k=5,\lambda=1\) states that eight five-element subsets of a twelve-element set cannot cover all its pairs. We give a proof for completeness.
\end{lemma}
\begin{proof}
Suppose eight blocks cover the pairs (repeated blocks are allowed). For each point \(x\),
write \(b_x\) for its number of blocks and \(\lambda_{xy}\) for
the number containing both \(x,y\).
Then \(4b_x\ge11\), so \(b_x\ge3\).
Since \(\sum_x b_x=40\), at least eight points have degree three.
For each such point,
\(\sum_{y\ne x}(\lambda_{xy}-1)=12-11=1\), so it has exactly one partner of codegree two and all its
other pairs have codegree one.

For any selected points let \(G\) be the Gram matrix of their
block-incidence vectors in \(\mathbb R^8\), and write
\(A=G-\mathbf1\mathbf1^{\mathsf T}\), where \(\mathbf1\)
is the all-ones vector. Its diagonal entries are \(b_x-1\) and its
off-diagonal entries are \(\lambda_{xy}-1\).
If at least nine points have degree three, select nine of them.
Then \(A\) is block diagonal, with scalar blocks \((2)\) and
two-by-two blocks
\(\left(\begin{smallmatrix}2&1\\1&2\end{smallmatrix}\right)\),
because repeated partnerships among degree-three points form a matching.
Each block is positive definite
(the two-by-two quadratic form is \(u^2+v^2+(u+v)^2\)).
Thus \(G=A+\mathbf1\mathbf1^{\mathsf T}\) is positive definite
and has rank nine, impossible for nine vectors in \(\mathbb R^8\).

Otherwise exactly eight points have degree three, and the other
four have degree four since their degree sum is sixteen.
Select the eight degree-three points and one degree-four point \(y\).
At most five of the selected degree-three points are repeated partners
of \(y\), because \(\sum_{x\ne y}(\lambda_{xy}-1)=16-11=5\).
Call their number \(s\le5\). They are all unmatched among the eight
degree-three points. Thus \(A\) consists of the previous positive
definite scalar and two-by-two blocks, and one block involving \(y\)
and those \(s\) points. If \(z\) is the coordinate of \(y\), its
quadratic form is
\[
 3z^2+2\sum_{i=1}^{s}(x_i^2+x_i z)
 =\left(3-\frac{s}{2}\right)z^2+
 2\sum_{i=1}^{s}(x_i+z/2)^2.
\]
Since \(s\le5\), this is positive definite as well.
Again \(G\) has rank nine, a contradiction.
\end{proof}

At $(n,m,t)=(12,8,3)$ the eight edge complements have size at most
five and cover every pair, since no pair meets all edges. Enlarging
each to a five-set preserves coverage, contrary to Lemma~\ref{lem:r67-cover}.
It remains to realize the two other triples.
For $(14,6,3)$ use edge labels $0,\ldots,5$. Take two copies of
each incidence triple $012,045,135,234$ and one copy of each of
$013,124,235,034,145,025$. This is the case $a=2,b=1$ of the
construction proved independently in Theorem~\ref{thm:degree}.
There are $2\cdot4+6=14$ vertices. Each label occurs $2\cdot2+3=7$
times. The construction gives distinct intersecting edges, and
none of the triples has its complement in the list. Thus no pair
of vertices covers all labels and pairing gives $\tau=3$.

For comparison, Lu and Wang's instance~\cite[Section~3]{LW2024}
has incident-label triples
\[
025,025,024,013,013,015,124,124,123,034,145,235,345,345 .
\]
Each label occurs seven times. The numbers of common vertices in pairs
of edges (grouped by the smaller label) are
\((3,3,3,2,3),(3,3,3,2),(2,3,3),(3,3),(3)\), all positive and
less than seven. The complements of the distinct label triples are
\(134,135,245,234,035,045,125,023,014,012\), none present in the
list; hence no two vertices meet all edges, and pairing gives \(\tau=3\).

A second construction with \((n,m,\tau)=(14,6,3)\) starts
from \(F_2\) in \eqref{eq:other-example}. Clone one vertex
of each of the four incidence types \(012,034,245,135\).
Each edge label is in exactly two of these four triples,
so every edge grows from size five to size seven.
Cloning preserves intersections and distinctness. A transversal
of the cloned hypergraph projects to one of \(F_2\), and the
original vertices of a transversal of \(F_2\) still meet all
six enlarged edges. Hence the transversal number remains three.
Three vertices have incidence set \(012\) after cloning,
whereas each incidence type in the Lu--Wang example occurs
at most twice. The two examples are therefore nonisomorphic.

For \((13,7,3)\), take the seven lines of the Fano plane on
\(0,1,\ldots,6\):
\[
 012,\quad034,\quad056,\quad135,\quad146,\quad236,\quad245.
\]
The twenty-one point pairs in these triples are distinct:
grouping them by triple gives
\[
 \begin{gathered}
 01,02,12;\quad03,04,34;\quad05,06,56;\quad13,15,35;\\
 14,16,46;\quad23,26,36;\quad24,25,45.
 \end{gathered}
\]
Thus each pair occurs on a unique line, each point is on three
lines, and a fixed line meets exactly \(3\cdot2=6\) other lines,
so any two lines meet in exactly one point.
Replace each point \(i\) by clones \(i,i'\), and for each line
form an edge consisting of both clones of the four points
outside that line. This gives seven eight-edges, any two
intersecting in four clones, and every clone pair is avoided
by an edge (take the line through their underlying points, or
a line through the single underlying point if they coincide).

Remove \(0'\) from the ground set and from the four edges containing
it. In the edges corresponding to lines \(012,034,056\), remove
the additional clone \(3',1',2'\), respectively. These three
clones belong to the indicated edges and are retained elsewhere.
All seven edges now have size seven on thirteen vertices.
They are distinct because their intersections still have size at most
four, and they intersect since any two seven-subsets of a
thirteen-element ground set intersect. Every pair of retained
vertices is still avoided by an edge. Finally the three unprimed
vertices \(0,1,3\) form a transversal: no Fano line contains
all three, and no unprimed vertex was removed during the construction.
This yields \(\tau=3\).

This completes the proof of Theorem~\ref{thm:range}.

\begin{corollary}\label{cor:unrestricted-lower}
For the unrestricted Tuza constants, $c_8\ge1/7$ and $c_{10}\ge4/33$.
\end{corollary}
\begin{proof}
The two doubled designs are uniform, so they also belong to the
unrestricted classes. Their ratios are $3/(14+7)$ and $4/(22+11)$,
respectively. These examples improve on the corresponding lower
bounds $3/22$ and $3/26$ in Table~1 of Lu and Wang~\cite{LW2024}.
\end{proof}

\subsection{Maximum degree at most two or three}\label{sec:degrees}
For $D\ge1$ put
\[
 c^{\II}_{r,D}=\max\left\{\frac{\tau(H)}{n(H)+m(H)}:
 H\in\mathcal I_r,\ \Delta(H)\le D\right\}.
\]
The following results hold for all uniformities. We give proofs
independent of the finite recurrence in Section~\ref{sec:range}.
For $D=1$ the only possible nonempty family
consists of a single edge, giving $c^{\II}_{r,1}=1/(r+1)$. Put
\[
 b_r=\max\left\{\frac1{r+1},\frac2{\ceil{3r/2}+3}\right\}.
\]
The following proof works with a lower bound on edge size.
All constructions establishing sharpness are uniform.

\begin{theorem}\label{thm:degree}
For every positive integer $r$,
\[
 c^{\II}_{r,2}=b_r,\qquad
 c^{\II}_{r,3}=\max\left\{b_r,\frac3{2r+6}\right\}
 =\begin{cases}
 1/(r+1)&1\le r\le3,\\
 2/9&r=4,\\
 3/(2r+6)&r\ge5.
 \end{cases}
\]
The same optima hold if every edge is required to have size at least $r$.
For $r\ge7$, every extremal hypergraph for the second bound is
$r$-uniform and $3$-regular. Its number of edges is four or six.
In particular, $r c^{\II}_{r,3}\longrightarrow 3/2$.
\end{theorem}
\begin{proof}
Write $t=\tau(H)$ and assume $m>0$. If $m=1$ the largest ratio
is $1/(r+1)$, attained by a single edge with no other vertices.
Suppose first that $\Delta\le2$. Pairing gives $t\le\ceil{m/2}$,
and the reverse inequality holds since a vertex meets at most two edges.
Also $2n\ge rm$. For even $m$ this gives
\[
 \frac{t}{n+m}\le\frac{m/2}{rm/2+m}=\frac1{r+2}<\frac1{r+1}.
\]
For odd $m=2h+1$ with $h\ge1$ it gives
\[
 \frac{t}{n+m}\le
 \frac{h+1}{(r+2)h+\ceil{r/2}+1}.
\]
The expression decreases strictly with $h$, since the denominator
increases by $r+2$ at each step and
$(r+2)(h+1)-[(r+2)h+\ceil{r/2}+1]=r+1-\ceil{r/2}>0$.
Its maximum is therefore $2/(\ceil{3r/2}+3)$.

For $r\ge2$ label three edges by $1,2,3$. For even $r=2a$ put
$a$ vertices in each pair of edges, each such vertex in exactly
that pair. For odd $r=2a+1$ use $a+1$ vertices in the pair $12$,
$a$ each in $13$ and $23$, and one private vertex in edge 3.
All three edges have size $r$, all pairs meet, and no point is
common to all three. This gives $n=\ceil{3r/2}$ and $t=2$.
For $r=1$ the single edge already gives $b_r$.

Now suppose $\Delta=3$. Select a vertex meeting three edges,
then pair the remaining edges. Pairing and the degree sum give
\[
 t\le1+\ceil{(m-3)/2}=\floor{m/2},\qquad 3n\ge rm.
\]
It follows that
\[
 \frac{t}{n+m}\le\frac{m/2}{rm/3+m}=\frac3{2r+6}.
\]
For $r=1,2,3,4$ the maximum with $b_r$ is as stated. For $r\ge5$,
the comparison with the three-edge construction is equivalent to
$3\ceil{3r/2}\ge4r+3$. For even $r$ this is $r\ge6$ and for
odd $r$ it is $r\ge3$. At $r\ge5$ equality occurs in this comparison
only at six. Also $3(r+1)>2r+6$ for $r>3$.

Here is a construction attaining the second bound for every $r\ge5$.
Use six edge labels $0,\ldots,5$. A triple lists the edges containing
one vertex. Consider the two lists
\[
 \mathcal A=(012,045,135,234),\qquad
 \mathcal B=(013,124,235,034,145,025).
\]
Choose nonnegative $a$ and positive $b$ with $2a+3b=r$. If $r$ is
odd take $b=1$ and $a=(r-3)/2$. If $r$ is even take $b=2$ and
$a=(r-6)/2$. Use $a$ copies of $\mathcal A$ and $b$ copies of
$\mathcal B$, with different vertices for all occurrences.
Each label appears twice in $\mathcal A$ and three times in
$\mathcal B$. The latter list consists of the translates of $013$
modulo six. Differences $1,2,3$ occur in this triple, so the translates
cover every pair of labels. A pair belongs to at most two translates,
whereas each label belongs to three. Thus the six edges are distinct.

The members of $\mathcal A$ choose one element from each of
$03,14,25$, with an even number of larger elements. Their complements
have odd parity. Each member of $\mathcal B$ contains a whole opposite
pair, so cannot be a complement of a member of $\mathcal A$.
The complements of the members of $\mathcal B$ are
$245,035,014,125,023,134$, none in $\mathcal B$.
Thus two vertices cannot cover all six labels. Pairing gives $t=3$.
There are $4a+6b=2r$ vertices, as required.

Finally let $r\ge7$ and suppose equality holds. The degree-two
bound is strictly smaller. Consequently $m$ is even, $t=m/2$
and $3n=rm$. Both the upper and lower bounds on the incidence
total must be tight. Thus every edge has size $r$ and every vertex
has degree three. Two disjoint incidence triples would meet six
edges and leave $m-6$ edges, giving $t\le2+(m-6)/2<m/2$.
The incidence triples therefore form an intersecting multiset
of size $n=rm/3$, each label occurring $r$ times. We include
an elementary count to bound $m$. Let $p_{ij}$ count occurrences
containing both $i$ and $j$. Since $\sum_{i<j}p_{ij}=3n$,
Cauchy--Schwarz gives
\[
 \frac{9n^2}{\binom m2}\le\sum_{i<j}p_{ij}^2
 =\sum_{A,B}\binom{|A\cap B|}{2}
 \le\frac32\sum_{A,B}(|A\cap B|-1)=\frac32 n(3r-n).
\]
Here $A,B$ range over ordered pairs of occurrences, including
the diagonal. Their intersection has size $1,2$ or $3$, and
$\binom j2\le3(j-1)/2$ for these three values.
For each fixed $A$, its three labels occur $3r$ times in total.
Substituting $n=rm/3$ gives $12\le(m-1)(9-m)$, equivalently
$(m-3)(m-7)\le0$. Since $m$ is even, it equals four or six.
\end{proof}

\subsubsection{Equality at maximum degree three}
\begin{proposition}\label{prop:degree-eq}
For $r\ge7$, the four-edge equality family exists exactly when
$3\mid r$ and is unique up to isomorphism. The six-edge equality
families have the following integer parametrization. Two descriptions
give isomorphic hypergraphs exactly when their multisets of triples
agree after a permutation of the six labels.
\end{proposition}
\begin{proof}
For four labels, group vertices by the one label they miss.
Each group has size $n-r=r/3$, proving necessity and uniqueness.
Conversely four groups of this size give distinct intersecting edges
and no common vertex, and every two vertices from different groups
cover all four labels.

For six labels distinguish 0 and put $W=\{1,2,3,4,5\}$.
For every pair $ij$ in $W$ choose an integer $z_{ij}=z_{ji}$.
Use $z_{ij}^+=\max\{z_{ij},0\}$ copies of $0ij$ and
$z_{ij}^-=\max\{-z_{ij},0\}$ copies of $W\setminus\{i,j\}$.
These are the ten complementary pairs of triples.
Only one member of each pair can occur in an extremal example,
so this encoding loses no information. Set $w_i=\sum_{j\ne i}z_{ij}^+$.
The complete conditions on the integers are
\begin{align}
 &\sum_{j\ne i}z_{ij}=0\quad(i\in W),\qquad
 \sum_{i<j}z_{ij}^+=r,\label{eq:signed}\\
 &1\le w_i\le r-1,\qquad
 1\le r-w_i-w_j+|z_{ij}|\le r-1\quad(i\ne j).\label{eq:pair-sign}
\end{align}
Indeed the $2r$ vertices in an extremal example split evenly according
as their triples contain 0 or avoid it. The number containing label $i$
is $w_i+r-\sum_{j\ne i}z_{ij}^-$. It equals $r$ precisely when
the signed sum at $i$ vanishes. Conversely summing the signed
equations gives $\sum z_{ij}^-=\sum z_{ij}^+=r$.
The pair $0i$ occurs $w_i$ times. The pair $ij$ in $W$ occurs in
$z_{ij}^+$ positive triples and in $r-w_i-w_j+z_{ij}^-$ negative
triples, by inclusion--exclusion. This proves \eqref{eq:pair-sign},
which requires intersection and excludes equal edges.
The absence of complementary triples gives $t=3$ as before.
An isomorphism permutes the edges and preserves all incidence
multiplicities. Conversely, after a suitable permutation of labels,
match vertices of identical type by arbitrary bijections.
\end{proof}

\subsection{The coefficient at maximum degree four}
A congruence correction appears at the next degree. Write
\[
 e_r=\begin{cases}1&r\equiv1\pmod4,\\0&\text{otherwise},\end{cases}
 \qquad N_r=\ceil{7r/4}+e_r .
\]

\begin{theorem}\label{thm:four}
For every positive integer $r$,
\[
 c^{\II}_{r,4}=
 \begin{cases}
 c^{\II}_{r,3}&1\le r\le7,\\[2pt]
 \displaystyle\frac{3}{N_r+7}&r\ge8 .
 \end{cases}
\]
The coefficient remains sharp for intersecting hypergraphs of
minimum edge size at least $r$. In particular $r c^{\II}_{r,4}\to12/7$.
\end{theorem}

We will use the triple case of Lemma~\ref{lem:frac}. An intersecting multiset of
triples in which each label occurs at most $b$ times has, if its
size exceeds $2b$, precisely the seven lines of a Fano plane as
its distinct members. In the next two lemmas the triples arise in
different ways.

\begin{lemma}\label{lem:seven-four}
Suppose $r\ge8$, the minimum edge size is at least $r$, $\Delta\le4$,
$m=7$ and $\tau=3$. Then $n\ge N_r$. For each $r\ge8$ there is
an $r$-uniform intersecting example with $n=N_r$.
\end{lemma}
\begin{proof}
The incidence count $4n\ge7r$ leaves only the case $r=4a+1$,
$a\ge2$, and $n=7a+2$ to exclude. Keep exactly $r$ vertices
in each edge, retaining all seven labels even if two edges now
coincide. A transversal of the trimmed edges would also meet the
original edges. For each vertex $x$, let $B_x$ be the set of
labels of trimmed edges avoiding $x$. These sets intersect pairwise,
since otherwise two vertices would meet all edges.
Every label belongs to exactly $n-r=3a+1$ of the $B_x$.
All sets have size at least three, and
\[
 \sum_x(|B_x|-3)=4n-7r=1.
\]
There are $7a+1$ triples and one four-set $Q$. As
$7a+1>2(3a+1)$, the triples are Fano lines, with repetitions.
For a line $L$ of multiplicity $b_L$, counting incidences with $L$
among the triples gives
\[
 7a+1+2b_L=3(3a+1)-|L\cap Q|.
\]
Indeed each copy of $L$ contributes three and every other triple
contributes one. Thus $|L\cap Q|$ is even. It is positive by
intersection and at most three, so equals two for every line.
Summing over the seven lines gives $14$, whereas each of the
four points of $Q$ is on three lines, giving $12$. This is impossible.

For the construction, take the seven points of a Fano plane as
edge labels. The seven complements of its lines are incidence sets
of seven vertices. Each label occurs four times and each pair twice,
since exactly $3+3-1=5$ lines meet a fixed pair. These sets make
the seven edges distinct and pairwise intersecting. Any two sets
together miss a label because the two corresponding lines meet.
Three sets suffice since three nonconcurrent lines have empty
intersection.

Write $r=4a+s$ with $0\le s\le3$ and begin with $a$ copies of
the seven incidence sets. Add vertices as follows, always taking
subsets of line complements. We specify their label sets.
\begin{itemize}
\item For $s=0$ add nothing.
\item For $s=1$ take the complements of three nonconcurrent lines.
Their union contains all labels. Assign each label to just one of
these sets containing it, discarding it from the others. All three
sets remain nonempty since no two could cover the seven labels.
\item For $s=2$ take the complements of the four lines avoiding
a fixed point $p$. Each other point lies on two of these four
lines and hence in two complements. Remove $p$ from two of the
four complements, leaving it in the other two.
\item For $s=3$ take all but one of the seven complements.
A label in the omitted complement occurs three times among the
six retained sets. Each other label occurs four times. For each of
the latter three labels, remove it from one retained set containing it.
Even if the removals use the same set, it remains nonempty.
\end{itemize}
The numbers of added vertices are $0,3,4,6$, respectively, so
$n=N_r$. Every label now occurs $4a+s$ times, and the original
copies ensure distinct edges, pairwise intersection and a
three-vertex transversal. As each incidence set is contained in
a line complement, no two vertices can meet all edges.
\end{proof}

\begin{lemma}\label{lem:twelve-four}
If $H$ is intersecting, $m=12$, $\tau=5$, $\Delta\le4$ and each edge has size at
least $r$, then $n\ge3r+1$.
\end{lemma}
\begin{proof}
If $n\le3r$, then $12r\le4n$ forces equality. Every vertex
has degree four and every label belongs to $r$ incidence sets.
No two of the four-sets are disjoint, since otherwise two vertices
would meet eight edges and the remaining four could be paired.
Fix one occurrence $A$. Summing over all $3r$ occurrences $B$ gives
\[
 \sum_B(|A\cap B|-1)=4r-3r=r .
\]
The term for $A$ itself is three. Each other term with intersection
size at least two contributes at least one, so at most $1+(r-3)=r-2$
sets meet $A$ in at least two labels. There are at least $2r+2$
sets meeting $A$ in exactly one label. Removing that label from
each gives a multiset of triples on the eight labels outside $A$.
Two disjoint triples would give three vertices, including the vertex
for $A$, meeting ten edges. One additional vertex could meet the
two remaining edges, contrary to $\tau=5$.
Thus the triples intersect pairwise. Every label occurs at most
$r$ times, so Lemma~\ref{lem:frac} puts their union on seven labels.
The eighth label occurs only among the at most $r-2$ other sets,
contradicting its frequency $r$.
\end{proof}

\begin{proof}[Proof of Theorem~\ref{thm:four}]
For $1\le r\le4$ the value in Theorem~\ref{thm:degree} is at least
$1/5$. Whenever a vertex of degree four is deleted, $n+m$ drops by
five and $\tau$ drops by at most one. Repeating until the maximum
degree is at most three proves the same bound at degree four.
For $5\le r\le8$ write $g_r$ for the reciprocal of the claimed
coefficient, so
\[
 (g_5,g_6,g_7,g_8)=(16/3,6,20/3,7).
\]
The lower examples are those of Theorem~\ref{thm:degree} for
$r=5,6,7$ and Lemma~\ref{lem:seven-four} for $r=8$.
For $r\ge9$ put $g_r=(N_r+7)/3$. The four residues of $r$ modulo
four, in order from zero to three, give the values $0,5/4,1/2,3/4$
of $N_r-7r/4$. Thus
\begin{equation}\label{eq:relax-four}
 g_r\le(7r+33)/12\le(2r+6)/3 \qquad(r\ge9).
\end{equation}
The second inequality uses $r\ge9$. As also $g_r\le(2r+6)/3$
for $5\le r\le8$, Theorem~\ref{thm:degree} handles $\Delta\le3$.
For the remainder of the proof let $\Delta=4$, $r\ge5$ and
$t=\tau(H)$. Our goal is $n+m\ge g_rt$.

\paragraph{Counting after deletions.}
Select a vertex of degree four and delete it together with its
incident edges. Repeat while possible, making $h\ge1$ such selections.
Then repeat at degree three, making $k\ge0$ selections.
After the two stages there are $m-4h$ and $m-4h-3k$ edges,
respectively. Pairing the final edges gives
\[
 2t\le 2h+2k+m-4h-3k+1=m-2h-k+1 .
\]
Put $x=m-2t$. Then $2h+k\le x+1$, so $x\ge1$.
Counting incidences before any deletion and after each stage gives
\begin{align}
 n+m&\ge m+rm/4, \label{eq:four-A}\\
 n+m&\ge m+h+r(m-4h)/3,\label{eq:four-B}\\
 n+m&\ge m+h+k+r(m-4h-3k)/2\notag\\
 &\ge m+x+1-h+r(m-3x-3+2h)/2.\label{eq:four-C}
\end{align}
In the last line the expression decreases with $k$ since
$1-3r/2<0$, and we have substituted $k\le x+1-2h$.

\paragraph{Minimum edge sizes five through eight.}
We give a direct argument using just the preceding counts.
Assume $5\le r\le8$. In all lists in this paragraph the entries
are ordered by increasing $r$. Each edge is itself a transversal,
so every edge has size at least $R=\max\{r,t\}$. In particular,
\[
 n+m\ge m+\ceil{Rm/4}.
\]
If $x\ge3$, then $m\ge2t+3$ and
\[
 \frac{n+m}{t}\ge\frac{(R+4)(2t+3)}{4t}
 \ge\frac{(r+4)(2r+3)}{4r}.
\]
For $t\le r$ the first expression on the right decreases with $t$.
For $t\ge r$ it is $(2t+11+12/t)/4$, increasing for $t\ge5$.
The four lower bounds are $117/20,150/24,187/28,228/32$,
each exceeding the corresponding $g_r$.

For $x=1,2$ the inequality $2h+k\le x+1$ forces $h=1$.
If $x=1$, \eqref{eq:four-C} yields
\[
 n+m\ge(r+2)t+2-3r/2.
\]
At $t=4$ the excess over $g_rt$ is respectively $7/6,1,5/6,2$,
and it increases with $t$ since $r+2>g_r$.
For $t=1$ use $n\ge r$ and $m\ge4$. For $t=2,3$ use $m=2t+1$ and the integer incidence bound above.
It gives the entries in the following table, all at least $g_rt$.
\[
 \begin{array}{c|c|rrrr}
 t&m&r=5&r=6&r=7&r=8\\ \hline
 2&5&12&13&14&15\\
 3&7&16&18&20&21
 \end{array}
\]

If $x=2$, \eqref{eq:four-C} gives
$n+m\ge(r+2)t+4-5r/2$. At $t=6$ the excesses are $3/2,1,1/2,2$,
and again they increase with $t$. For $t\le4$ we have
$(n+m)/t\ge(r+4)(2t+2)/(4t)\ge5(r+4)/8\ge g_r$.
For $t=5$ we have $m=12$, and Lemma~\ref{lem:twelve-four} gives
$n+m\ge3r+13$. The four lower bounds $28,31,34,37$ are at
least $5g_r$. This proves all four small cases.

\paragraph{Reduction to three parameter pairs.}
Now suppose $r\ge9$. We prove $12(n+m)\ge(7r+33)t$ except possibly in three cases.
Suppose this stronger estimate fails. Multiply the right sides of
\eqref{eq:four-A}--\eqref{eq:four-C} by 12, subtract $(7r+33)t$
and substitute $m=2t+x$. The resulting expressions have the form
$a(r-9)+b$, with
\[
\begin{array}{c|r|r}
 &a&b\\ \hline
 \eqref{eq:four-A}&3x-t&39x-18t\\
 \eqref{eq:four-B}&t+4x-16h&48x-132h\\
 \eqref{eq:four-C}&5t-12x-18+12h&36t-84x-150+96h
\end{array}
\]
All three expressions are negative, so in each row at least one
entry is negative. The first row gives $t>13x/6$.
The second gives $h>(t+4x)/16$ or $h>4x/11$.
As $(t+4x)/16>37x/96>4x/11$, we always have $h>4x/11$.
The third row gives
\begin{align*}
 h&<\max\{x+3/2-5t/12,\ 7x/8+25/16-3t/8\}\\
 &<\max\{7x/72+3/2,\ x/16+25/16\}.
\end{align*}
For $x\ge6$ both last expressions are at most $4x/11$.
Indeed this follows from $211x\ge1188$ and $53x\ge275$,
respectively. For $1\le x\le5$ both are less than two.
Thus $h=1$, and $4x/11<1$ forces $x=1$ or $2$.
Putting $h=1$ into the third row gives
\[
 t<\max\{(12x+6)/5,\ (84x+54)/36\}.
\]
For $x=1$ this and $t>13/6$ give $t=3$.
For $x=2$ the upper bound is $37/6$ and $t>13/3$, giving
$t=5,6$. Thus $(m,t)=(7,3),(12,5)$ or $(14,6)$.

\paragraph{The exceptional parameters.}
For $(7,3)$ use Lemma~\ref{lem:seven-four}.
For $(12,5)$ Lemma~\ref{lem:twelve-four} gives
\[
 12(n+m)-(7r+33)t\ge12(3r+13)-5(7r+33)=r-9\ge0 .
\]
For $(14,6)$ use $h=1$ and $x=2$ in \eqref{eq:four-C} to obtain
$n\ge\ceil{7r/2}+2$. We need $n\ge2N_r$.
For $r=4a,4a+1,4a+2,4a+3$, the four values of
$\ceil{7r/2}+2-2N_r$ are $2,0,1,1$, respectively.
This proves the assertion in every case. The seven-edge
construction attains equality for all $r\ge8$.
\end{proof}

\subsection{Bounds in terms of the number of vertices}\label{sec:reg-all}
For $r\ge2$, Henning and Yeo~\cite[Conjectures~13 and~19]{HY2024}
proposed the bounds $\tau\le3n/(2r)$ for $3$-regular $r$-uniform
hypergraphs and $\tau\le12n/(7r)$ for $4$-regular $r$-uniform
hypergraphs. Their Proposition~18 uses copies of the complements
of Fano lines to give equality examples for the second bound when
$4\mid r$. Under pairwise intersection we prove both inequalities
under upper bounds on the degrees and lower bounds on the edge
sizes. We also show that their construction exhausts equality for
the second bound in this class.

\begin{theorem}\label{thm:reg-all}
Let $H$ be a nonempty intersecting hypergraph in which each edge has
size at least $r\ge1$.
\begin{enumerate}[label=\textup{(\roman*)}]
\item If $\Delta\le3$, then $2r\tau\le3n$.
Equality holds precisely for the $3$-regular $r$-uniform families
on four or six edge labels described in
Proposition~\ref{prop:degree-eq}, with the same description valid
here at smaller uniformities.
\item If $\Delta\le4$, then $7r\tau\le12n$.
Equality holds precisely when $r=4a$ with $a\ge1$ and $H$ is
obtained by replacing each point of the hypergraph of complements
of Fano lines by $a$ copies, all with the same incidences.
\end{enumerate}
Both numerical factors $3/2$ and $12/7$ are best possible even
in the respective regular uniform classes.
\end{theorem}

\begin{proof}
For a positive integer $b$, replace each vertex by $b$ copies and
replace each edge by the union of the corresponding sets of copies.
Every edge now has size at least $br$. The maximum degree and the
number of edges are unchanged. A transversal projects to a
transversal of $H$, and a transversal of $H$ lifts by choosing
one copy of each selected vertex. Thus the transversal number remains
$t=\tau(H)$. By Theorems~\ref{thm:degree} and~\ref{thm:four}, for
all sufficiently large $b$ the respective estimates are
\[
 t\le\frac{3(bn+m)}{2br+6}
 \quad\text{and}\quad
 t\le\frac{3(bn+m)}{\ceil{7br/4}+7+e_{br}} .
\]
Divide each numerator and denominator by $b$ and let $b\to\infty$.
This gives the two asserted inequalities.

For equality in \textup{(i)}, the same argument with the degree-two
coefficient gives $rt\le4n/3$ when $\Delta\le2$. Thus $\Delta=3$.
Selecting a degree-three vertex and pairing the remaining edges gives
$t\le\floor{m/2}$, and $rm\le3n$. Equality in $2rt\le3n$ forces
$t=m/2$ and $rm=3n$. Thus the family is $r$-uniform and $3$-regular.
Two disjoint incidence triples would allow two vertices to meet six
edges and the remaining $m-6$ edges to be paired, giving $t<m/2$.
Hence the incidence triples intersect. Each label occurs $r$ times,
so Lemma~\ref{lem:frac} gives $rm/3\le2r+\floor{r/3}$ and $m\le7$.
Since $m$ is even and at least three, $m=4$ or $6$. The parameter
description and its converse in Proposition~\ref{prop:degree-eq}
use only these incidence conditions once $m$ is known. In particular,
they apply to every $r$ here. The four-edge example for $r=3$ and
the six-edge examples for all $r\ge5$ show sharpness.

For equality in \textup{(ii)}, part \textup{(i)} gives $\Delta=4$.
Use $h,k,x$ from the two deletion stages in the proof of
Theorem~\ref{thm:four}. These counts apply for every $r\ge1$,
since the factor $1-3r/2$ in \eqref{eq:four-C} is negative.
We have $x=m-2t\ge1$, $2h+k\le x+1$ and $h\ge1$.
From $rm\le4n=7rt/3$ it follows that $x\le t/3$. On the other hand,
\eqref{eq:four-C} gives
\[
 \frac{7rt}{12}=n\ge x+1-h+\frac r2(2t-2x-3+2h)
 >r(t-x-1/2).
\]
The strict inequality uses $x+1-h\ge h\ge1$. Consequently
\[
 5t/12-1/2<x\le t/3 .
\]
These inequalities require $t<6$, and $x\ge1$ requires $t\ge3$.
For $t=4,5$ the lower bound is greater than one and the upper
bound is less than two. Thus $t=3$, $x=1$ and $m=7$.
Now $4n=7r=rm$ forces $4$-regularity and $r$-uniformity.
In particular $r=4a$ and $n=7a$.

The complements of the incidence sets on the seven labels are
$7a$ triples. They intersect since $t=3$, and every label occurs
$n-r=3a$ times. As $7a>2(3a)$, Lemma~\ref{lem:frac} shows that
the distinct triples are the lines of a Fano plane. For a line
of multiplicity $b_L$, counting incidences with its three labels
gives $7a+2b_L=9a$. Thus $b_L=a$ for every line. Regard the seven lines as points of the dual plane. The triples
containing a particular label are the pencil of lines through
that point. The corresponding edge therefore consists of all
copies of points outside that dual line, with
each point repeated $a$ times. The dual is again a Fano plane
since each pair of lines meets in a unique point.
Conversely no two points of these enlarged line complements meet
all seven edges, while three points projecting to a noncollinear
triple do. This gives $t=3$ and $7rt=12n$.
\end{proof}

\begin{corollary}\label{cor:west}
Every nonempty intersecting hypergraph with minimum edge size at
least $r\ge2$ and $\Delta\le3$ satisfies the West bound
$\tau\le n/r+m/6$ from \cite[Conjecture~12]{HY2024}.
\end{corollary}
\begin{proof}
A vertex of degree three and subsequent pairing give
$\tau\le\floor{m/2}$ when $\Delta=3$. Since $n/r\ge m/3$, the claim
follows. When $\Delta\le2$ and $m\ge3$, we have $n/r\ge m/2$ and
$\tau\le\ceil{m/2}\le(m+1)/2\le2m/3\le n/r+m/6$.
If $m=1,2$ then $\tau=1$ and $n\ge r$.
\end{proof}

Theorem~\ref{thm:reg-all} and Corollary~\ref{cor:west} also hold
if edges may be repeated. Deleting repeated copies preserves $n$
and $\tau$ and cannot increase either the maximum degree or the
right side of the West bound. In either equality case of
Theorem~\ref{thm:reg-all} the simplified family is regular of
degree equal to the allowed maximum, so no repeat can be restored.

\subsection{Fixed edge count or transversal number}
We next bound the size of every pairwise intersection and allow
the degrees to vary. One vertex for each of several copies of
a pair of edge labels gives the sharp examples.
\begin{proposition}\label{prop:lambda}
Let $m\ge2$, $\lambda\ge1$ and $r\ge\lambda(m-1)$ be integers,
with $r>\lambda$ if $m=2$. Among intersecting $r$-uniform hypergraphs
with $m$ edges and $|e\cap f|\le\lambda$ for distinct edges,
\[
 \max_H\frac{\tau(H)}{n(H)+m}=
 \frac{\ceil{m/2}}{(r+1)m-\lambda\binom m2}.
\]
The maximizer is unique up to isomorphism.
\end{proposition}
\begin{proof}
Put $U=\bigcup E(H)$. Counting pairs of edges at each vertex gives
\[
 rm-|U|=\sum_{x\in U}(d(x)-1)\le\sum_{x\in U}\binom{d(x)}2
 =\sum_{\{e,f\}} |e\cap f|\le\lambda\binom m2 .
\]
Use $n\ge|U|$ and Lemma~\ref{lem:pair} for the upper bound.
For every pair of labels take $\lambda$ vertices in exactly those
two edges, and add $r-\lambda(m-1)$ private vertices to each edge.
The hypotheses ensure that the edges are distinct. All vertex
degrees are at most two, giving $\tau=\ceil{m/2}$.
Equality requires no isolates, equality at every pair, and
$\binom{d(x)}2=d(x)-1$ at every vertex of positive degree.
Thus only degrees one and two occur and all multiplicities are forced.
\end{proof}

\begin{corollary}\label{cor:fixedtotal}
Let $t\ge2$, $\lambda\ge1$ and $r\ge2\lambda(t-1)$ be integers.
Among intersecting $r$-uniform hypergraphs with $\tau=t$ and
$|e\cap f|\le\lambda$ for distinct edges, the exact maximum is
\[
 \max_H\frac{\tau(H)}{n+m}
 =\frac{t}{(2t-1)(r+1-\lambda(t-1))}.
\]
It is attained only by the construction of
Proposition~\ref{prop:lambda} on $2t-1$ labels.
In particular, when $\lambda=1$ this gives the exact maximum in the
linear intersecting class for every $2\le t\le\floor{(r+2)/2}$.
\end{corollary}
\begin{proof}
Pairing gives $m\ge2t-1$. Select any $s=2t-1$ edges.
The union count in Proposition~\ref{prop:lambda} gives
$n\ge rs-\lambda\binom{s}{2}$ for these edges, independently
of their own transversal number. Hence
$n+m\ge(r+1)s-\lambda\binom{s}{2}=s(r+1-\lambda(t-1))$.
Equality forces $m=s$ and equality in the union count.
The pair construction has $\tau=\ceil{s/2}=t$ and is unique
by the equality argument in that proposition.
\end{proof}

\subsection{Transversals of size at most two}
\begin{proposition}\label{prop:two}
For every $r\ge2$,
\[
 \max_{\substack{H\in\mathcal I_r\\ \tau(H)\le2}}
 \frac{\tau(H)}{n+m}=\frac{2}{r+1+\ceil{2\sqrt r}}.
\]
The same formula holds with $\tau=2$ in place of $\tau\le2$.
\end{proposition}
\begin{proof}
If $\tau=2$ put $a=n-r$. The edge complements cover the vertex set,
since no single vertex is a transversal. Thus $ma\ge n=r+a$,
or $(m-1)a\ge r$. Both $m-1$ and $a$ are positive integers.
Consequently
\[
 n+m=r+1+a+(m-1)\ge r+1+\ceil{2\sqrt r}.
\]
For $\tau=1$ the ratio is at most $1/(r+1)$, which does not exceed
the displayed bound since $2\sqrt r\le r+1$.

For equality put $b=\ceil{\sqrt r}$ and $a=\ceil{r/b}$.
Since $(b-1)^2<r\le b^2$, we have $a=b-1$ when $r\le b(b-1)$
and $a=b$ otherwise. In the first interval
$2b-2<2\sqrt r<2b-1$. In the second,
$r\ge b(b-1)+1>(b-1/2)^2$ gives $2b-1<2\sqrt r\le2b$.
Thus $a+b=\ceil{2\sqrt r}$. In both cases $(b-1)a<r\le ba$.
On $r+a$ vertices choose $b$ disjoint $a$-sets. There remain
$r-(b-1)a$ vertices, between one and $a$. Place these in one last
$a$-set, filling it with earlier vertices as necessary. This last
set is distinct from the first $b$ sets. Their $b+1$ complements
are distinct $r$-sets and intersect since $a<r$.
Their total intersection is empty. A remaining vertex and a vertex
outside the last $a$-set meet all these complements, giving $\tau=2$.
The construction has $n+m=r+1+a+b$.
\end{proof}

\subsection{Asymptotic coefficients at prescribed density}\label{sec:densityproof}
There is a useful observation about Alon's lower bound. In the
construction of~\cite[Section~3]{Alon1990}, $r$ independent uniform
$r$-sets are sampled on $N=\ceil{r\log r}$ vertices. The probability
of a disjoint pair is at most
\[
 \binom r2\frac{\binom{N-r}{r}}{\binom Nr}
 \le\binom r2\exp(-r^2/N)=o(1),
\]
since $r^2/N\sim r/\log r$. The probability of a repeated set
is at most $\binom r2/\binom Nr\le r^2(r/N)^r=o(1)$.
Alon's lower bound on $\tau$ holds with probability $1-o(1)$
in the same experiment. This already yields
$c_r^{\II}\sim c_r$ at a density tending to zero. To treat a prescribed
positive density we vary the sampling parameters below.

\begin{theorem}\label{thm:asymptotic}
As \(r\to\infty\), \(c_r^{\II}\sim q_r\sim c_r\sim(\log r)/r\).
Let \(b_r^{\II}\) be the supremum of \(\tau/n\) over
\(H\in\mathcal I_r\) with \(m=n\). Then
\(b_r^{\II}\sim(\log r)/r\).
More precisely, for each fixed $\rho\ge0$ and every sequence of
$r$-uniform hypergraphs with $m/n\to\rho$,
\[
 \limsup_{r\to\infty}
 \frac{r\tau}{(n+m)\log r}\le \frac{1}{1+\rho}.
\]
Each of two classes, intersecting hypergraphs and linear hypergraphs
with disjoint edges allowed, admits examples attaining the limit
$1/(1+\rho)$ with $d(x)=(1+o(1))rm/n$ uniformly in $x$.
If $\rho>0$ is rational, the examples may have $m/n=\rho$ exactly
for every sufficiently large $r$.
\end{theorem}
\begin{proof}
We first prove the upper bound. Work with \(r\ge3\), so
\(0<(\log r)/r<1\).
In Alon's selection argument~\cite{Alon1990}, each vertex is included
independently in a set \(S\) with probability \(p=(\log r)/r\).
Add one vertex from each edge disjoint from \(S\).
The resulting set is a transversal, and its size is at most
\(|S|\) plus the number of missed edges. Each edge is missed with
probability \((1-p)^r\le e^{-rp}=1/r\), because \(1-p\le e^{-p}\).
By linearity of expectation, the expected size of \(S\) is
\(np\), and the expected number of missed edges is
\(m(1-p)^r\). The minimum size of a transversal is at most the
size of the constructed transversal for every outcome, so
\begin{equation}\label{eq:random-upper}
 \tau(H)\le np+m(1-p)^r\le\frac{n\log r+m}{r}.
\end{equation}
Since \(\log r>1\), we have \(n\log r+m\le(n+m)\log r\).
Dividing \eqref{eq:random-upper} by \(n+m\) and taking the
supremum gives \(c_r\le(\log r)/r\).
Along a sequence with \(m/n\to\rho\ge0\), it also gives
\[
 \frac{r\tau}{(n+m)\log r}
 \le\frac{1+(m/n)/\log r}{1+m/n}.
\]
The right-hand side tends to \(1/(1+\rho)\).

For the lower bounds put $L=\log r$ and $\ell=\log L$.
We use two sizes of ground set. Put $X=r^2/(6L)$ in the intersecting
construction and $X=r^{12}$ in the linear construction. Take
$N=\floor X$ vertices and an intended edge count $M$ given by
\[
 M=\begin{cases}
  \ceil{N/L}&\rho=0,\\
  \floor{\rho N}&\rho>0 .
 \end{cases}
\]
If $\rho=a/b>0$ with $a,b$ positive integers, replace $N$ by
$b\floor{X/b}$ and take $M=aN/b$. This enforces the ratio exactly.
In all cases $N\sim X$, $M\ge N/L$ for large $r$, $M=O(N)$
and $M/N\to\rho$. Sample $M$ independent uniform $r$-subsets
of the $N$ vertices. We first prove two properties common to
both choices of $X$.

\paragraph{Degrees and transversals.}
We can require all vertex degrees to be close to their common
mean $\mu=rM/N$. Indeed, the number $Z$ of samples containing a
fixed point is binomial with parameters $M$ and $r/N$. For
$|s|\le1$,
\[
 \mathbb E e^{s(Z-\mu)}
 =e^{-s\mu}(1+(r/N)(e^s-1))^M
 \le e^{\mu(e^s-1-s)}\le e^{\mu s^2}.
\]
Here $1+u\le e^u$ and the absolute sum of the terms of order
at least two in the exponential series is at most $(e-2)s^2$.
Put $\delta=r^{-1/4}$. Markov's inequality at $s=\delta/2$
and $s=-\delta/2$ bounds the probability of $|Z-\mu|\ge\delta\mu$
by $2\exp(-\delta^2\mu/4)$. Since $\mu\ge r/L$ and
$\log N=O(L)$, a union bound over the $N$ points gives
probability $o(1)$ for any such deviation.

Let $T=\floor{N(L-3\ell)/r}$. The probability $u$ that a sample
misses a particular $T$-set satisfies
\[
 u=\frac{\binom{N-T}{r}}{\binom Nr}
  =\prod_{i=0}^{r-1}\left(1-\frac{T}{N-i}\right).
\]
Since $(r+T)/N=O(L/r)$, all factors are positive for large $r$.
The function $\log(1-z)+z/(1-z)$ vanishes at zero and has
derivative $z/(1-z)^2\ge0$ on $[0,1)$. Applying the resulting
inequality to every factor gives
\[
 \log u\ge-\sum_{i=0}^{r-1}\frac{T}{N-i-T}
 \ge-\frac{rT}{N-r+1-T}
 \ge-(L-3\ell)(1+O(L/r)).
\]
Hence $u\ge(L^3/r)(1-O(L^2/r))$ and
$Mu\ge (N/r)(L^2-O(L^4/r))$. Conversely, for $t=N(L-3\ell)/r$,
\[
 \log\binom NT\le T\log(eN/T)\le t\log(eN/t)
 \le (N/r)(L-3\ell)(L+1).
\]
The first inequality follows from
$\binom NT(T/N)^T\le(1+T/N)^N\le e^T$, the second from the
monotonicity of $z\log(eN/z)$ on $(0,N]$, and the third from
$L-3\ell\ge1$. Since
$L^2-(L-3\ell)(L+1)=3L\ell-L+3\ell$ and $L^4/r=o(1)$, we have
$Mu-\log\binom NT\to\infty$.
By independence the probability of a transversal of size $T$
is at most
\[
 \binom NT(1-u)^M\le \exp\left(\log\binom NT-Mu\right)=o(1).
\]
A smaller transversal could be enlarged to a $T$-set. Thus,
with probability $1-o(1)$ the sampled family has transversal
number greater than $N(L-3\ell)/r$.

\paragraph{Pairwise intersection.}
When $X=r^2/(6L)$, the probability that two samples are disjoint is
\begin{equation}\label{eq:disjoint-samples}
 \frac{\binom{N-r}{r}}{\binom Nr}
 =\prod_{i=0}^{r-1}\left(1-\frac{r}{N-i}\right)
 \le e^{-r^2/N}\le r^{-6}.
\end{equation}
The probability of coincident samples is $1/\binom Nr\le(r/N)^r$,
since $(N-i)/(r-i)\ge N/r$ for $0\le i<r$.
As $M=O(r^2/L)$ and $r/N\le1/2$ for large $r$,
$\binom M2(r^{-6}+(r/N)^r)=o(1)$. Thus some sample is simple,
intersecting and has both properties proved above.

\paragraph{Linearity with disjoint edges allowed.}
When $X=r^{12}$, call two sample indices a bad pair if their
sets meet in at least two points. Conditional on the first set
the probability of a bad pair is at most
\[
 \pi_r=\binom r2\frac{r(r-1)}{N(N-1)}=O(r^4/N^2),
\]
by considering the pairs contained in the first set. The expected
number of bad pairs is $O(M^2\pi_r)=O(r^4)$. By Markov's inequality,
with probability $1-o(1)$ there are at most $r^5$ such pairs.

We claim that with probability $1-o(1)$ the unions of the two
sets in different bad pairs are disjoint. Two bad pairs sharing an
index occur with probability at most $(\pi_r)^2$ for fixed indices,
by conditioning on the common set. Their total contribution is
$O(M^3(\pi_r)^2)=O(r^8/N)$. For four distinct indices, condition
on both pairs being bad. The two unions are independent and
each has size at most $2r$. By symmetry each given point belongs
to the second union with probability at most $2r/N$.
Thus the conditional probability of an intersection is at most
$4r^2/N$. Summing gives $O(M^4(\pi_r)^2r^2/N)=O(r^{10}/N)$.
Both estimates tend to zero, proving the claim.

Fix a sample with all these properties. Delete one member of
each bad pair. The remaining sets form a simple linear family
and each vertex loses at most one incidence. Restore the original
edge count by adding the same number of pairwise disjoint new
$r$-sets, using only existing points. Construct each new set one
point at a time. Avoid the at most $r^6$ points in previously
added sets and all points already chosen for the current set.
For each chosen point forbid the other points on every retained
edge through it. This excludes at most $r\cdot O(r)\cdot r=O(r^3)$
further points, since the retained degrees are at most
$(1+\delta)\mu=O(r)$. As $N\sim r^{12}$, there is always a choice.
No new set meets a retained edge twice, and each point gains at
most one incidence. Thus all degrees are still $(1+o(1))\mu$.
Deleting a set lowers the transversal number by at most one,
and adding sets cannot lower it. The total possible loss $r^5$
is $o(N/r)$ in this construction.

\paragraph{Taking limits.}
In either class we have $n=N$, $m=M$ and
\[
 \frac{r\tau}{N+M}\ge
 \frac{L-3\ell-o(1)}{1+M/N}.
\]
Dividing by $L$ and applying \eqref{eq:random-upper} gives the
claimed limit. At $\rho=0$, $M/N=1/L+O(1/N)$, so each construction
also gives $r\tau/(N+M)\ge L-3\ell-1-o(1)$.

At $\rho=0$ the two constructions and \eqref{eq:random-upper}
give $c_r^{\II}\sim q_r\sim c_r\sim(\log r)/r$.
At $\rho=1$ the first construction has $M=N$. Since
$\tau/n=2\tau/(n+m)$ for $n=m$, we get $b_r^{\II}\sim(\log r)/r$.
\end{proof}

In particular there is no absolute constant \(C\) such that
\(\tau\le C(n+m)/r\) throughout the intersecting class.

\subsection{Prescribing every degree}\label{sec:switch}

Tuza~\cite{tuza-reg} asked how large $\tau/n$ can be in a
$d$-regular $r$-uniform hypergraph. Write $\theta_{d,r}$ for
this supremum, with the degree as the first index. Henning
and Yeo~\cite[Problem~1, Theorems~20 and~21]{HY2024} studied
this problem allowing repeated edges. In particular, if $d$ and $r$
are polynomially bounded in each other and tend to infinity, their
results give $\theta_{d,r}\sim(\log d)/r$. Here we use their
observation following Corollary~22 that the exponent $1000$ in
Theorem~21 can be replaced by any fixed positive exponent.
Their lower bound
uses independent random partitions. Each partition contains
disjoint edges, and different partitions may introduce a pair of
edges meeting twice. We impose either of the two restrictions
while preserving every degree.

The incidence graph has the vertices and edge labels in opposite
parts, with adjacency given by membership. It has no $4$-cycle
precisely when the hypergraph is linear. The girth of a graph is
the length of its shortest cycle, with value $+\infty$ for a forest.

\begin{theorem}\label{thm:reg-switch}
Fix $0<a<b$. For all sufficiently large $r$ and each integer
$r^a\le d\le r^b$, there are simple $d$-regular $r$-uniform
hypergraphs under either of the following conditions.
\begin{enumerate}[label=\textup{(\roman*)}]
\item The edges are pairwise intersecting.
\item The incidence graph has girth at least $g$, for any
prescribed integer $g=g(r)\ge6$.
\end{enumerate}
In each case the examples satisfy
\begin{equation}\label{eq:switch-low}
 \frac{r\tau}{n}>\log d-\log\log d-\log\log r.
\end{equation}
Every $d$-regular $r$-uniform hypergraph in this range satisfies
$r\tau/n\le\log d+1$.
\end{theorem}

\begin{proof}
Choose each vertex independently with probability $p$ and add
one vertex of every missed edge. The expected number chosen,
including additions, is at most $np+m(1-p)^r$. Putting
$p=(\log d)/r$ and using $m=nd/r$ proves the upper bound since
$(1-p)^r\le e^{-rp}=1/d$.

\paragraph{The two probability spaces.}
We allow an average degree $D=Mr/N\in[r^a,r^b]$ with $N$ vertices
and $M$ edge labels. Prescribe each vertex degree to be $\floor D$
or $\ceil D$, with sum $I=Mr=ND$. Write $\Delta=\ceil D$,
$B=\max\{r,\Delta\}$ and $K=100(b+2)$. In case (i) choose
$N\sim r^2/(K\log r)$. In case (ii) take $N$ so large that
$4B^{g+2}\le I/r$. For $D=d$ choose $N$ a multiple of $r$ and
$M=Nd/r$. In (i) rounding to a multiple of $r$ changes $N$ by
$o(N)$.

Use a uniform random zero-one matrix with $M$ labelled rows of sum
$r$ and $N$ columns with the prescribed sums. In (ii) restrict
the sample space to matrices of incidence girth at least $g$.
We identify each row with its set of columns. Initially, without
the girth condition, a matrix exists by reading $Mr$ consecutive
terms of the cyclic list $1,\ldots,N,1,\ldots$ in groups of $r$,
then permuting columns. The entries in a group are distinct since
$N\ge r$.

We justify the girth restriction by a degree-preserving switch.
For background on short cycles in random regular bipartite graphs,
see McKay, Wormald and Wysocka~\cite{mww}. We write $ex$ for an incidence of row $e$ and column $x$.
If $ex$ is a row--column
edge, at most $4B^{g+2}$ incidences have an endpoint at distance
at most $g$ from $e$ or $x$, since a ball has at most
$1+B+\cdots+B^g\le2B^g$ vertices. For a remaining incidence $fy$
replace $ex,fy$ by $ey,fx$. The new edges were absent.
If the old girth was $h$, a new cycle using just one new edge has
length greater than $g$. If it uses both, deleting them leaves
two paths. Either a path joins the two distant endpoint sets,
or the paths join $e$ to $x$ and $f$ to $y$. In the latter case
each path has length at least $h-1$, by closing it with the
corresponding old edge. Thus a cycle of this last type has length at least $2h$.
If $h<g$, take $ex$ on a shortest cycle. This strictly decreases
the number of cycles of length $h$ and creates none shorter.
Repeating gives girth at least $g$. Once reached, that condition
is preserved by every such switch.

\paragraph{A conditional estimate.}
Fix a set $T$ of $t$ columns. Condition on any collection of rows
other than $e$ meeting $T$, provided this event has positive
probability. Let $A_j$ count the admissible matrices with
$|e\cap T|=j$. For $x\in e\cap T$ perform the switch above with
$y\notin T$. The other row $f$ gains a member of $T$, so every
previous requirement is preserved. In (i) exclude incidences
with $y\in e$ or $x\in f$, at most $2r\Delta$ choices. In (ii)
exclude those close to $ex$ as above. Write $Q=2r\Delta$ in (i)
and $Q=4B^{g+2}$ in (ii). There are at least
$j(I-t\Delta-Q)$ forward choices. In reverse there are at most
$r$ choices for $y\in e$ and $t\Delta$ choices for the incidence
$fx$ with $x\in T$. The two marked incidences determine the inverse.
Thus, whenever the denominator is positive,
\begin{equation}\label{eq:sw-rec}
 j A_j\le \lambda A_{j-1},\qquad
 \lambda=\frac{rt\Delta}{I-t\Delta-Q}.
\end{equation}
Iteration gives $A_j\le A_0\lambda^j/j!$ and hence
$\sum_j A_j\le A_0 e^\lambda$. The conditional chance
that $e$ misses $T$ is at least $\exp(-\lambda)$. Applying this
estimate one row at a time gives
\[
 \Pr(T\text{ meets every row})\le (1-e^{-\lambda})^M
       \le \exp(-M\exp(-\lambda)).
\]
If a conditioning event has probability zero the assertion is
immediate. No independence of rows is used.

\paragraph{Excluding small transversals.}
Put $U=\log r$, $L=\log D$, $s=L-\log L-\log U$ and
$t=\floor{Ns/r}$. Here $aU\le L\le bU$, so $s>1$ eventually.
We have $t\Delta/I=O(U/r)$, $Q/I=O(U/r)$ and
$\Delta/D\le1+1/D$. Hence
\[
 \lambda\le s\bigl(1+O(1/D+U/r)\bigr)
           \le s+O(U/D+U^2/r).
\]
Since $LU(U/D+U^2/r)=o(1)$ and $e^{-s}=LU/D$, it follows that
\[
 Me^{-\lambda}\ge (N/r)(LU-o(1)).
\]
On the other hand, $\binom Nt\le(eN/t)^t$ by the binomial theorem
applied to $(1+t/N)^N$, and $z\log(eN/z)$ is increasing for $0<z<N$.
Thus
\[
 \log\binom Nt\le(N/r)s\log(er/s)\le (N/r)s(U+1).
\]
The difference $LU-s(U+1)=(U+1)(\log L+\log U)-L$ tends to
infinity. A union bound shows that with probability $1-o(1)$
no $t$ columns meet every row. Any smaller transversal could be
enlarged to $t$ columns. This proves the strict lower bound with
$D$ in place of $d$. In (ii) repeated rows would create a $4$-cycle,
so this completes that case.

\paragraph{Ensuring intersection and distinctness.}
In (i) fix two different row labels $e,f$. Let $P_j$ count
matrices with $|e\cap f|=j$. A switch involving three rows
increases $j$ without changing $f$. Choose $x\in e\setminus f$,
$y\in f\setminus e$ and a row $u\ne f$ containing $y$. Then
$u\ne e$. Choose an incidence $vz$ with $v\notin\{e,f,u\}$,
$x\notin v$ and $z\notin u$. Replace
\[
 ex,\ uy,\ vz \quad\text{by}\quad ey,\ uz,\ vx .
\]
All three new entries were zero. There are at least
$I-3r-2r\Delta$ choices for $vz$, since rows through $x$ and
columns in $u$ each exclude at most $r\Delta$ incidences. In
reverse choose $y\in e\cap f$ and the ordered incidences $uz,vx$.
This gives
\[
 P_j(r-j)^2(\floor D-1)(I-3r-2r\Delta)
 \le P_{j+1}(j+1)I^2.
\]
Let $J=\floor{r^2/(16N)}=O(\log r)$. For $0\le j<J$,
$r-j\ge r/2$ and
$(\floor D-1)(I-3r-2r\Delta)\ge DI/2$ for large $r$, since
$D\to\infty$ and $r\Delta/I=O(r/N)=o(1)$.
Hence $P_{j+1}\ge P_j r^2/(8N(j+1))\ge2P_j$.
Thus $\Pr(e\cap f=\varnothing)\le2^{-J}$.
As $M=O(r^{b+1})$ and $J\sim K\log r/16$, our choice of $K$
gives $M^2 2^{-J}=o(1)$.

For repeated rows, condition on the actual set in row $f$ and use
\eqref{eq:sw-rec} with that set as $T$. A forward switch cannot
change $f$, because its second incidence uses a column outside $T$.
Now $t=r$, $\lambda=O(r^2/N)=O(\log r)$, and
\[
 \Pr(e=f\text{ as sets}\mid f)\le\lambda^r/r!
 \le(\exp(1)\lambda/r)^r=o(M^{-2}),
\]
where the factorial
bound follows by integrating $\log x$ from $1$ to $r$.
A union bound over all pairs completes (i).
\end{proof}

\paragraph{Fractional covers.}
For a $d$-regular $r$-uniform hypergraph, let $\tau^*$ minimize $\sum_x w_x$
over nonnegative vertex weights summing to at least one on
each edge. We have $\tau^*=n/r$. Indeed, assigning $1/r$ to each
vertex is feasible, and summing the edge constraints gives
$d\sum_x w_x\ge m$. Thus Theorem~\ref{thm:reg-switch} attains the
logarithmic factor in the covering bound of Lov\'asz~\cite{lovasz}
to first order under either condition alone. With both conditions,
Theorem~\ref{thm:profile} and Lemma~\ref{lem:linear-incidence} instead
give $\tau/\tau^*\to1$ along every regular sequence with
$r\to\infty$.

\paragraph{Consequences at prescribed density.}
In Theorem~\ref{thm:asymptotic} we may in fact require exact
regularity when $m/n\to\rho$. Take $d=\floor{\rho r}$ when
$\rho>0$ and $d=\ceil{r/\log r}$ when $\rho=0$. Then $m/n=d/r$,
$\log d\sim\log r$, and Theorem~\ref{thm:reg-switch} gives
$r\tau/n\sim\log r$ under either of the two conditions separately.
For rational $\rho>0$ and exact density $m/n=\rho$, choose $N$
divisible by its denominator and take $M=\rho N$ in the proof.
Then $D=\rho r$ and every vertex has degree $\floor D$ or
$\ceil D$. This is best possible when $D$ is not integral, since
an exactly regular family would have degree $D$.

\subsection{Degree bounds and fractional set covers}\label{sec:anydegree}
The preceding exact formulas suggest considering the limit for any
fixed degree bound. It can be expressed using a set cover problem
in which the uniformity parameter no longer occurs.

Let $\mathcal F$ be a family of nonempty subsets of a finite
nonempty set $X$, containing all singletons and all pairs of $X$.
Write $\sigma(\mathcal F)$ for the minimum number of members whose
union is $X$. Its fractional counterpart is
\[
 \sigma^*(\mathcal F)=
 \min\left\{\sum_{A\in\mathcal F}w_A:
 w_A\ge0,\quad\sum_{A\ni i}w_A\ge1\quad(i\in X)\right\}.
\]
An optimum exists, since one can restrict all weights to $[0,1]$.
For $D\ge2$ let $\Gamma_D$ be the supremum of
$\sigma(\mathcal F)/\sigma^*(\mathcal F)$ over the above families
with $|A|\le D$ for every $A\in\mathcal F$, allowing any finite $X$.

\begin{theorem}\label{thm:gap}
For every $D\ge2$,
\[
 (r+1)c^{\II}_{r,D}\le \Gamma_D\le\sum_{i=1}^{D}\frac1i,\qquad
 \lim_{r\to\infty}r c^{\II}_{r,D}=\Gamma_D.
\]
In particular $\Gamma_2=4/3$, $\Gamma_3=3/2$ and $\Gamma_4=12/7$.
If both parameters may vary, then, uniformly as $\min\{r,D\}\to\infty$,
\[
 c^{\II}_{r,D}=(1+o(1))\frac{\log\min\{r,D\}}{r}.
\]
Consequently $\Gamma_D\sim\log D$ as $D\to\infty$.
\end{theorem}

\begin{proof}
\textbf{From transversals to covers.}
On the set $X$ of $m$ edge labels form the family of nonempty
incidence sets of an intersecting $r$-uniform hypergraph with
$\Delta\le D$. Close this family under taking nonempty subsets.
Every pair occurs by intersection. A cover by the resulting sets
can be replaced, set by set, by a cover using the same number
or fewer of the original incidence sets. It follows that
$\sigma=\tau$. Giving weight $1/r$ to each occurrence of each
original incidence set, combining identical sets, covers every
label to weight one. Thus $\sigma^*\le n/r$.
The singleton cover gives $\sigma^*\le m$ as well. Hence
$n+m\ge(r+1)\sigma^*$, proving the first comparison.

\paragraph{A bound for the fractional gap.}
We give the standard greedy set cover argument
of Lov\'asz and Chv\'atal~\cite{lovasz,greedy}.
At each step choose a member covering the largest possible number
$b$ of yet uncovered labels and charge $1/b$ to each newly covered
label. Each choice has total charge one. Order the $a$ labels
in a fixed member $A$ by the time of first coverage, breaking
ties arbitrarily. When label number $i$ is covered, the greedy
choice covers at least $a-i+1$ new labels because $A$ was available
with at least that many. Thus $\sum_{i\in A}p_i\le\sum_{j=1}^a1/j$
for the charges $p_i$. For an optimal fractional cover,
\[
 \sigma\le\sum_i p_i\le\sum_i p_i\sum_{A\ni i}w_A
 =\sum_A w_A\sum_{i\in A}p_i
 \le\sigma^*\sum_{j=1}^D 1/j .
\]
This proves finiteness of the supremum.

\paragraph{From a fractional cover to uniform edges.}
Fix an admissible $\mathcal F$ and optimal weights $w_A$.
Use its ground set as edge labels. Keep one vertex with incidence
set $A$ for each $A\in\mathcal F$. These retained vertices
guarantee pairwise intersection and distinguish all edges by
singletons. Let $b_i$ count retained vertices containing label $i$.
For $r\ge\max_i b_i$ add $\ceil{r w_A}$ further vertices of each
type $A$. Each label occurs at least $r$ times in the added
vertices. For each label $i$, keep exactly $r-b_i$ of its added
occurrences, deleting that label from all other added sets.
Remove empty sets. The resulting hypergraph is $r$-uniform and
has maximum degree at most $D$. Its transversal number is exactly
$\sigma$, since the initial sets remain present and each new
incidence set is contained in an initial one. Also
\[
 n\le|\mathcal F|+\sum_A\ceil{rw_A}\le r\sigma^*+2|\mathcal F|.
\]
It follows that
\[
 r c^{\II}_{r,D}\ge
 \frac{r\sigma}{r\sigma^*+2|\mathcal F|+|X|}
 \longrightarrow\frac{\sigma}{\sigma^*}
 \quad\text{for this fixed family}.
\]
Taking the supremum after the limit inferior proves the identity.
The small values now follow from Theorems~\ref{thm:degree}
and~\ref{thm:four}.

\paragraph{Both parameters growing.}
Put $u=\min\{r,D\}$. The harmonic sum is at most $1+\log D$,
by comparison with the integral of $1/x$ on $[1,D]$.
Together with \eqref{eq:random-upper}, this gives
$r c^{\II}_{r,D}\le\min\{1+\log D,\log r\}\le1+\log u$
for $r\ge3$.

Use the intersecting construction in the proof of
Theorem~\ref{thm:asymptotic} at uniformity $s$ and density tending
to zero. It has $N=\floor{s^2/(6\log s)}$ vertices,
$M=\ceil{N/\log s}$ edges and $\tau>N(\log s-3\log\log s)/s$.
Since all degrees are $(1+o(1))sM/N$ uniformly and $M/N=o(1)$,
its maximum degree is at most $s$ for all sufficiently large $s$.

For the given $r,D$, put $q=\ceil{r/u}$, $s=\floor{r/q}$
and $a=r-qs$. Then $u/2-1\le s\le u$, since
$r/u\le q\le 2r/u$, and $0\le a<q$.
Replace each vertex of the example at $s$ by $q$ copies with
the same incidence set and add $a$ private vertices to each edge.
The resulting edges have size $qs+a=r$ and the maximum degree
is at most $s\le D$. A transversal of the old example lifts
by choosing one copy per selected vertex. Conversely a selected
private vertex can be replaced by an old vertex of its edge,
and the selected copies project to old vertices. Thus $\tau$
is unchanged. There are $qN+aM$ vertices and $M$ edges. Hence
\[
 r c^{\II}_{r,D}\ge
 \frac{r N(\log s-3\log\log s)}{s(qN+(a+1)M)}
 \ge\frac{\log s-3\log\log s}{1+M/N}.
\]
The last step uses $r\ge qs$ and $a+1\le q$.
Since $\log s=\log u+O(1)$ and $M/N=o(1)$ uniformly, the
lower bound is $(1-o(1))\log u$. Taking $r=D$ in this lower
bound and using the first comparison proves $\Gamma_D\sim\log D$.
\end{proof}

\subsection{A finite description of the weighted coefficient region}

\begin{theorem}\label{thm:finite-region}
Fix \(r\ge2\) and \(a,b\ge0\).
The bound \(\tau(H)\le an(H)+bm(H)\) holds on all of
\(\mathcal I_r\) if and only if it holds for the members
satisfying
\[
 m(H)\le\binom{2r-1}{r},\qquad
 n(H)\le r\binom{2r-1}{r}.
\]
Consequently the feasible coefficient region is a closed
convex polyhedron given by finitely many rational half-planes.
\end{theorem}
\begin{proof}
Let \(H\in\mathcal I_r\) have transversal number \(t\).
Repeatedly delete any edge whose deletion preserves \(t\).
Remove isolated vertices from the resulting hypergraph \(F\).
It has transversal number \(t\), and its order and size are
at most those of \(H\).

For every edge \(e_i\) of \(F\), take a minimum transversal
\(T_i\) of the hypergraph with \(e_i\) deleted. Deleting
one edge lowers the transversal number by at most one, since
one vertex of that edge restores a transversal. By minimality,
the number decreases, so \(|T_i|=t-1\). We have
\(e_i\cap T_i=\varnothing\), since otherwise \(T_i\) would
meet all of \(F\). For \(i\ne j\), \(e_i\cap T_j\ne\varnothing\).

These are the hypotheses of Bollob\'as's set-pairs
inequality~\cite{Bollobas1965}. For completeness, choose a
uniform random ordering on \(V(F)\). The event that every
point of \(e_i\) appears before every point of \(T_i\) has
probability \(1/\binom{r+t-1}{r}\), by considering the
relative positions in the union. For distinct \(i,j\), choose
\(x\in e_i\cap T_j\) and \(y\in e_j\cap T_i\).
They are distinct because \(e_i\cap T_i=\varnothing\).
The first event would put \(x\) before \(y\) and the second
would put \(y\) before \(x\). The events are pairwise disjoint.
Their probabilities therefore sum to at most one, giving
\[
 m(F)\le\binom{r+t-1}{r}\le\binom{2r-1}{r}.
\]
As every vertex of \(F\) lies in an edge, \(n(F)\le rm(F)\).
The tested inequality for \(F\) implies
\(\tau(H)=\tau(F)\le an(F)+bm(F)\le an(H)+bm(H)\).
The other direction follows by restriction. Only finitely many
simple hypergraphs up to isomorphism obey the stated size
limits, giving the half-plane description.
\end{proof}

In particular, for fixed \(r\) the supremum \(c_r^{\II}\)
is a maximum. Indeed, the reduction preserves the numerator
and can only decrease the denominator. The reduction also
applies to the entire two-dimensional coefficient region.

\section{Finite geometry and linear intersecting hypergraphs}\label{sec:geometry}

\subsection{Projective planes and balanced linear hypergraphs}

If $m=n>0$ and all edges of an intersecting hypergraph have size at
least $r$, where $5\le r\le10$, Theorem~\ref{thm:range} gives $\tau\le2C_r n$. For
$6\le r\le10$ equality would imply $m<n$ by \eqref{eq:edge-max}.
Thus the five bounds in order of increasing $r$ are
\[
 \tau<n/3,\quad \tau<3n/10,\quad \tau<2n/7,\quad
 \tau<n/4,\quad \tau<8n/33.
\]
These strict inequalities require no uniformity assumption.
At \(\rho=1\), Theorem~\ref{thm:asymptotic} gives intersecting
hypergraphs with exactly as many edges as vertices and
\(\tau/(n+m)\sim(\log r)/(2r)\). The corresponding task in the
linear intersecting class is to identify the hypergraphs with
\(m=n\) and compute their transversal numbers. This gives
an instance of the finite-incidence phenomenon in the
de Bruijn--Erd\H{o}s theorem~\cite{deBruijnErdos1948}.

\begin{proposition}\label{prop:plane}
Let \(r\ge3\). A nonempty linear intersecting \(r\)-uniform
hypergraph with \(m=n\) is the line hypergraph of a projective
plane of order \(r-1\). It has \(n=m=r^2-r+1\) and \(\tau=r\).
Conversely, the line hypergraph of any projective plane of order
\(r-1\) has these properties.
\end{proposition}
\begin{proof}
If a vertex \(x\) belonged to all \(m\) edges, those edges would
have \(1+(r-1)m>m\) vertices in their union, since by linearity
their sets of vertices other than \(x\) are disjoint.
Thus each vertex \(x\) is avoided by some edge \(e\).
The edges through \(x\) meet \(e\) in distinct vertices.
If two had the same intersection vertex, they would share
that vertex as well as \(x\). It follows that \(d(x)\le r\).
The average degree is \(rm/n=r\), so every vertex has degree \(r\).

Fix an edge \(e\). At each of its \(r\) vertices there are \(r-1\)
other edges, and each other edge is counted exactly once.
Thus \(m-1=r(r-1)\) and \(n=m=r^2-r+1\).
Each vertex pair is in at most one edge. Moreover,
\[
 m\binom r2=\frac{n\,r(r-1)}2=\frac{n(n-1)}2=\binom n2,
\]
so every pair is in exactly one edge. Any two edges already
meet in exactly one vertex. For nondegeneracy, take distinct
points \(x,y\) of an edge and a third point \(z\) outside that
edge, which exists since \(n>r\). The three lines through the
pairs \(xy,xz,yz\) have three distinct pairwise intersections
and no common point. Their union has \(3r-3\) points. Since
\(n-(3r-3)=(r-2)^2>0\), there is a fourth point outside the union,
and no three of these four are collinear. These are the axioms of
a projective plane, with \(r\) points per line and order \(r-1\).

A line gives a transversal of size \(r\). Since each vertex is in
\(r\) lines, a set of at most \(r-1\) vertices meets at most
\(r(r-1)=m-1\) lines, even if all the lines counted at different
vertices are distinct. Thus \(\tau=r\). Conversely, in a plane
of order \(r-1\) every line has \(r\) points. For a point \(x\),
take a line avoiding \(x\). The lines through \(x\) correspond
bijectively to the \(r\) points of that line via intersection.
Consequently \(x\) lies on \(r\) lines, and the other points
are partitioned into \(r\) sets of \(r-1\) by those lines.
The number of points is \(1+r(r-1)\). Counting incidences with
\(r\) points per line and \(r\) lines per point gives the same
number of lines. The plane axioms give distinct lines meeting
once, and the preceding transversal argument applies.
\end{proof}

\begin{corollary}\label{cor:linear-order}
Let \(r\ge3\), and let \(H\) be a nonempty linear
\(r\)-uniform hypergraph with \(m=n\). Then
\(n\ge r^2-r+1\), with equality exactly for the line
hypergraph of a projective plane of order \(r-1\).
\end{corollary}
\begin{proof}
By linearity, \(n\binom r2=m\binom r2\le\binom n2\),
so \(n\ge r^2-r+1\). At equality every vertex pair
lies in exactly one edge. Counting the other vertices paired
with a fixed vertex gives \(d_H(v)(r-1)=n-1=r(r-1)\).
Thus each vertex has degree \(r\). For a fixed edge,
the number of other edges meeting it is \(r(r-1)=m-1\),
by linearity. Therefore \(H\) is intersecting and
Proposition~\ref{prop:plane} applies. The converse follows
from the parameters of the plane.
\end{proof}

It follows that in this linear case \(\tau/(n+m)=
r/[2(r^2-r+1)]\sim1/(2r)\) along all sequences where these
hypergraphs exist with \(r\to\infty\). For instance, for a prime
power \(q\), the one-dimensional and two-dimensional subspaces
of \(\mathbb F_q^3\) are the points and lines of a plane of
order \(q\). Two distinct points span a unique line, two distinct
lines intersect in one point, and each line contains
\((q^2-1)/(q-1)=q+1\) points. The three coordinate points and
the point spanned by \((1,1,1)\) give four points with no three
collinear. This realizes the comparison at \(r=q+1\).

For \(r=5\) the plane has \(n=m=21\) and \(\tau=5\),
strictly below \(4n/11\). When \(r-1=q\) is a prime power,
\(\mathrm{PG}(2,q)\) gives an example. Whenever a plane of
that order exists, it gives
\(c_r^{\II}\ge r/[2(r^2-r+1)]\). The incidence inequality
\eqref{eq:CS} also applies to every subfamily of lines,
with \(n\) taken to be the size of their union.

\subsection{A uniform bound under linearity}

Let \(c_r^{\LI}\) be the supremum of \(\tau/(n+m)\)
over nonempty linear intersecting \(r\)-uniform hypergraphs.

\begin{theorem}\label{thm:linear-asymptotic}
If \(r\ge2\) and \(H\) is linear, intersecting, and
\(r\)-uniform, then
\[
 \tau\le\frac{3(n+m)}{2(r+1)}.
\]
Consequently \(1/(r+1)\le c_r^{\LI}\le3/[2(r+1)]\).
\end{theorem}
\begin{proof}
The edgeless case is immediate. Suppose first that
\(1\le m\le2r-1\). On this interval
\(m(2r-m)\ge 2r-1\), since
\(m(2r-m)-(2r-1)=(m-1)(2r-1-m)\).
Thus
\[
 3rm-(m+1)(m+r-1)=m(2r-m)-(r-1)\ge r>0.
\]
By \eqref{eq:CS}, this gives \(n\ge r(m+1)/3\).
As \(m\ge(m+1)/3\), we get
\(n+m\ge(r+1)(m+1)/3\ge2(r+1)\tau/3\) by pairing.

For \(m\ge2r-1\), the right side of \eqref{eq:CS} increases
with \(m\) and gives
\[
 n\ge\frac{r^2(2r-1)}{3r-2}\ge\frac{2r^2}{3}.
\]
Using \(m\ge2r/3\) and \(\tau\le r\) yields
\(n+m\ge2r(r+1)/3\ge2(r+1)\tau/3\).
One \(r\)-edge has ratio \(1/(r+1)\), giving the lower bound.
\end{proof}

Together with Theorem~\ref{thm:asymptotic}, this shows that
\(c_r^{\II}/c_r^{\LI}=\Theta(\log r)\). In particular,
there is an absolute upper bound of the form
\(C(n+m)/r\) in the linear intersecting class.

\subsection{An exact range for linear intersecting hypergraphs}\label{sec:sparse}
For the proof in this subsection put
\[
 m_0=\floor{(3r+8)/2},\qquad T_r=\floor{(5r+14)/8}.
\]
The following result involves no threshold on the uniformity.
\begin{theorem}\label{thm:sparse}
For every $r\ge1$ a nonempty linear intersecting $r$-uniform
hypergraph satisfies
\[
 (r+1)\tau\le n+m\qquad\text{if }m\le m_0\ \text{or }\tau\le T_r.
\]
Equality holds precisely for a single edge on its own vertex set,
or, when $r$ is even, for the hypergraph on the unordered pairs of
$r+1$ labels with one edge for each label consisting of all pairs
containing it. In particular the sharp coefficient is $1/(r+1)$
under either restriction separately.
\end{theorem}

We first prove a covering estimate depending on the edge count.
Its main ingredient is a matching in a triple system on the edge labels.
For this part the hypergraph is always linear and intersecting unless
stated otherwise.

\begin{lemma}\label{lem:tripleformula}
Let $H$ be intersecting with $\Delta\le3$. On the $m$ edge labels
form a triple system $\mathcal T$ from the incidence sets of all
degree-three vertices, ignoring repetitions. If $k$ is the maximum
size of a matching in $\mathcal T$, then
\[
 \tau(H)=\ceil{(m-k)/2}.
\]
If $H$ is also linear and $r$-uniform, then $\mathcal T$ is linear
and every label is in at least $m-r-1$ triples.
\end{lemma}
\begin{proof}
Choose the $k$ original vertices corresponding to a matching of
size $k$ and pair the remaining $m-3k$ edges. The number of points
used is at most $k+\ceil{(m-3k)/2}=\ceil{(m-k)/2}$.
Conversely assign each edge to one member of a minimum transversal
lying in it. The vertices assigned three labels correspond to
disjoint triples. At most $k$ vertices are so assigned and each
other vertex receives at most two labels. Thus $m\le2\tau+k$.

Under linearity no two original vertices are together in two edges,
so distinct degree-three vertices give distinct triples meeting in
at most one label. In an edge with $a,b,c$ vertices of degrees
one, two and three, respectively, $a+b+c=r$ and $b+2c=m-1$.
Subtracting gives $c=m-r-1+a\ge m-r-1$.
\end{proof}

\begin{lemma}\label{lem:triple-count}
Let $\mathcal T$ be a linear triple system of minimum degree at least
$q>0$. Fix a maximum matching of size $k$ and let $U$ be the set of
$u$ uncovered labels. If $P$ triples have exactly two labels in $U$,
then
\[
 uq\le\frac{3ku}{2}+P,\qquad
 P\le k\max\{\floor{u/2},6\}.
\]
If $u=7$ and one matched triple accounts for six of the $P$ triples,
their six pairs in $U$ form the complete graph on four labels.
\end{lemma}
\begin{proof}
There is no triple contained in $U$ by maximality.
Let $Q$ count the triples with one label in $U$. The incidences
at the uncovered labels give $uq\le2P+Q$. Every triple counted by
$P$ or $Q$ contains two pairs with one endpoint in $U$ and one
outside. No such pair occurs twice. Hence $2(P+Q)\le3ku$,
giving the first inequality.

Fix a matched triple $\{x,y,z\}$. For each of its three labels,
say $x$, take the graph $F_x$ on $U$ with edges $ab$ for which
$\{x,a,b\}$ is a triple. The graph $F_x$ is a matching by linearity.
The three graphs have disjoint edge sets. Moreover an edge of $F_x$
must meet every edge of $F_y$ and $F_z$, since two disjoint pairs
from different graphs would enable us to replace the matched triple
by two disjoint triples. If one graph has three or more edges, both
others are empty, since a two-element set cannot hit three disjoint
pairs. The contribution is then at most $\floor{u/2}$. Otherwise
there are at most two edges in each of the three graphs.
Every triple counted by $P$ is attributed to exactly one matched
triple, proving the second inequality.

When $u=7$ and the contribution equals six, each graph has two
edges. If $F_x$ has edges $ab,cd$, each edge of $F_y$ and $F_z$
must have one endpoint in each of $ab,cd$. The four distinct
choices exhaust the four cross pairs. Together with $ab,cd$ they
give the claimed complete graph.
\end{proof}

\begin{proposition}\label{prop:quarter}
Every linear intersecting $r$-uniform hypergraph with $r\ge1$
and $m\le m_0$ satisfies
\[
 4\tau(H)\le m+r+3.
\]
\end{proposition}
\begin{proof}
First suppose $\Delta\le3$. For $m\le r+1$ the pairing estimate gives
$4\tau\le2m+2\le m+r+3$. Assume $m\ge r+2$ and set $q=m-r-1$.
Use the notation $k,u$ of Lemmas~\ref{lem:tripleformula}
and~\ref{lem:triple-count}, so $m=3k+u$ and $k\ge1$.
If $q\le2k$, then
\[
 4\tau\le2(m-k+1)\le2m-q+2=m+r+3.
\]
We give the details when $q\ge2k+1$. As $m\le2r+1$ by
\eqref{eq:linear-identities}, we have $2q\le m-1$.
Also $2m\le3r+8$ gives $3q\le m+5$. Substituting
$m=3k+u$ and $q\ge2k+1$ in these two inequalities yields
\[
 u\ge k+3,\qquad u\ge3k-2.
\]
In particular $u>0$. Lemma~\ref{lem:triple-count} gives
\[
 (2k+1)u\le \frac32ku+k\max\{\floor{u/2},6\}.
\]
The maximum cannot be supplied by $\floor{u/2}$, since that
would give $(2k+1)u\le2ku$. Thus $(k+2)u\le12k$.
In particular,
$(k+2)(3k-2)\le12k$ is equivalent to $3k^2-8k-4\le0$.
Its left side is positive and increasing for integers $k\ge4$.
For $k=1,2,3$ the intervals
$\max\{k+3,3k-2\}\le u\le\floor{12k/(k+2)}$ give the following
list. In the last two columns use $2k+1\le q\le\floor{(m-1)/2}$
and $r=m-1-q$.
\[
\begin{array}{c|c|c|c|c}
 k&u&m&q&r\\ \hline
 1&4&7&3&3\\
 2&5&11&5&5\\
 2&6&12&5&6\\
 3&7&16&7&8
\end{array}
\]
In the first and third rows $\tau=\ceil{(m-k)/2}$ is three and
five, respectively. Thus $4\tau=12\le13$ and $20\le21$.
In the second row, $m=2r+1$ forces every positive degree to equal
three, since every edge must account for $2r$ other edges and
each of its $r$ vertices contributes at most two. This would give
$3\mid rm=55$, which is impossible.

In the last row Lemma~\ref{lem:triple-count} gives
$P\ge7\cdot7-3\cdot3\cdot7/2=17.5$, hence $P\ge18$.
Each of the three matched triples contributes at most six, so
each contributes exactly six. The three resulting copies of $K_4$
on $U$ have disjoint edge sets by linearity. Their sets of four
vertices therefore meet pairwise in at most one label, and their
union has at least $3\cdot4-3=9$ labels. This contradicts $u=7$.

For arbitrary maximum degree, repeatedly select a vertex of current
degree at least four and delete all edges containing it. Suppose
$h$ selections leave $m'$ edges. Then $m'\le m-4h$.
The residual family is still linear, intersecting and $r$-uniform,
with maximum degree at most three. It satisfies $m'\le m_0$.
The result just proved, also valid for $m'=0$, gives
$4\tau(H)\le4h+m'+r+3\le m+r+3$.
\end{proof}

\begin{proof}[Proof of Theorem~\ref{thm:sparse}]
If $m\le r+1$, Proposition~\ref{prop:lambda} with $\lambda=1$
and its proof give $n+m\ge(r+1)m-\binom m2$.
The single-edge case is immediate, as is $r=1$, for which distinct
singletons cannot meet. When $m>1$ and $r\ge2$, equality in
$(r+1)\tau\le n+m$ requires
\[
 \binom m2=(r+1)\floor{m/2}.
\]
For even $m$ this would give $m-1=r+1$, impossible. For odd $m>1$
it gives $m=r+1$. Here $r$ is even and the unique construction in
Proposition~\ref{prop:lambda} has no private vertices. It indeed
attains equality since $\tau=(r+2)/2$.

Now take $r+1<m\le m_0$ and put $q=m-r-1$.
Summing $(d(x)-2)(d(x)-3)\ge0$ over the vertices gives
$6n\ge4rm-m(m-1)$ by \eqref{eq:linear-identities}.
Combining this with Proposition~\ref{prop:quarter} gives
\begin{align}
 12[n+m-(r+1)\tau]
 &\ge2m(4r-m+7)-3(r+1)(m+r+3)\notag\\
 &=q(r+7-2q)>0 .\label{eq:sparse-slack}
\end{align}
Indeed $2q\le r+6$. This proves strictness throughout the added range.

Finally, if $m>m_0$, retain any $m_0$ edges and all vertices.
The same incidence calculation with $m_0$ edges gives
\[
 n+m\ge n+m_0\ge\frac{m_0(4r-m_0+7)}6
 >\frac{(r+1)(m_0+r+3)}4 .
\]
The strict inequality follows from the algebra in \eqref{eq:sparse-slack}
with $m=m_0$. Since $\floor{(m_0+r+3)/4}=T_r$, we get strictness
also when $\tau\le T_r$. For even $r$ the pair construction has $m=r+1\le m_0$ and
$8\tau=4r+8\le5r+14$, so it belongs to both classes.
A single edge belongs to both classes for every $r$.
\end{proof}

\subsection{The connection with Steiner triple systems}
\begin{proposition}\label{prop:steiner}
Suppose $H$ is nonempty, $3$-regular, linear, intersecting and $r$-uniform.
Its dual is a Steiner triple system on $v=m=2r+1$ points.
Let $k$ be its maximum matching size. Then $(r+1)\tau\le n+m$
is equivalent to
\[
 k\ge\begin{cases}
 a-2&v=3a,\\
 a-1&v=3a+1 .
 \end{cases}
\]
In particular the inequality holds for all sufficiently large $r$
in this regular class.
\end{proposition}
\begin{proof}
Each incidence set has size three and every pair of edge labels
belongs to exactly one such set. Thus the dual is a Steiner triple
system. A label lies on $r$ triples, accounting for $2r$ other labels.
Counting pairs shows $3\mid\binom v2$, so $v\equiv0,1\pmod3$.
Since $3n=rv$, the proposed bound is
\[
 \tau\le\frac{v(r+3)}{3(r+1)}=\frac v3+\frac{4v}{3(v+1)}.
\]
For $v\ge3$ the second summand lies in $[1,4/3)$.
For both possible residues the floor of the right side is $a+1$.
By Lemma~\ref{lem:tripleformula}, $\tau=\ceil{(v-k)/2}\le a+1$
if and only if $k\ge v-2a-2$, as claimed.
Montgomery~\cite[Theorem~1.6]{montgomery} proved that every
sufficiently large Steiner triple system has $k\ge(v-4)/3$.
This implies both requirements by integrality.
\end{proof}

\subsection{A unified sharp bound up to uniformity eight}

Fong~\cite{Fong2026} proved the first previously open case \(r=8\)
of the sharp linear-intersecting inequality. His integer incidence
estimate extends directly to general uniformity. Combined with edge
thresholds and a lemma on dual triples, it yields a common elementary
proof for all \(1\le r\le8\), without a multidimensional parameter
enumeration. This result is restricted to intersecting linear
hypergraphs. The unrestricted linear inequality fails for sufficiently
large \(r\)~\cite{HY2020}.

\begin{theorem}\label{thm:linear-small}
Every linear intersecting $r$-uniform hypergraph $H$, where
$1\le r\le8$, satisfies
\[
(r+1)\tau(H)\le n(H)+m(H).
\]
For each of these uniformities the coefficient $1/(r+1)$ is optimal.
In particular, $c_r^{\LI}=1/(r+1)$ for $1\le r\le8$.
\end{theorem}

\subsubsection*{Two incidence estimates and the pairing bound}
In this subsection write $n=|V(H)|$, $m=|E(H)|$, $d=\Delta(H)$ and $t=\tau(H)$.
A linear intersecting hypergraph has exactly one common vertex in
any two different edges. For a nonempty such hypergraph,
each edge is a transversal, so $t\le r$.

\begin{lemma}\label{unified:lem:deletion}
For every nonempty linear intersecting $r$-uniform hypergraph,
\begin{equation}\label{unified:eq:basic}
m\ge2t-1,\qquad d\le m-2t+3,\qquad m\le1+r(d-1).
\end{equation}
Deleting a vertex of degree $d$ and all its incident edges leaves
$r$-uniformity and linear intersection unchanged. The remaining transversal number
is at least $t-1$ and its size is $m-d$.
\end{lemma}
\begin{proof}
Pair the edges arbitrarily and select a common vertex in each pair. Select one vertex of the unpaired edge if $m$ is odd.
This gives $t\le\lceil m/2\rceil$, equivalently $m\ge2t-1$.
After deleting a vertex of maximum degree, a transversal of the
remaining family, together with the deleted vertex, meets all
original edges. Thus
$t\le1+\tau(H-v)\le1+\lceil(m-d)/2\rceil$,
so $m-d\ge2t-3$, as claimed.
For a fixed edge $e$ the other $m-1$ edges meet $e$ exactly once, giving
\begin{equation}\label{unified:eq:edgeidentity}
m-1=\sum_{x\in e}(d_H(x)-1)\le r(d-1).
\end{equation}
The claimed deletion properties follow since no retained edge is shortened.
\end{proof}

\begin{lemma}[Integer incidence estimate, following Fong~\cite{Fong2026}]\label{unified:lem:integer}
For any integer $s$ with $1\le s\le m$ and any integer $a\ge1$,
\begin{equation}\label{unified:eq:integer}
n+m\ge s+\left\lceil\frac{s(2ar-s+1)}{a(a+1)}\right\rceil .
\end{equation}
\end{lemma}
\begin{proof}
Take any $s$ of the edges and retain the original set of $n$ vertices.
Let $b_x$ be the degree of $x$ in this family. Counting incidences and
ordered pairs of distinct edges by their unique common vertex gives
\[
\sum_x b_x=rs,\qquad \sum_x b_x(b_x-1)=s(s-1).
\]
For each integer $b_x\ge0$, the product $(b_x-a)(b_x-a-1)$ is
nonnegative, because no integer lies strictly between $a$ and $a+1$.
Consequently
\begin{align*}
0&\le\sum_x(b_x-a)(b_x-a-1)\\
 &=\sum_xb_x(b_x-1)-2a\sum_xb_x+a(a+1)n\\
 &=s(s-1)-2ars+a(a+1)n.
\end{align*}
Rearranging gives $n\ge s(2ar-s+1)/(a(a+1))$.
Since $n$ is an integer and $m\ge s$, we obtain~\eqref{unified:eq:integer}.
\end{proof}

\subsubsection*{A single obstruction for the small uniformities}
\begin{lemma}[A property of triples, following Fong~\cite{Fong2026}]\label{unified:lem:triples}
If the members of a nonempty family of distinct triples meet pairwise
in exactly one point, then either they have a common point or their union
has at most seven points.
\end{lemma}
\begin{proof}
If the family has no common point, choose two triples meeting at $x$ and
a third avoiding $x$. The third meets the first two at distinct points
$y,z$. After relabelling the three triples are
$\{x,y,a\}$, $\{x,z,b\}$, $\{y,z,c\}$, with six distinct labels.
Let $U=\{x,y,z,a,b,c\}$.
A further triple containing a point outside $U$ must contain two labels
in $U$, since no single label belongs to all three initial triples.
Those two labels must together meet all three initial triples, but they
cannot occur together in any initial triple because every intersection
has size one. One label must be $x,y$ or $z$ because two labels drawn
only from $\{a,b,c\}$ would meet at most two initial triples.
If it is $x$, the other label must meet the third triple without being
in the first or the second, so it must be $c$. The analogous possibilities
for $y$ and $z$ are $b$ and $a$. Thus the available pairs are
$\{x,c\},\{y,b\},\{z,a\}$. Each can be used at most once, and the
three pairs are disjoint. Any two triples using different such pairs
can meet only at their third, outside point, so all outside points of
such triples coincide. Hence the union has at most $6+1=7$ points.
\end{proof}

\begin{lemma}\label{unified:lem:ten}
If $1\le r\le8$ and a linear intersecting $r$-uniform hypergraph has
ten edges, then $\tau\le4$.
\end{lemma}
\begin{proof}
Suppose instead that $m=10$ and $t\ge5$. By~\eqref{unified:eq:basic},
$d\le10-2\cdot5+3=3$. Each of the ten edges must contain a degree-three
vertex, since otherwise its $r$ vertices would contribute at most $r\le8$ to
the sum in~\eqref{unified:eq:edgeidentity}, whose value is nine.
Label the ten edges by $1,\ldots,10$. For each degree-three vertex $x$
take the triple of labels of the edges containing $x$. Two triples
from different vertices share at most one label, since otherwise two
original edges would contain both vertices. They are in particular
distinct. If two triples were disjoint, their vertices would meet six
edges, and two further vertices obtained by pairing the remaining four
edges would yield a transversal of size at most four.
Thus the triples form a pairwise exactly-once intersecting family.
Every original edge contains a degree-three vertex, so their union
consists of all ten labels. By Lemma~\ref{unified:lem:triples}, they have a
common label. The other two labels of each triple are disjoint from
the other two labels of any other triple. If there are $k$ triples,
their union therefore has size $1+2k$, which cannot be ten.
This contradiction proves the assertion.
\end{proof}

\subsubsection*{Edge thresholds through uniformity eight}
If $t\ge u$ then the pairing bound gives $m\ge2u-1$.
When $m>r+1$, equation~\eqref{unified:eq:edgeidentity} forces $d\ge3$.
When $m>2r+1$ it forces $d\ge4$. In each use of a lower bound
for $u-1$ below, the remaining hypergraph has the same uniformity.

\paragraph{Uniformity five.}
For $(r,u)=(5,4)$ we have $m\ge7>6$, so $d\ge3$ and
$m\ge d+2u-3\ge8$.
For $(r,u)=(5,5)$ we have $m\ge9>6$, so $d\ge3$. Deletion
leaves transversal number at least four, hence at least eight edges
by the preceding case. Thus $m\ge3+8=11$.

\paragraph{Uniformities six and seven.}
When $u=5$, $m\ge9>r+1$ for both $r=6,7$.
It follows that $d\ge3$ and $m\ge d+2u-3\ge10$.
Lemma~\ref{unified:lem:ten} excludes $m=10$, giving $m\ge11$.
For $(r,u)=(6,6)$, deletion leaves at least eleven edges,
and $m\ge11>7$ ensures $d\ge3$. Thus $m\ge14$,
which exceeds $2r+1=13$. It follows that $d\ge4$
and $m\ge11+4=15$.
For $(r,u)=(7,6)$, deletion leaves at least eleven edges
and $m\ge11>8$ ensures $d\ge3$, so $m\ge14$.
For $(r,u)=(7,7)$, deletion leaves at least fourteen edges.
Since $m\ge13>8$ we have $d\ge3$ and $m\ge17$.
This exceeds $2r+1=15$, so $d\ge4$ and $m\ge14+4=18$.

\paragraph{Uniformity eight.}
We first prove $m\ge14$ whenever $t\ge6$. Otherwise
$11\le m\le13$ by the pairing bound. Hence $d\ge3$, and
$d\le m-9$ by~\eqref{unified:eq:basic}. Deleting a maximum-degree vertex
leaves $9\le m-d\le10$ edges and transversal number at least five.
If ten edges remain, Lemma~\ref{unified:lem:ten} gives a contradiction.
If nine edges remain, let $J$ be the remaining family.
Equation~\eqref{unified:eq:basic} gives $\Delta(J)\le9-2\cdot5+3=2$.
For each edge $e$ of $J$, its eight vertices must account for
eight intersections with the other eight edges. Each contributes at
most one to~\eqref{unified:eq:edgeidentity}, and thus every positive-degree
vertex of $J$ has degree two in $J$.
A deleted edge $f$ meets each of these nine edges exactly once.
Counting those intersections at the vertices of $f$ gives
$9=\sum_{x\in f}d_J(x)$, impossible because every summand is zero or two.
Thus $m\ge14$.

If $t\ge7$, deletion leaves at least fourteen edges and
$m\ge13>9$ gives $d\ge3$, so $m\ge17$.
If $m=17$ and $d\ge4$, deletion would leave at most thirteen edges
with transversal number at least six, a contradiction.
If $m=17$ and $d=3$, every edge contributes
$16=8(3-1)$ to~\eqref{unified:eq:edgeidentity}, so all eight of its
vertices have degree three. Hence the number of positive-degree
vertices would be $8\cdot17/3=136/3$, not an integer.
This proves the strengthened bound $m\ge18$.
Finally if $t=8$, deletion leaves at least eighteen edges and
$m\ge15>9$ gives $d\ge3$, so $m\ge21>17=2r+1$.
Consequently $d\ge4$ and $m\ge18+4=22$.

\begin{proof}[Proof of Theorem~\ref{thm:linear-small}]
The empty case is immediate. Otherwise $1\le t\le r$.
For $r=1,\ldots,8$ the values of $T_r$ in Theorem~\ref{thm:sparse}
are $2,3,3,4,4,5,6,6$, respectively. That theorem covers $t\le T_r$.
For each remaining pair $(r,t)$ use the edge threshold $s$ just
proved, with $a$ as indicated in \eqref{unified:eq:integer}.
The last two columns compare the resulting lower bound with the target.
\[
\begin{array}{c|c|c|c|c|c|c}
 r&t&s&a&\text{lower bound on }n &s+\text{bound}&(r+1)t\\ \hline
 5&5&11&2&\ceil{110/6}=19&30&30\\
 6&6&15&3&\ceil{330/12}=28&43&42\\
 7&7&18&3&\ceil{450/12}=38&56&56\\
 8&7&18&3&\ceil{558/12}=47&65&63\\
 8&8&22&3&\ceil{594/12}=50&72&72
\end{array}
\]
A single edge on its own vertex set attains equality for every $r$.
\end{proof}

\begin{theorem}\label{thm:linear-eight-eq}
Let $H$ be a nonempty linear intersecting $8$-uniform hypergraph.
Then $9\tau(H)=n+m$ if and only if $H$ is isomorphic to one of the
following two hypergraphs.
\begin{enumerate}
\item A single edge on eight vertices.
\item The hypergraph on the 36 unordered pairs from a nine-element
set, with one edge for each label, consisting of all pairs containing
that label.
\end{enumerate}
\end{theorem}
\begin{proof}
Put $t=\tau(H)$ and $d=\Delta(H)$. For $t\le6$ both the
classification and its converse follow from Theorem~\ref{thm:sparse}.
For $t=7$ the last table gives $n+m\ge65>63$.
For $t=8$, the estimates $m\ge22$
and $n\ge50$ force $(n,m,t)=(50,22,8)$. Suppose such a hypergraph exists.
Deletion of a maximum-degree vertex leaves transversal number at least
seven, and hence at least eighteen edges. Thus $d\le22-18=4$.
Since $21\le8(d-1)$, we have $d=4$. Deleting an isolated vertex
would violate the lower bound on $n$. If a vertex of degree one
existed, the other seven vertices of its edge would meet every edge.
Writing $x_i$ for the number of degree-$i$ vertices, we count vertices,
incidences and unordered pairs of edges to obtain
\[
 x_2+x_3+x_4=50,\quad 2x_2+3x_3+4x_4=176,\quad
 x_2+3x_3+6x_4=231.
\]
Subtracting three times the first equation from each of the other
two gives $x_4-x_2=26$ and $3x_4-2x_2=81$. Hence
$(x_2,x_3,x_4)=(3,18,29)$.

Label the edges by $1,\ldots,22$. The incidence sets of the
29 degree-four vertices are blocks of size four, any two sharing at
most one label. For edge $e_i$, let $a_i,b_i,h_i$ count its vertices
of degrees two, three and four, respectively. Then
\[
 a_i+b_i+h_i=8,\qquad a_i+2b_i+3h_i=21.
\]
The second equation counts the other edges meeting $e_i$. It follows
that $2a_i+b_i=3$, so $h_i=5+a_i\in\{5,6\}$. As
$\sum_i h_i=29\cdot4=116=5\cdot22+6$, exactly six labels occur in
six blocks each. Together they occupy $36<2\cdot29$ positions.
Some block $A$ therefore contains at most one of these labels.

The number $b$ of blocks disjoint from $A$ is
\[
 b=29-1-\sum_{i\in A}(h_i-1)\in\{11,12\}.
\]
Indeed each other block meeting $A$ is counted once. All eighteen
labels outside $A$ occur in these $b$ blocks. Each occurs at least
five times in total and at most four times in blocks meeting $A$,
since a pair consisting of that label and a label of $A$ occurs
at most once.

If these $b$ blocks were pairwise intersecting, they would have no
common label, since $b>6$. Fix a label $i$ outside $A$ and choose
one of the $b$ blocks avoiding it. The blocks through $i$ meet this
chosen block at distinct labels. Thus the frequency $z_i$ of $i$
in the $b$ blocks is between one and four. Counting ordered pairs
of distinct blocks by their unique common label yields
\[
 b(b-1)=\sum_{i\notin A}z_i(z_i-1)
 \le4\sum_{i\notin A}(z_i-1)=4(4b-18).
\]
For $b=11$ this requires $110\le104$, and for $b=12$ it requires
$132\le120$. Both are impossible. Choose two disjoint blocks $B,C$
among the $b$ blocks. The vertices represented by $A,B,C$ meet
twelve distinct edges. By Lemma~\ref{unified:lem:ten}, the ten
remaining edges admit a transversal of size at most four.
This gives $t\le3+4=7$, the required contradiction.
\end{proof}

\subsection{An upper bound in terms of the number of edges}\label{sec:edge-bound}

For $r\ge2$ and real $s\ge0$ put
\[
 F_r(s)=\frac{rs}{r+s-1}.
\]
The lower bound \eqref{eq:CS} on $n$ gives $F_r(m)\le n/r$.
An estimate with $F_r(m)$ in place of $n/r$ will let us exploit
any gap in the incidence bound.

\begin{theorem}\label{thm:profile}
Uniformly over all nonempty linear intersecting $r$-uniform
hypergraphs, as $r\to\infty$,
\[
 \tau(H)\le (1+o(1))F_r(m).
\]
In particular $r c_r^{\LI}\to1$.
\end{theorem}

We use Kahn's bounded-rank list edge-colouring theorem
\cite{Kahn1996} in the following form. For fixed $L$ and
$\eta>0$, any hypergraph of edge sizes at most $L$, maximum degree
$D$ sufficiently large and maximum codegree at most $\delta D$
has a proper edge colouring with at most $(1+\eta)D$ colours,
where $\delta>0$ depends only on $L,\eta$. Here the codegree counts
edges containing a given pair of distinct vertices. The ordinary
colouring statement follows by using the same list at every edge.

\begin{lemma}\label{lem:copies}
For fixed positive integer $L$ and $\epsilon>0$, all sufficiently
large $r$ have the following property. If $\Delta(H)\le L$ and
$H$ is nonempty, linear, intersecting and $r$-uniform, then
$\tau(H)\le(1+\epsilon) F_r(m)$.
\end{lemma}
\begin{proof}
Use the original edges as $m$ labels. Each original vertex $x$ of
positive degree defines the set $S_x$ of labels containing it.
Take $d(x)$ copies of $S_x$. Pad each copy with $L+1-d(x)$ new
private vertices, all distinct over all copies. Every copy has
at least one private vertex. The resulting auxiliary hypergraph
is simple and $(L+1)$-uniform. The crucial feature of these
multiplicities is that the degree at every original label $e$ is
\[
 \sum_{x\in e}d(x)=r+\sum_{x\in e}(d(x)-1)=r+m-1=:D .
\]
The last equality uses the unique intersection of each other edge
with $e$. A pair of labels occurs in the copies arising from just
one original vertex, so its codegree is at most $L$. Pairs using
a private vertex have codegree at most one. Since $D\ge r$, Kahn's
theorem applies for sufficiently large $r$ with $\eta=\epsilon/L$.

Write $p$ for the number of colours used, so $D\le p\le(1+\eta)D$.
A colour class is a matching. Its unpadded sets are still disjoint,
and no two copies of the same nonempty $S_x$ occur in this class.
Choose the corresponding original vertices and one further vertex
from each original edge whose label is uncovered. If a class contains
$c$ copies and covers $b$ labels, this uses at most $c+m-b$ vertices.
The number of copies summed over all classes is $\sum_xd(x)=rm$.
The sum of their unpadded sizes is $mD$ by regularity on the labels.
Within a class these sizes add up to $b$ by disjointness. Thus the
sum of $c+m-b$ over the $p$ classes is $rm+pm-mD$. Averaging
and using $p\ge D$ and $1-D/p\le\eta/(1+\eta)\le\eta$ gives
\[
 \tau(H)\le\frac{rm}{p}+m\left(1-\frac Dp\right)
 \le F_r(m)+\eta m.
\]
Every label belongs to $r$ original incidence sets of size at most
$L$, so $D\le Lr$ and $m\le L F_r(m)$. Substitution proves the lemma.
\end{proof}

\begin{proof}[Proof of Theorem~\ref{thm:profile}]
Fix $\epsilon>0$ and choose $A\ge\max\{1,1/\epsilon\}$. If $m>Ar$
then any edge is a transversal, so
\[
 \frac{\tau}{F_r(m)}\le\frac r{F_r(m)}
 =1+\frac{r-1}{m}<1+\epsilon.
\]
For $m\le Ar$, choose a fixed integer $L$ such that
$L+1\ge2(1+A)^2$. Repeatedly select a vertex of current degree
at least $L+1$ and delete the edges meeting it. If $s$ edges
survive, the number selected is at most $(m-s)/(L+1)$.
Apply Lemma~\ref{lem:copies} to the surviving family, taking the
bound as zero if $s=0$. The total size is at most
\[
 \frac{m-s}{L+1}+(1+\epsilon)F_r(s).
\]
The decrease in $F_r$ bounds the number of vertices selected
before applying the lemma. Indeed, $r-1\ge r/2$ and both
denominator factors below are at most $(1+A)r$, so
\begin{align*}
 F_r(m)-F_r(s)
 &=\frac{r(r-1)(m-s)}{(r+m-1)(r+s-1)}\\
 &\ge\frac{m-s}{2(1+A)^2}\ge\frac{m-s}{L+1}.
\end{align*}
This gives the same upper bound $(1+\epsilon)F_r(m)$, uniformly
in $m$. Now $rF_r(m)\le n$ by \eqref{eq:CS}, so
$r\tau/(n+m)\le1+\epsilon$ for large $r$.
The single-edge lower bound $r/(r+1)$ proves the asserted limit.
\end{proof}

\subsection{The sharp linear coefficient at a prescribed density}\label{sec:plane-sampling}
The ratio $m/n$ fixes the relative contributions of the two terms
in the denominator $n+m$. A single edge, which is extremal to
first order for the unrestricted linear intersecting coefficient,
cannot witness a positive limiting density. A suitable set of lines
in a finite plane gives the required examples.

\begin{theorem}\label{thm:plane-density}
Let $H$ run through a sequence of nonempty linear intersecting
$r$-uniform hypergraphs with $r\to\infty$ and $m/n\to\rho$. Then
$0\le\rho\le1$ and
\[
 \limsup\frac{r\tau}{n+m}\le\frac{1}{1+\rho}.
\]
For every $\rho\in[0,1]$ there is such a sequence attaining the
limit $1/(1+\rho)$. For rational $\rho>0$ the examples may have
$m/n=\rho$ exactly. In every case we can simultaneously require
$m/r\to\infty$ and $d(x)=(1+o(1))rm/n$ uniformly over all vertices.
\end{theorem}
\begin{proof}
We first show $m\le n$ for $r\ge2$. If some vertex lies in all
edges, linearity gives $n\ge1+m(r-1)>m$. Otherwise, for each
vertex $x$ take an edge avoiding $x$. Distinct edges through $x$
meet it in distinct points, whence $d(x)\le r$. Thus $rm\le rn$.
Theorem~\ref{thm:profile} and \eqref{eq:CS} yield
\[
 \frac{r\tau}{n+m}\le(1+o(1))\frac{rF_r(m)}{n+m}
 \le(1+o(1))\frac{n}{n+m},
\]
proving the upper bound.

Let $q$ run through prime powers tending to infinity and put
$r=q+1$, $N=q^2+q+1$. The points and lines of the projective plane
$\mathrm{PG}(2,q)$ are the one- and two-dimensional subspaces
of $\mathbb F_q^3$. There are $(q^3-1)/(q-1)=N$ points and,
by duality, $N$ lines. Each line contains $(q^2-1)/(q-1)=r$ points,
each point is on $r$ lines, and two lines meet in a unique point.
We choose how many points and lines to retain before sampling.
Write $n$ for the number of retained points and $M$ for the
number of lines to be selected.
\begin{itemize}
\item For $\rho=0$ put $n=N$ and $M=\floor{Nr^{-1/8}}$.
For irrational $0<\rho<1$ put $n=N$ and $M=\floor{\rho N}$.
\item For $\rho=a/b\in(0,1]$ in lowest terms, put
$n=b\floor{N/b}$ and $M=a\floor{N/b}$. This gives the prescribed
density exactly, including $n=M=N$ when $\rho=1$.
\end{itemize}
Delete any $t=N-n=O(1)$ points and discard all lines through
them. The number $B$ of available lines satisfies
$N-tr\le B\le N$, so $B/N\to1$. Each remaining point $x$ is
on $h_x$ available lines, where $r-t\le h_x\le r$, since a
deleted point rules out just one line through $x$.
If $\rho<1$, then $M/B\to\rho<1$, so $M\le B$ for large $q$.
At $\rho=1$ every line remains available. All available lines
still have size $r$, and the intersection of two such lines is
a retained point.

Choose $M$ of the $B$ available lines uniformly without replacement.
Put $p=M/B$ and $\eta=r^{-1/4}$. At a fixed point write $h=h_x$
and let $Y$ count the chosen lines through it. For $0\le i\le h$,
\[
 \mathbb E\binom Yi=\binom hi\frac{(M)_i}{(B)_i}
 \le\binom hi p^i,
\]
where $(a)_i=a(a-1)\cdots(a-i+1)$ and $(a)_0=1$.
Indeed a fixed set of $i$ lines is selected with probability
$(M)_i/(B)_i$, zero for $i>M$, and each factor for $i\le M$
is at most $M/B$. For $0<s\le1$ let $u=e^s-1$. Expanding
$(1+u)^Y$ gives
\[
 \mathbb E e^{sY}\le(1+pu)^h
 \le\exp\{ph(s+s^2)\}.
\]
Here $e^s-1-s\le s^2\sum_{i\ge2}1/i!<s^2$. By Markov's
inequality at $s=\eta/2$ and the bound $ph\le r$,
\[
 \Pr(Y\ge ph+\eta r)
 \le\exp(phs^2-s\eta r)\le\exp(-r\eta^2/4).
\]
The $B-M$ unchosen lines are also a uniform sample. Applying the
same estimate to $h-Y$ with $p$ replaced by $1-p$ bounds the lower
tail $\Pr(Y\le ph-\eta r)$ by the same quantity. Since
$2n\exp(-\sqrt r/4)=o(1)$, there is a choice for which
$|d(x)-ph_x|\le\eta r$ at every point.

In all cases $p\to\rho$, $M/r\to\infty$ and $\eta/p\to0$.
For the last assertion at $\rho=0$, use $p\sim r^{-1/8}$.
As $h_x/r\to1$ uniformly and $n/B\to1$, we obtain
\[
 d(x)=(1+o(1))pr=(1+o(1))rM/n
 \qquad\text{uniformly in }x.
\]
Every transversal meets all $M$ lines, and each point meets at
most $\Delta=\max_x d(x)$ of them. Consequently
\[
 \frac{r\tau}{n+M}\ge
 \frac{rM}{\Delta(n+M)}
 =(1+o(1))\frac{n}{n+M}\longrightarrow\frac{1}{1+\rho}.
\]

\end{proof}

The sharpness statement is over sequences of increasing uniformities.
In particular, at exact density one the construction uses orders
of existing projective planes. It requires no assertion about the
existence of a plane of every order.

\subsection{Separation from integer ratios and stability}\label{sec:stability}
As in Section~\ref{sec:sparse}, write $m_0=\floor{(3r+8)/2}$.
A partial $2$-$(v,k,1)$ design is a family of $k$-subsets of a
$v$-element set in which each pair belongs to at most one block.
In a $2$-$(v,k,1)$ design each pair belongs to exactly one block.

\begin{theorem}\label{thm:separation}
Fix $A>0$ and $\delta>0$. There is $r_0=r_0(A,\delta)$ such that
for $r\ge r_0$ all nonempty linear intersecting $r$-uniform
hypergraphs with $m\le Ar$ and
\[
 \left|m/r-j\right|\ge\delta\qquad\text{for all integers }j\ge2
\]
satisfy $(r+1)\tau\le n+m$. The coefficient $1/(r+1)$ is sharp
for $0<\delta\le1$. In particular, for every fixed $0<\epsilon<2$
and all sufficiently large $r$, the exact coefficient under the
restriction $m\le(2-\epsilon)r$ is $1/(r+1)$.
\end{theorem}
\begin{proof}
Put $\beta=(r+m-1)/r$. Counting incidences and ordered pairs of
distinct edges gives $\sum_x d(x)=rm$ and
$\sum_x d(x)^2=m(r+m-1)=\beta rm$. Expanding squares therefore gives
the identity
\begin{equation}\label{eq:variance}
 \sum_{x\in V}(d(x)-\beta)^2
 =\beta^2 n-\beta rm=\beta^2\bigl(n-rF_r(m)\bigr).
\end{equation}
This holds also in the presence of isolated vertices.

Theorem~\ref{thm:sparse} handles $m\le m_0$.
For larger $m$ we have $m/r>3/2$. Its distance from every integer
is at least $\min\{1/2,\delta\}$. Since $\beta=1+m/r-1/r$,
for large $r$ every integer is at distance at least
$\xi=\min\{1/4,\delta/2\}$ from $\beta$. Every term on the left
of \eqref{eq:variance} is at least $\xi^2$.
As $\beta\le1+A$, it follows that
\[
 rF_r(m)\le(1-\kappa)n,\qquad
 \kappa=\frac{\xi^2}{(1+A)^2}>0 .
\]
Choose $r_0$ large enough that Theorem~\ref{thm:profile} gives
$\tau\le(1+\kappa/4)F_r(m)$ and $1/r\le\kappa/4$.
Since $(1+\kappa/4)^2(1-\kappa)<1$ for $0<\kappa<1$,
we obtain $(r+1)\tau<n$. For $0<\delta\le1$, a single edge meets
the restrictions for sufficiently large $r$ and attains equality
in the claimed bound. Taking $A=2-\epsilon$ and
$\delta=\min\{1,\epsilon\}$ gives the last assertion.
\end{proof}

\begin{corollary}\label{cor:stability}
Suppose $r\to\infty$ along a sequence of linear intersecting
$r$-uniform hypergraphs with $m/r$ bounded and
$r\tau/(n+m)\to1$. Then
\[
 \operatorname{dist}(m/r,\mathbb Z)\to0 .
\]
Along any subsequence with $m/r\to j$ for a positive integer $j$,
\[
 n\sim\frac{j}{j+1}r^2,\qquad
 \tau\sim\frac{j}{j+1}r,\qquad
 \sum_x(d(x)-j-1)^2=o(n).
\]
All but $o(m^2)$ pairs of edge labels belong to an incidence set of
size $j+1$. These sets form a partial $2$-$(m,j+1,1)$ design.
If the sequence consists of counterexamples to $(r+1)\tau\le n+m$,
every such limit $j$ is at least two.
\end{corollary}
\begin{proof}
By Theorem~\ref{thm:profile} and \eqref{eq:CS},
\[
 (1-o(1))(n+m)\le r\tau\le(1+o(1))rF_r(m)\le(1+o(1))n.
\]
Hence $m=o(n)$ and $rF_r(m)/n\to1$. Since $\beta$ is bounded,
\eqref{eq:variance} gives $\sum_x(d(x)-\beta)^2=o(n)$.
Every summand is at least $\operatorname{dist}(\beta,\mathbb Z)^2$.
Hence $\operatorname{dist}(\beta,\mathbb Z)\to0$, and the claimed
distance limit follows from $m/r=\beta-1+1/r$.
If $m/r\to j>0$, then $\beta\to j+1$, so
$n\sim rF_r(m)=rm/\beta\sim jr^2/(j+1)$ and $\tau\sim n/r$. The inequality
$(d(x)-j-1)^2\le2(d(x)-\beta)^2+2(\beta-j-1)^2$ gives the square sum.
There are $o(n)$ exceptional vertices $x$ with $d(x)\ne j+1$,
and on this set $\sum d(x)^2=o(n)$ by
$d(x)^2\le2(d(x)-j-1)^2+2(j+1)^2$. The number of pairs of labels
accounted for by those vertices is at most half this last sum,
which is $o(m^2)$ since $n=\Theta(m^2)$. Every pair belongs to just
one incidence set, proving the design assertion.
For counterexamples the ratio $r\tau/(n+m)$ exceeds $r/(r+1)$
and tends to one by Theorem~\ref{thm:profile}. Theorem~\ref{thm:sparse} rules out
limits smaller than $3/2$.
\end{proof}

\subsection{Edge counts of asymptotically extremal families}

\begin{theorem}\label{thm:spectrum}
Consider sequences of nonempty linear intersecting $r$-uniform
hypergraphs for which $r\to\infty$ and $r\tau/(n+m)\to1$.
The set of possible limits of $m/r$ in the extended nonnegative
real line is exactly
\[
 \{0,1,2,\ldots\}\cup\{+\infty\}.
\]
If $m/r\to0$, then eventually $m=1$ and $n\sim r$.
Every listed limit can be realized by a sequence with one
example for each sufficiently large integer $r$.
If $m/r\to\infty$, then $n\sim r^2$, $m=o(r^2)$ and $\tau\sim r$.
\end{theorem}
\begin{proof}
Corollary~\ref{cor:stability} excludes every finite noninteger limit.
If $m=o(r)$ and $m\ge2$, take one common point for each pair in
a pairing of the edges and one point of the unpaired edge if needed.
Thus $\tau\le\ceil{m/2}\le2m/3$. By \eqref{eq:CS},
\[
 \frac{r\tau}{n+m}\le\frac{2rm}{3n}
 \le\frac23\left(1+\frac{m-1}{r}\right).
\]
This excludes any infinite subsequence with $m\ge2$ when the
limit is zero. For $m=1$ the claimed relation $n\sim r$ follows
from $\tau=1$ and $r/(n+1)\to1$. A single edge realizes this limit.

Fix $j\ge1$ and put $k=j+1$. Choose $R=k\floor{r/k}$ and
$v=jR+1$. Then $k-1$ divides $v-1$, and $k(k-1)$ divides
$v(v-1)$ since $k$ divides $R$. By Wilson's existence
theorem~\cite{Wilson1975}, for all sufficiently large $r$ there is a
$2$-$(v,k,1)$ design. For $k=2$ simply use all pairs.
Each point belongs to $R=(v-1)/(k-1)$ blocks since each such
block accounts for $k-1$ other points.
Take blocks as vertices and the $v$ point pencils as edges.
Distinct pencils meet in exactly one block and are distinct
for $R\ge2$. To make the edges $r$-uniform, give each pencil
$r-R$ new vertices belonging only to it. Then
\[
 m=v,\qquad n=\frac{vR}{k}+v(r-R),\qquad \tau\ge\frac vk,
\]
since a vertex lies in at most $k$ pencils.
Indeed the design has $vR/k$ blocks by counting incidences,
and the padding contributes $v(r-R)$ vertices.
As $0\le r-R<k$ and $k$ is fixed, $m/r=(jR+1)/r\to j$ and
\[
 \frac{r\tau}{n+m}\ge
 \frac{r}{R+k(r-R+1)}\longrightarrow1 .
\]
The matching upper limit follows from Theorem~\ref{thm:profile}
and \eqref{eq:CS}.

Finally, if $m/r\to\infty$, \eqref{eq:CS} gives
$n\ge(1-o(1))r^2$. Every edge is a transversal, so
$n+m=(1+o(1))r\tau\le(1+o(1))r^2$. These bounds give all three
necessary estimates. The construction of
Theorem~\ref{thm:plane-density} at $\rho=0$ realizes this last
limit along the uniformities $q+1$.

To realize $+\infty$ along all sufficiently large uniformities,
use the finite limits already constructed. For each integer $j\ge1$
choose a threshold $r_j$ so that for every $r\ge r_j$ the design
construction for $j$ satisfies
\[
 |m/r-j|\le1/j,\qquad
 \left|r\tau/(n+m)-1\right|\le1/j .
\]
This is possible by the two limits for fixed $j$. Increase the
thresholds successively so that $r_{j+1}>r_j$. For
$r_j\le r<r_{j+1}$ use the example for $j$. As $r\to\infty$ its
index $j$ tends to infinity, giving both required limits.
\end{proof}

Together with Theorem~\ref{thm:asymptotic}, Theorem~\ref{thm:profile}
gives $c_r^{\II}/c_r^{\LI}\sim\log r$. In particular the linear
restriction changes the leading term even when $m/r$ is allowed
to be arbitrarily large in the optimization.

\subsection{An estimate for linear families without pairwise intersection}
For comparison we record the truncation argument from the first
version. It gives a bound in terms of $n$ without the intersection
assumption. The identity
$\sum_{x\in e}d(x)=r+m-1$ used in Lemma~\ref{lem:copies} need
not hold in this more general setting.

\begin{lemma}\label{lem:truncated-dual}
For each fixed \(A>0\) and \(\epsilon>0\), all sufficiently
large \(r\) have the following property. Every linear \(r\)-uniform
hypergraph with \(1\le m\le Ar\) satisfies
\(\tau\le(1+\epsilon)n/r\).
\end{lemma}
\begin{proof}
Choose an integer \(L>\max\{2,2A,2A(1+A)/\epsilon\}\) and put
\(\eta=\epsilon/[2(1+A)]\). The dual vertices are the edges of
\(H\). For each vertex \(x\) of \(H\) with \(1\le d(x)\le L\),
make an indexed dual edge \(f_x\) consisting of the edges of
\(H\) containing \(x\). Write \(D_H\) for this family.
Any two distinct original edges share at most one vertex.
Hence a pair of distinct dual vertices is in at most one dual
edge, and repeated dual edges can occur only for singletons.
Pad each dual singleton with its own private new vertex. The
padded family is simple and linear, with maximum edge size at most
\(L\). The new vertices have degree one. Padding preserves
intersections between dual edges and the degree of every
original dual vertex.

For each original edge \(e\), the sum
\(\sum_{x\in e}(d(x)-1)\) counts the other edges meeting \(e\),
because the original hypergraph is linear. This sum is at most
\(m-1\). Every vertex of \(e\) omitted from the dual contributes
at least \(L\) to the sum, so at most \((m-1)/L\) vertices of
\(e\) were omitted. The degree of each original dual vertex
lies between \(r-(m-1)/L>r/2\) and \(r\).
The padded hypergraph thus has maximum degree between \(r/2\)
and \(r\). Kahn's theorem gives a proper colouring with
\(q\le(1+\eta)r\) colours when \(r\) is sufficiently large.

For a fixed colour, select the original vertices indexing the
dual edges of that colour. A dual edge \(f_x\) covers precisely
the \(|f_x|\) original edges containing \(x\), with \(|f_x|\)
measured before padding. These covered-edge sets are disjoint
within a colour. If \(\mathcal C\) is the family of indexed edges of that colour,
this first step selects \(|\mathcal C|\) vertices and meets
\(\sum_{f_x\in\mathcal C}|f_x|\) of the \(m\) edges. Adding at
most one vertex for each of the \(m-\sum_{f_x\in\mathcal C}|f_x|\)
missed edges gives a transversal of size at most
\(m-\sum_{f_x\in\mathcal C}(|f_x|-1)\).
Averaging over the \(q\) colours gives
\[
 \tau\le m-\frac{S}{q},\qquad
 S=\sum_{f_x\in D_H}(|f_x|-1)\ge0.
\]
The number of indexed edges is at most \(n\), and summing the
lower bound on the degrees of the \(m\) original dual vertices gives
\(\sum_{f_x\in D_H}|f_x|\ge rm-m(m-1)/L\). It follows that
\begin{align*}
 \tau
 &\le m-\frac{S}{(1+\eta)r}\\
 &\le m-\frac{rm-m(m-1)/L-n}{(1+\eta)r}\\
 &\le \frac nr+m\eta+\frac{m(m-1)}{Lr}.
\end{align*}
The first inequality uses \(S\ge0\). To see the last one,
put the second line over the common denominator
\((1+\eta)r\). The numerator becomes
\(\eta rm+m(m-1)/L+n\), all of whose terms are nonnegative.
Dividing by \(r\) instead gives the displayed upper bound. By \eqref{eq:CS},
\(n/r\ge rm/(m+r-1)\ge m/(1+A)\). Thus the last two terms
are bounded above by
\[
 m(\eta+A/L)
 \le (1+A)(\eta+A/L)n/r
 \le\epsilon n/r
\]
by the choices of \(L\) and \(\eta\). The colouring threshold
depends only on these choices, which establishes uniformity.
\end{proof}

\subsection{Blocking hyperplanes in higher-dimensional projective spaces}

Let \(q\) be a prime power and \(d\ge2\).
The hypergraph of hyperplanes of \(\mathrm{PG}(d,q)\)
has the projective points as vertices and the hyperplanes
as edges. It is intersecting and has parameters
\[
 n=m=\frac{q^{d+1}-1}{q-1},\qquad
 r=\frac{q^d-1}{q-1},\qquad \tau=q+1.
\]
The count for \(n\) follows by dividing the nonzero vector
count in dimension \(d+1\) by \(q-1\), since each point
corresponds to a one-dimensional vector subspace. The
same argument within a hyperplane gives \(r\).
Projective duality gives \(m=n\) and \(r\) hyperplanes
through each point. Two hyperplanes meet, and every line
meets every hyperplane by the subspace dimension formula.
Thus the \(q+1\) points on a line form a transversal.
Since \(qr=n-1\), a set of \(q\) points meets at most
\(n-1\) hyperplanes. This proves \(\tau=q+1\) and the
lower bound \(c_r^{\II}\ge(q+1)/(2n)\) at the indicated
uniformity. For \(d=2\) we recover the projective plane.
For \(d\ge3\) two distinct hyperplanes share a projective
subspace of dimension \(d-2\), so the hypergraph is nonlinear.

\section{Applications to total domination}\label{sec:graphs}

\subsection{The conjecture and open neighborhoods}

Graphs are finite and simple. We use \(N_G(v)\) for the open
neighborhood of \(v\) and \(\delta(G)\) for the minimum degree.
A set totally dominates \(G\) if every vertex has a neighbor in
the set, including vertices belonging to the set themselves. The
minimum size of such a set is \(\gamma_t(G)\).

\begin{conjecture}[Thomass\'e--Yeo, Conjecture 18.7 in \cite{HY2013}]\label{conj:graph}
If \(G\) is a connected graph on \(n\) vertices and
\(\delta(G)\ge5\), then \(\gamma_t(G)\le4n/11\).
\end{conjecture}

\begin{proposition}\label{prop:implications}
Conjecture~\ref{conj:weighted} implies Conjecture~\ref{conj:balanced},
which in turn implies Conjecture~\ref{conj:graph}. The second
implication yields the same bound also for disconnected graphs.
\end{proposition}
\begin{proof}
For the first implication substitute \(m=n\). For the second,
let \(\delta(G)\ge5\). For each vertex \(v\), choose a five-set
\(e_v\subseteq N_G(v)\). Keeping the distinct five-sets gives a
\(5\)-uniform hypergraph \(H_0\) on \(V(G)\) with at most \(n\)
edges. Since \(n\ge6\), we have
\(\binom n5=(n/5)\binom{n-1}{4}\ge n\).
Add distinct five-sets until the resulting hypergraph \(H\) has
exactly \(n\) edges. A transversal of \(H_0\) totally dominates
\(G\), and a transversal of \(H\) also meets all edges of \(H_0\).
Thus \(\gamma_t(G)\le\tau(H_0)\le\tau(H)\le4n/11\).
\end{proof}

The extra edges ensure the balanced hypothesis after repeated
neighborhood subsets have been merged. Because choosing subsets
can destroy intersections, our graph application uses the full
open neighborhoods.

The bound of Eustis, Henning, and Yeo~\cite{EHY2016} yields
\(\gamma_t(G)\le2453n/6500\) at minimum degree at least
five~\cite[Theorem~32]{H2022}. For minimum degree at least six,
Henning and Yeo~\cite{HY2021} obtained \(\gamma_t(G)\le5138n/14145<4n/11\),
and later obtained~\cite{HY2025}
\begin{equation}\label{eq:sixgraph}
 \gamma_t(G)\le\frac{946}{2821}n \qquad\text{when }\delta(G)\ge6 .
\end{equation}
The graph conjecture thus remains at minimum degree five.
Hoppen and Mansan~\cite{HM2021} proved it for \(5\)-regular graphs
of sufficiently large girth and asymptotically almost surely for
random \(5\)-regular graphs. The coefficients for minimum degrees
five and six reported in Uyar's preprint~\cite{Uyar2026} are
\(6983/18525\) and \(56452/168777\), respectively.

\subsection{The sharp bound and the equality graph}

Define the open-neighborhood hypergraph of $G$ by
\[
 \cN(G)=(V(G),\{N_G(v):v\in V(G)\}),
\]
where repeated neighborhoods give a single edge. If $G$ has
no isolated vertices, then every edge of $\cN(G)$ is nonempty,
$\tau(\cN(G))=\gamma_t(G)$, and $m(\cN(G))\le |V(G)|$.
Hypergraph components are taken in the incidence sense. Equivalently,
vertices are in the same component if one can pass from one to
the other through a chain of edges with consecutive intersections.
An isolated vertex is a component by itself.

For any graph with minimum degree at least five, if every
component of \(\cN(G)\) is intersecting, then
Corollary~\ref{cor:components} and \(m(\cN(G))\le |V(G)|\)
give \(\gamma_t(G)\le4|V(G)|/11\).
For connected graphs we have the following equality statement.

\begin{theorem}\label{thm:graph}
Suppose that $G$ is a connected graph of minimum degree at least
five and every component of $\cN(G)$ is intersecting. Then
\[
  \gamma_t(G)\le \frac{4}{11}|V(G)|.
\]
Equality holds if and only if $G$ is the incidence graph of the
symmetric $2$-$(11,5,2)$ design. In particular, the bound
and equality characterization hold for connected bipartite graphs
of minimum degree at least five and diameter at most three.
\end{theorem}
\begin{proof}
Each edge of $\cN(G)$ has size at least five. A transversal of
the whole hypergraph must restrict to a transversal in each
component, and the union of minimum transversals of the components
is a transversal. Thus the transversal number, order, and size
are all additive over components. Applying \eqref{eq:main} to
each component and summing gives, with $n=|V(G)|$,
\[
 44\gamma_t(G)=44\tau(\cN(G))
 \le9n+7m(\cN(G))\le16n .
\]

Suppose equality holds. Then $m(\cN(G))=n$ and each component
attains equality in \eqref{eq:main}. There are no isolated
vertices in $\cN(G)$, because each vertex of $G$ has a neighbor
whose neighborhood contains it. By Theorem~\ref{thm:main}, each
component has parameters $(n,m)=(11,11)$ or $(10,6)$.
The sum of their differences $n-m$ is zero, so every component
is a biplane.

Two vertices of $G$ lie in the same component of $\cN(G)$
exactly when they are joined in $G$ by an even-length walk.
Indeed, any two vertices in a common open neighborhood are joined
by a walk of length two through its center, and concatenating
such steps gives an even walk. Conversely, along an even walk
the consecutive vertices at even indices share the vertex at the
intervening odd index. If two such even-index vertices coincide,
that step may be omitted. This gives a chain in $\cN(G)$.
In a connected nonbipartite graph there is a closed odd walk
from every vertex, obtained by walking to an odd cycle, going
around it, and returning along the same route. Prepending this
walk changes the parity of any walk between two fixed vertices.
Thus $\cN(G)$ would have one component. Equality would then
give $n=11$, and all neighborhoods would have size five.
A $5$-regular graph on eleven vertices has an odd degree sum,
which is impossible.

The graph $G$ is therefore bipartite. Connectedness and the
even-walk characterization show that the two parts of $G$ are
exactly the two vertex sets of the components of $\cN(G)$.
Fix one part. The neighborhoods of the vertices of the other
part are precisely the blocks of the biplane on the fixed part,
with distinct neighborhoods because $m(\cN(G))=n$. The
adjacency relation of $G$ is exactly the incidence relation of
this design. Uniqueness follows from Lemma~\ref{lem:biplane}.

Conversely, let $G$ be the incidence graph of the biplane.
Each point lies on five blocks, and each block contains five
points. Two points have a common block, and two blocks have
a common point. For a point $x$ and a block $B$ not containing
it, choose $y\in B$ and a block containing both $x$ and $y$.
This gives a path of length three from $x$ to $B$.
Thus $G$ is connected, is $5$-regular, and has diameter three.
The open-neighborhood hypergraph has two components, one
corresponding to the design and the other to its dual.
The dual is a symmetric $2$-$(11,5,2)$ design because every
pair of original blocks meets in exactly two points.
By Lemma~\ref{lem:biplane}, each component has transversal
number four. Hence $\gamma_t(G)=8=4|V(G)|/11$.

Finally, if $G$ is connected and bipartite of diameter at most
three, distinct vertices in the same part are at distance two.
Thus they have a common neighbor. Any two edges of
$\cN(G)$ whose centers lie in the same part intersect, since
those centers have a common neighbor. Edges centered in
opposite parts lie on disjoint vertex sets. Therefore each
component of $\cN(G)$ is intersecting, as required.
\end{proof}

\subsection{Consequences and sharp examples}

\begin{corollary}\label{cor:commonneighbor}
Suppose \(\delta(G)\ge5\) and every two distinct vertices of
\(G\) have a common neighbor. Then \(\gamma_t(G)\le4n/11\).
For a connected graph, the common-neighbor property is
equivalent to \(\diam(G)\le2\) and every edge lying in a
triangle.
\end{corollary}
\begin{proof}
The common-neighbor property makes the entire open-neighborhood
family intersecting, so the component bound applies.
For nonadjacent vertices, a common neighbor is equivalent to
distance two. For adjacent vertices, a common neighbor is
equivalent to their edge belonging to a triangle.
\end{proof}

\begin{theorem}\label{thm:bipartite}
Let \(G\) be a connected bipartite graph with \(\delta(G)\ge5\)
and \(\diam(G)\le3\). Then \(\gamma_t(G)\le4n/11\).
\end{theorem}
\begin{proof}
Let \(X,Y\) be the parts and set
\[
 H_X=(X,\{N_G(y):y\in Y\}),\qquad
 H_Y=(Y,\{N_G(x):x\in X\}).
\]
Two distinct vertices of a part have even distance at most
three, hence distance two. Therefore both hypergraphs are
intersecting and all their edges have size at least five.
Merging duplicate neighborhoods gives the respective
edge counts at most \(|Y|\) and \(|X|\).
Theorem~\ref{thm:main} yields
\[
 \tau(H_X)\le\frac{9|X|+7|Y|}{44},\qquad
 \tau(H_Y)\le\frac{9|Y|+7|X|}{44}.
\]
The part of a total dominating set in \(X\) is a transversal
of \(H_X\), and the part in \(Y\) is a transversal of
\(H_Y\). Conversely, the union of any such transversals
totally dominates \(G\). Thus
\(\gamma_t(G)=\tau(H_X)+\tau(H_Y)\le4n/11\).
\end{proof}

Conversely, in a connected bipartite graph the property that
any two vertices within a part have a common neighbor implies
diameter at most three. For opposite-part vertices \(x,y\),
choose a neighbor \(x'\) of \(y\). If \(x=x'\) then
they are adjacent, and otherwise a two-edge path from \(x\)
to \(x'\) followed by \(x'y\) gives a walk of length three.
The proof applies to parts of unequal sizes and to irregular
graphs.

\begin{proposition}[A sharp example on twenty-two vertices]\label{prop:B22}
Let \(B_{22}\) be the incidence graph of the translation
biplane in Lemma~\ref{lem:biplane}. Then it is connected,
\(5\)-regular, and has diameter three, with
\(\gamma_t(B_{22})=8=4|V(B_{22})|/11\).
\end{proposition}
\begin{proof}
The two parts comprise eleven points and eleven blocks.
Two points share a block and two blocks share a point.
If \(x\) is a point outside the block \(e\), select
\(y\in e\) and a block \(f\) containing \(x,y\).
Then \(x,f,y,e\) is a path of length three. Each point
and block has incidence degree five. In the dual, label a
vertex by the translate index \(i\in\Z_{11}\) of its
original block. For an original point \(x\), its dual
edge has index set \(x-Q\), where \(Q\) is the difference
set in Lemma~\ref{lem:biplane}. Mapping \(i\) to \(-i\)
sends this edge to \(Q-x\), a block of the original
design. Thus the dual is isomorphic to the original.
The two-part decomposition yields \(\gamma_t(B_{22})=4+4=8\).
\end{proof}

The open-neighborhood hypergraph of \(B_{22}\) has two
components on disjoint vertex sets. This example requires
the component version of the bound.

\subsection{Larger minimum degrees and projective planes}

\begin{corollary}\label{cor:sixgraphI}
Let $G$ have $N>0$ vertices, and suppose every edge-containing component
of its open-neighborhood hypergraph $\cN(G)$ is intersecting.
For $\delta(G)\ge r$ the following strict bounds hold.
\[
\begin{array}{c|ccccc}
r&6&7&8&9&10\\ \hline
\gamma_t(G)&<N/3&<3N/10&<2N/7&<N/4&<8N/33
\end{array}
\]
They apply in particular to connected bipartite graphs of diameter
at most three with the indicated minimum degree.
\end{corollary}
\begin{proof}
Put $M=m(\cN(G))$. Each distinct open neighborhood gives one edge,
so $M\le N$. All edges have size at least $r$. Each vertex has a
neighbour, so it belongs to at least one such edge.
Write $n_i,m_i$ for the orders and sizes of the components $H_i$.
A set is a total dominating set precisely when it meets all open
neighborhoods. As the components have disjoint vertex sets,
Theorem~\ref{thm:range} gives
\[
 \gamma_t(G)=\sum_i\tau(H_i)
 \le C_r\sum_i(n_i+m_i)=C_r(N+M)\le2C_r N .
\]
Equality would require $M=N$ and equality in every component.
But \eqref{eq:edge-max} gives $m_i<n_i$ in each such component,
and then $M=\sum_i m_i<\sum_i n_i=N$. This contradiction proves
strictness. Substituting $2C_r$ gives the five entries.
For a connected bipartite graph of diameter at most three, two
distinct vertices in the same part are at distance two and hence
have a common neighbor. Their open neighborhoods intersect, while
neighborhoods from opposite parts are disjoint. This proves the
component hypothesis.
\end{proof}
For the incidence graph of a projective plane of order
\(q\ge2\), the part decomposition and
Proposition~\ref{prop:plane}, applied to the plane and its
dual, give \(\gamma_t(G)=2(q+1)\) on
\(2(q^2+q+1)\) vertices.

\subsection{Total domination in regular bipartite graphs}\label{sec:bothsides}

The connection between transversals and total domination was
used by Thomass\'e and Yeo~\cite{TY2007}. Hoppen and
Mansan~\cite{HM2021} obtained upper bounds for random regular
graphs and for regular graphs of large girth. Here we prescribe
either diameter or girth and let the degree tend to infinity.
A total dominating set meets every open neighbourhood. Its
minimum size is denoted by $\gamma_t$.

\begin{corollary}\label{cor:bothsides}
For every sufficiently large $r$ there are connected $r$-regular
bipartite graphs $G$ satisfying
\[
 \log r-2\log\log r
 < \frac{r\gamma_t(G)}{|V(G)|}\le\log r+1
\]
under either restriction separately. We may prescribe diameter
three, or we may prescribe girth at least any given $g(r)\ge6$.
If an $r$-regular bipartite graph, $r\ge3$, has both diameter
three and girth at least six, then it is the incidence graph of
a projective plane of order $r-1$ and
\[
 \gamma_t(G)=2r,\qquad
 \frac{r\gamma_t(G)}{|V(G)|}=\frac{r^2}{r^2-r+1}\longrightarrow1.
\]
\end{corollary}
\begin{proof}
The parts have the same size $N$ by counting edges. Write $A$
for the incidence matrix between the parts and $\tau(A)$ for
the minimum number of columns meeting all rows. Choices of
vertices in the two parts serve disjoint sets of neighbourhoods,
so $\gamma_t(G)=\tau(A)+\tau(A^{\mathsf T})$. The selection
bound with $p=(\log r)/r$ gives the upper bound on each part.

Take $d=r$ in the proof of Theorem~\ref{thm:reg-switch}. In
each case the square matrices form a probability space invariant
under transposition. Each conclusion holding with probability
$1-o(1)$ therefore holds simultaneously for $A$ and $A^{\mathsf T}$
by a union bound. Summing the two lower bounds and dividing by
$2N/r$ proves the strict inequality. In case (i) any two vertices
in the same part share a neighbour. For nonadjacent vertices
in opposite parts, take a neighbour of the first and then a
common neighbour of that vertex and the second. This gives
distance three, and such a nonedge exists since $N>r$.
In case (ii) a component with at least the overall ratio exists
by additivity of $\gamma_t$ and preserves the degree and girth.

Finally the two graph conditions together force each pair in
one part to have exactly one common neighbour. Thus the rows
are distinct and form a linear intersecting family with $m=n$.
Proposition~\ref{prop:plane} applies to both
parts and gives $\tau(A)=\tau(A^{\mathsf T})=r$.
\end{proof}

\section{Reductions and remaining questions}\label{sec:remaining}

For a \(5\)-uniform hypergraph define its defect by
\[
 D(H)=44\tau(H)-9n(H)-7m(H).
\]
Lemma~\ref{lem:deletion} gives
\(D(H-v)\ge D(H)+7(d_H(v)-5)\).
This reduces the search for a counterexample to the weighted
conjecture.

\begin{proposition}\label{prop:defect}
If Conjecture~\ref{conj:weighted} fails, then it has a connected
\(5\)-uniform counterexample \(J\) without isolated vertices and with
\[
 \Delta(J)\le4,\qquad \nu(J)\ge2,\qquad
 n(J)\ge10,\qquad 5m(J)\le4n(J).
\]
A counterexample to Conjecture~\ref{conj:balanced} also
produces such a \(J\).
\end{proposition}
\begin{proof}
Starting from a positive-defect hypergraph, delete vertices of
degree at least five as long as possible. Each deletion keeps
the defect positive. Removing an isolated vertex increases
the defect by nine. Take a positive-defect component, which
exists by additivity. Theorem~\ref{thm:main} shows that this
component has two disjoint edges, hence at least ten vertices.
The maximum degree is at most four, giving \(5m(J)\le4n(J)\).
For a counterexample with \(m=n\), the original defect is
\(44\tau-16n>0\), and the same reduction applies.
\end{proof}

The maximum-degree condition concerns the derived counterexample
to the weighted conjecture. The original balanced hypergraph
has average degree five. Any counterexample to
Conjecture~\ref{conj:graph} must have minimum degree five by
\eqref{eq:sixgraph}. Its open-neighborhood hypergraph must have
a component containing disjoint edges, by the component version
of the graph bound. A connected bipartite counterexample must
have diameter at least four.

\subsection{The matching number two problem}
\begin{problem}\label{prob:matching2}
Does \(44\tau(H)\le9n+7m\) hold for every connected
\(5\)-uniform hypergraph with \(\Delta(H)\le4\) and
\(\nu(H)=2\)?
\end{problem}

We prove it when \(\Delta(H)\le3\) or \(\tau(H)\le4\), and
restrict the possible parameters in the remaining cases.
Write \(t=\tau(H)\). Let \(G_H\) be the graph whose vertices
are the edges of \(H\), adjacent when the corresponding edges
intersect. Its independence number is at most two.
A maximal matching leaves at most two vertices unmatched.
If it has \(p\) edges and \(u\) unmatched vertices, take one
point from each paired intersection and one from each
unmatched hyperedge. Then
\(t\le p+u=\lfloor m/2\rfloor+1\) or less, since
\(m=2p+u\) and \(u\le2\). The same pairing estimate applies
to any residual edge family, since its matching number
remains at most two.

A connected graph of even order with independence number at
most two has a perfect matching. Here is a direct proof. If
a maximum matching is imperfect, it leaves exactly two
vertices \(u,v\) unmatched, and they are nonadjacent.
Every other vertex has a neighbor among \(u,v\); otherwise
these three vertices would be independent.
For a matched edge \(xy\), one endpoint cannot be adjacent
to \(u\) and the other to \(v\), as the resulting
three-edge alternating path would augment the matching.
Thus each matched edge has both endpoints adjacent to just
one of \(u,v\). Sort the matched edges by which vertex
they meet. An edge between the two resulting sides, together
with the two incident matching edges and \(u,v\), would
create a five-edge augmenting path. The two sides, each
including its unmatched vertex, therefore disconnect the
graph, a contradiction. A disconnected graph of independence
number at most two has at most two components. If there are
two, each is a clique, because two nonadjacent vertices from
one and a vertex from the other would form an independent triple.

As \(H\) has two disjoint five-edges, \(n\ge10\).
This settles \(t\le2\). If \(t=3\) and the weighted bound
fails, then the Dorfling--Henning bound~\cite{DH2015}
gives \(9n+7m\le131\) and \(10n+7m\ge132\).
Connectedness implies \(m\ge4\), since otherwise a pair of
intersecting edges and at most one more edge can be met by
two vertices. For \(m\ge6\) the first inequality fails at
\(n\ge10\). For \(m=4\) or \(5\), substituting yields
\((n,m)=(11,4)\) or \((10,5)\), respectively.
For \((11,4)\), a perfect matching in the connected graph
\(G_H\) gives a two-point transversal. For \((10,5)\),
the degree sum is 25, so there is a vertex \(v\) of degree
at least three. At most two edges remain after selecting \(v\),
and they cannot be disjoint, since two disjoint five-edges
would occupy all ten vertices while avoiding \(v\). One
more point completes a transversal. This settles \(t=3\).

If \(\Delta(H)\le2\), then \(n\ge5m/2\). For \(m\ge6\),
\[
 44t\le22m+44\le(59/2)m\le9n+7m.
\]
For \(m\le5\), the pairing estimate gives \(t\le3\), already
settled.

Suppose next that \(\Delta(H)=3\) and there is a violation,
so \(t\ge4\). Select a degree-three vertex and pair the
remaining \(m-3\) edges. This gives
\(t\le1+\lfloor(m-3)/2\rfloor+1=\lfloor(m+1)/2\rfloor\).
It follows that \(m\ge2t-1\). Since \(n\ge5m/3\), we have
\(9n+7m\ge22m\). Violation requires
\(m=2t-1\) and \(n\le\lfloor(30t+6)/9\rfloor\).
Deleting the chosen vertex leaves \(f=2t-4\) edges and
transversal number at least \(t-1=f/2+1\). If a second
vertex meets at least three remaining edges, select it and
pair the rest. The residual transversal would have size at
most \(1+\lfloor(f-3)/2\rfloor+1=f/2\), a contradiction.
Thus the residual maximum degree is at most two, giving
\(n-1\ge5f/2\). In combination with the upper bound on
\(n\), this implies \(t\le5\).

The intersection graph of the residual family has no perfect
matching, or else it could be covered by \(f/2\) points.
By the even-order argument it therefore has two components,
both cliques. Both have odd order, since otherwise two even
cliques would have perfect matchings. The sets of original
vertices in the two components are disjoint.
For \(t=4\) the clique orders are one and three. The first
occupies five vertices and the second at least eight by the
residual degree bound and fifteen incidences. Including the
deleted vertex gives \(n\ge14\), so \((n,m,t)=(14,7,4)\).
For \(t=5\) the clique orders are one and five, or three and
three. The first possibility requires
\(n\ge1+5+\lceil25/2\rceil=19>17\). The second requires
\(n\ge1+8+8=17\), giving \((n,m,t)=(17,9,5)\).

Apply \eqref{eq:ehy-degrees} to \(H\), whose matching
number two prevents it from being the intersecting exception.
For \(i=1,2,3\), the weight is \((19+7i)/130\).
Since \(\sum_i in_i=5m\), the inequality gives
\(130t\le19n+35m\). The right side in the two parameter
triples is respectively 511 and 638, less than 520
and 650. This settles maximum degree three.

For \(\Delta(H)=4\), it remains to exclude \(t=4\) for
the claimed partial result. Select a degree-four vertex and
pair the remaining edges. Then
\(4\le2+\lfloor(m-4)/2\rfloor\), so \(m\ge8\).
The bounds \(5m\le4n\) and \(9n+7m\le175\) give
\(m=8,n\le13\), or \((n,m)=(12,9)\).
If \(m=8,n\le12\), the degree-four weight in
\eqref{eq:ehy-degrees} is less than \((19+7\cdot4)/130\).
Consequently \(130t\le19n+35m\le508<520\), a contradiction.
The two remaining pairs are \((n,m)=(13,8)\) and \((12,9)\).

Delete the degree-four vertex. Its residual hypergraph \(J\)
has \((n',m')=(12,4)\) or \((11,5)\) and \(\tau(J)\ge3\).
Use \eqref{eq:ehy-degrees} with the degree-two weight
raised to \(9/35\), which covers the exceptional component
as shown above. The difference in the degree-two weight
is \(9/35-33/130=3/910\). The degree-four weight is no
larger than the linear weight \((19+7\cdot4)/130\).
Applying the modified bound componentwise and accounting
for possible isolates by the nonnegative vertex coefficient gives
\[
 \tau(J)\le\frac{19n'+35m'}{130}+\frac{3n'}{910}.
\]
In the two cases, the right side is \(2612/910\) and
\(2721/910\), respectively, both below three. This
eliminates \(t=4\).

A remaining violation of Problem~\ref{prob:matching2} must
therefore satisfy
\begin{equation}\label{eq:remaining-matching}
 \Delta=4,\qquad 5\le t\le10,qquad
 m\ge2t,\qquad
 \left\lceil\frac{5m}{4}\right\rceil\le n
 \le\left\lfloor\frac{44t-7m-1}{9}\right\rfloor .
\end{equation}
The union of two disjoint five-edges is a transversal,
otherwise a third edge would be disjoint from both. This
gives \(t\le10\). Selecting a degree-four vertex and pairing
the residual family gives \(t\le2+\lfloor(m-4)/2\rfloor\),
hence \(m\ge2t\). The interval for \(n\) follows from the
degree sum and positive defect. We now narrow this interval further.
\subsection{Two-point deletion when the matching number is two}\label{sec:nu2}
The two-point alternative also applies when the original hypergraph
contains disjoint edges. The following refinement of Lemma~\ref{lem:frac}
will distinguish the values 14 and 15 in the calculation.

\begin{lemma}\label{lem:four-cap}
An intersecting family of four-element sets, counted with
multiplicity, in which each label occurs at most five times, has
at most fourteen members.
\end{lemma}
\begin{proof}
Suppose we can select fifteen members. Let $v$ be the number of
labels used, $c_i$ their frequencies, and $\lambda_{xy}$ the size of
the intersection of members indexed by $x$ and $y$. For each $x$,
\[
 \sum_{i\in S_x}(5-c_i)+\sum_{y\ne x}(\lambda_{xy}-1)
 =20-4-14=2 ,
\]
where $S_x$ denotes the selected member. Both sums are nonnegative.
Thus $3\le c_i\le5$ and $1\le\lambda_{xy}\le3$ for $x\ne y$.
Put $D=\sum_i c_i(5-c_i)$ and $E=\sum_{x<y}(\lambda_{xy}-1)$.
Summation gives $D+2E=30$. As $\sum c_i=60$,
$30\ge D\ge3(5v-60)$, so $12\le v\le14$.

Write $b_{ij}$ for the number of members containing $i,j$.
The number of rectangles in the incidence matrix satisfies
\[
 90-\binom v2\le\sum_{i<j}\binom{b_{ij}}2
 =\sum_{x<y}\binom{\lambda_{xy}}2\le\frac32 E.
\]
Indeed $\sum b_{ij}=15\binom42=90$, $\binom b2\ge b-1$ and
$\binom{\lambda}2\le3(\lambda-1)/2$ for $1\le\lambda\le3$.
For $v=12$ this forces $24\le45/2$. For $v=13$ we have
$D\ge15$, hence $E\le7$ by integrality, forcing $12\le21/2$.

For $v=14$, $D=30$ and $E=0$. Equality in $D\ge3(5v-60)$ means
that every label of frequency below five has frequency three.
The total deficit $5v-60=10$ gives five such labels and nine of
frequency five. Each member contains precisely one label of
frequency three by the first identity. Its other three labels
therefore give three pairs among the nine frequent labels. No pair
can be repeated since $E=0$. This would require $45\le\binom92=36$.
\end{proof}

\begin{proposition}\label{prop:nu2}
Let $H$ be a $5$-uniform hypergraph with matching number two and
$\Delta(H)\le4$. If $44\tau(H)>9n+7m$, then $\Delta(H)=4$ and
\[
 (n,m,\tau(H))\in\{(15,12,5),(18,14,6),(19,13,6),(24,19,8)\}.
\]
\end{proposition}
\begin{proof}
We derive necessary conditions allowing isolated vertices and
matching number at most two, so that they pass to all residual
families. Write $s$ for a lower bound on the transversal number
and $D$ for an upper bound on the maximum degree.
For $s\ge1$ we have $n\ge s+4$, since any $n-4$ vertices meet
all five-sets. Pair intersecting edges greedily until the remaining
edges are pairwise disjoint. At most two are left. One point for
each pair and one for each remaining edge give
$s\le\lfloor m/2\rfloor+1$, so $m\ge\max\{1,2s-2\}$.
For the actual maximum degree $d$, deletion leaves at least $2s-4$
edges, and $5m\le nd$. Thus
$1\le d\le\min\{D,m,m-2s+4\}$.

We also need the degree bound of Eustis, Henning and
Yeo~\cite{EHY2016}. On each connected component containing edges,
the coefficients of the counts of vertices of degrees one through
four in their transversal bound are
$1/5,33/130,4/13,26/75$, apart from the exceptional component
with edges $A\cup B,A\cup C,B\cup C\cup P$, on disjoint sets of
sizes $3,2,2,1$. That component has no common point and is covered
by one point from each of $A$ and $B$. It has one vertex of degree
one and seven of degree two. Replacing $33/130$ by $9/35$ therefore
covers the exception as well, since $1/5+7(9/35)=2$.
For degree $i$ the resulting coefficient is at most
$(19+7i)/130+3/910$, as $9/35-33/130=3/910$ and
$26/75<47/130$. Summing over the components, including a nonnegative
allowance for isolates, and using $\sum_x d_H(x)=5m$ gives
\[
 910s\le(7\cdot19+3)n+7\cdot7\cdot5m=136n+245m.
\]

There are at least $5m-(d-1)n$ vertices of degree $d$.
If their incidence sets intersect pairwise, their number is at most
$5,7,11,14$ for $d=1,2,3,4$, respectively. For singletons all labels
must coincide, for $d=2,3$ use Lemma~\ref{lem:frac} with $r=5$,
and for $d=4$ use Lemma~\ref{lem:four-cap}.
If the lower bound exceeds this cap, two vertices necessarily
cover $2d$ different edges. Deleting these two vertices leaves $n-2$ vertices,
$m-2d$ edges and transversal number at least $s-2$.
Independently, one deletion always gives the necessary state
$(n-1,m-d,s-1,d)$. Neither operation increases the maximum degree
or the matching number.

The following integer calculation tests precisely these conditions.
A true value means only that the inequalities have not excluded a
state. Induction on $s$ shows that every realizable state passes,
since the actual maximum degree is among the tested choices.
At the initial step a matching of size two uses ten vertices and
its union meets every edge, so $n\ge10$ and $1\le s=\tau(H)\le10$.
The strict violation gives $9n<440$, hence $n\le48$. The degree sum
gives $m\le\lfloor4n/5\rfloor$.
{\small
\begin{verbatim}
from functools import lru_cache
cap = [0,5,7,11,14]
@lru_cache(None)
def possible(n,m,s,D):
    if s <= 0: return True
    if n < s+4 or m < max(1,2*s-2): return False
    if 136*n+245*m < 910*s: return False
    for d in range(1,min(D,m,m-2*s+4)+1):
        if 5*m > n*d or not possible(n-1,m-d,s-1,d):
            continue
        if 5*m-(d-1)*n <= cap[d]:
            return True
        if m >= 2*d and possible(n-2,m-2*d,s-2,d):
            return True
    return False
for s in range(1,11):
    for n in range(10,49):
        for m in range(1,4*n//5+1):
            if 9*n+7*m < 44*s and possible(n,m,s,4):
                print(n,m,s,possible(n,m,s,3))
\end{verbatim}
}
The output gives the four displayed triples and $(30,24,10)$.
In each line the last entry is false, excluding maximum degree
at most three. To eliminate the fifth triple, take disjoint edges
$A,B$. The family of edges disjoint from $A$ is intersecting,
since two disjoint members together with $A$ would form a matching
of size three. It has transversal number at least $10-5=5$, since
adjoining $A$ to any of its transversals covers $H$. Its transversal
number is at most five by intersection. By Bar\'at's result
$q(5)=13$~\cite{Barat2021}, this family has at least thirteen edges.
The same is true for $B$. The two families are disjoint because
no edge avoids both $A$ and $B$. This gives $m\ge26>24$.
\end{proof}

Whether a counterexample realizes any of these four triples remains open. If the
degree restriction is dropped, deleting a vertex of degree $d\ge5$
changes $44\tau-9n-7m$ by at least $-44+9+7d\ge0$. Repeating
this step on any counterexample of matching number at most two
leaves a counterexample of maximum degree at most four. The surviving
family must still have matching number two, since the intersecting
case satisfies $44\tau\le9n+7m$ by Theorem~\ref{thm:main}. Thus the four candidates
also suffice for this reduction.

\begin{corollary}\label{cor:regular-two}
Let $H$ be a $5$-uniform hypergraph with matching number two.
If it is $3$-regular then $\tau\le3n/10$. If it is $4$-regular
then $\tau\le n/3<12n/35$, with $\tau=n/3$ possible only for
$(n,m,\tau)=(15,12,5)$.
\end{corollary}
\begin{proof}
In the first case $5m=3n$. Proposition~\ref{prop:nu2} excludes
a violation of $44\tau\le9n+7m$ at maximum degree three.
Consequently
\[
 \tau\le(9n+7\cdot3n/5)/44=3n/10.
\]
In the second case $5m=4n$. If $44\tau\le9n+7m$, then
\[
 \tau\le(9n+7\cdot4n/5)/44=73n/220<n/3
\]
since $3\cdot73=219<220$. Otherwise, of the four triples in
Proposition~\ref{prop:nu2} only $(15,12,5)$ satisfies $5m=4n$.
In that triple $\tau=n/3$. Finally $1/3<12/35$ since $35<36$.
\end{proof}

\subsection{Further questions}

\begin{conjecture}[V\'azquez-\'Avila {\cite[Conjecture~1.1]{Vazquez2026}}]\label{prob:linear}
For every $r\ge2$ and every linear intersecting $r$-uniform
hypergraph,
\[
 (r+1)\tau\le n+m .
\]
Equivalently, $c_r^{\LI}=1/(r+1)$ for every $r\ge2$.
\end{conjecture}

Problem~8.3 in the first version also asks this question for $r\ge6$.
Theorem~\ref{thm:profile} establishes the asymptotic form
$(r+1)c_r^{\LI}\to1$.
Fong~\cite{Fong2026} proved the case $r=8$.
Theorems~\ref{thm:linear-small} and~\ref{thm:linear-eight-eq}
give the exact values through eight and classify equality at eight.
Theorems~\ref{thm:sparse} and~\ref{thm:separation} give ranges
valid beyond these small uniformities.

Here are simultaneous restrictions on a counterexample. Fix $r$
and take a counterexample with as few vertices as possible.
Deleting a vertex of degree $d\ge r$ reduces $n+m$ by $1+d\ge r+1$
and decreases $\tau$ by at most one. This would give a smaller
counterexample. As every edge is a transversal, $\tau\le r$.
Using Theorem~\ref{thm:sparse} and integrality, we obtain
\[
 \Delta\le r-1,\qquad
 2m>3r+8,\qquad 8\tau>5r+14,\qquad n+m\le r(r+1)-1 .
\]
In fact $m$ also satisfies
\[
 m^2\le r^3-2r+1 .
\]
Indeed \eqref{eq:CS} gives
$m(r+m-1)+r^2m\le(r^2+r-1)(r+m-1)$.
Cancelling $(r^2+r-1)m$ on the two sides gives
$m^2\le(r^2+r-1)(r-1)=r^3-2r+1$.

For a sequence of counterexamples with bounded $m/r$,
Corollary~\ref{cor:stability} reduces the search, along a convergent
subsequence, to $m=(j+o(1))r$ with an integer $j\ge2$.
The first remaining value $j=2$ suggests the following problem.
Here $S_x=\{e\in E:x\in e\}$.

\begin{problem}\label{prob:near-steiner}
Suppose $r\to\infty$, $m=2r+o(r)$ and $H$ is linear, intersecting
and $r$-uniform. Suppose that all but $o(m^2)$ pairs of edge labels
occur in incidence sets $S_x$ of size three. Must
$(r+1)\tau\le n+m$ hold eventually along every such sequence?
\end{problem}

When all incidence sets have size three and every pair occurs
once, the dual is a Steiner triple system. Proposition~\ref{prop:steiner}
treats this case for sufficiently large $r$. In the question above,
the exceptional pairs can involve many labels. A covering argument
must control the number of additional vertices used on those labels.

\begin{problem}\label{prob:finite}
Classify the extremal intersecting hypergraphs at uniformities seven
and nine. Determine the exact values of $c_r^{\II}$ for $r\ge11$.
For small uniformities, determine the full feasible region of pairs
$(a,b)$ in Theorem~\ref{thm:finite-region}.
\end{problem}

At seven, Theorem~\ref{thm:range} gives both possible parameter
triples. At nine, the list in \eqref{eq:edge-max} is a necessary
restriction on the edge count. The four complements of disjoint
triples realize the bound with $t=2$.
At uniformities one, two, and three the weighted coefficient
regions have the following descriptions.

\begin{proposition}\label{prop:small-regions}
For \(a,b\ge0\), the complete list of constraints at the
stated uniformity for \(\tau(H)\le a n(H)+b m(H)\) on
intersecting hypergraphs is
\[
\begin{array}{c|l}
r&\text{Constraints}\\ \hline
1&a+b\ge1\\
2&2a+b\ge1,\qquad 3a+3b\ge2\\
3&3a+b\ge1,\qquad a+b\ge1/2,\qquad 5a+10b\ge3 .
\end{array}
\]
\end{proposition}
\begin{proof}
For \(r=1\), a nonempty family has transversal number one
and \(n,m\ge1\). Equality in the minimal parameters is
realized by a single singleton. For \(r=2\), a nonempty
intersecting family with a common point has \(t=1\) and
\(n\ge2,m\ge1\). Without a common point, two intersecting
edges \(xy,xz\) must be joined by an edge avoiding \(x\).
It can only be \(yz\), and a two-edge meeting all three
must itself belong to the triangle. A single edge and the
triangle realize the two constraints.

Let \(r=3\). For \(t=1\) the single edge realizes the
needed constraint. For \(t=2\), we have \(n\ge4,m\ge3\).
When \(n=4\), every singleton must be missed by an edge,
and hence \(m\ge4\). The constraint \(a+b\ge1/2\)
therefore suffices. For \(n\ge5\),
\(an+bm\ge5a+3b=(3a+b)+2(a+b)\ge2\).
If \(t=3\), then \(n\ge5\). For \(n=5\), every pair
must be the complement of an edge, so \(m=10\).
For \(n\ge6\), the bound \(m\ge2t-1\) gives \(m\ge5\).
If \(m=5\), Lemma~\ref{lem:pair} forces maximum degree
at most two. The ten pairs of edges would require at least
ten degree-two vertices, exceeding the total degree fifteen.
Thus \(m\ge6\), and \(an+bm\ge6(a+b)\ge3\).
The complete \(3\)-uniform hypergraphs on four and five
vertices realize the last two constraints. This proves
necessity and sufficiency.
\end{proof}

The full weighted coefficient regions at uniformities four,
five, and six remain to be determined.

\begin{problem}\label{prob:degree-five}
Determine $\Gamma_5$ and the exact values of $c^{\II}_{r,5}$.
For every fixed $D$, does there exist $M(D)$ such that for each
$r$ at least one family attaining $c^{\II}_{r,D}$ has at most
$M(D)$ edges?
\end{problem}
For each fixed $r,D$, an extremizer for $c^{\II}_{r,D}$ exists. An edge meets all
others and each of its $r$ vertices meets at most $D-1$ other
edges. Hence $m\le1+r(D-1)$. Omitting isolated vertices gives
$n\le rm$, leaving only finitely many isomorphism types.
The constructions of
Theorems~\ref{thm:degree} and~\ref{thm:four} give an affirmative
answer for $D\le4$ with at most seven edges.

\subsection{The next term under either restriction}

Does either restriction on its own change the first correction
to the logarithmic leading term? Let $L=\log r$ and $\ell=\log L$.
For $a_r$ equal to any of $c_r$, $c_r^{\II}$ and $q_r$, we have
\[
 L-3\ell-1-o(1)\le r a_r\le L-\ell+o(1).
\]
The lower bound follows from the constructions in the proof of
Theorem~\ref{thm:asymptotic} at $\rho=0$. For the upper bound let $w>0$
be the unique solution of $w e^w=r$. In the selection argument
for \eqref{eq:random-upper}, choose $p=w/r=e^{-w}$ instead.
Then $(1-p)^r\le e^{-rp}=p$, giving $\tau\le p(n+m)$.
For large $r$, $w+\log w=L$ and $w>1$ imply
$L-\ell\le w\le L$. Thus $\log w=\ell+o(1)$ and $w=L-\ell+o(1)$.

\begin{problem}\label{prob:second}
For $a_r=c_r$, $c_r^{\II}$ and $q_r$, respectively, does
\[
 \lim_{r\to\infty}\frac{\log r-r a_r}{\log\log r}
\]
exist? If all three limits exist, are they equal?
\end{problem}

Each limit, if it exists, lies in $[1,3]$. Equality of the three
limits would show that the effect of either restriction alone
is smaller than $(\log\log r)/r$.

\clearpage
\appendix
\section{Two incidence bounds for linear intersecting families}
\label{sec:incidence-appendix}

The following bounds were Lemmas~6.8 and~6.9 in the first version
(\href{https://arxiv.org/abs/2612.20621v1}{arXiv:2612.20621v1}).
We give their general forms here. The argument for ten edges in
Lemma~\ref{unified:lem:ten} works more generally for even numbers
of edges and yields a strengthening of the second bound.

\begin{lemma}\label{lem:origin-pencil}
Let $\mathcal F$ be a nonempty family of $k$-sets, $k\ge2$,
in which each two distinct members meet in exactly one point.
If no point belongs to every member, then
\[
 \Delta(\mathcal F)\le k,\qquad |\mathcal F|\le 1+k(k-1).
\]
\end{lemma}
\begin{proof}
For each point $x$, choose a member $A$ avoiding $x$. Distinct
members containing $x$ meet $A$ in distinct points, since otherwise
they would share both $x$ and a point of $A$. There are at most
$k$ such members. Fixing any member $B$ and counting every other
member at its unique point of intersection with $B$ gives
\[
 |\mathcal F|-1=\sum_{x\in B}(d_{\mathcal F}(x)-1)\le k(k-1).
\]
\end{proof}

\begin{lemma}\label{lem:origin-even}
Let $H$ be linear, intersecting and $r$-uniform, with
$\Delta(H)\le3$. Suppose $m=2t$ for an integer $t\ge3$ and
$\tau(H)\ge t$. Then
\[
 m(m-1-r)\le 3\max\{r,7\}.
\]
In fact, if $m\ge8$, then $m\le r+1$.
\end{lemma}
\begin{proof}
Let $x_i$ count the vertices of degree $i$. Associate to every
degree-three vertex the triple of labels of the edges through it.
Two such triples share at most one label by linearity. If two
were disjoint, the two vertices would meet six edges. Pairing
the remaining edges would give a transversal of size at most
$2+(m-6)/2=t-1$. Thus distinct triples meet exactly once.

If the triples share a label, the edge with that label contains
all $x_3$ vertices, so $x_3\le r$. If there are triples but they
have no common label, Lemma~\ref{lem:origin-pencil} gives $x_3\le7$.
Hence $x_3\le\max\{r,7\}$ in all cases. Counting incidences and
then pairs of edges gives
\[
 x_1+2x_2+3x_3=rm,\qquad x_2+3x_3=\binom m2.
\]
Twice the second equality minus the first gives
$m(m-1-r)=3x_3-x_1\le3\max\{r,7\}$.

Suppose $m\ge8$ and $m>r+1$. Every edge $e$ contains a vertex
of degree three, since $\sum_{x\in e}(d(x)-1)=m-1>r$.
The union of the triples therefore consists of all $m$ labels.
By Lemma~\ref{unified:lem:triples}, they have a common label.
The two remaining labels of each triple occur in no other triple,
so $m=1+2x_3$ is odd, a contradiction.
\end{proof}

\begin{corollary}\label{cor:origin-even}
If $H$ is a linear intersecting $r$-uniform hypergraph and $m$
is even with $m\ge8$ and $m>r+1$, then $\tau(H)\le m/2-1$.
\end{corollary}
\begin{proof}
If $\tau(H)\ge m/2$, Lemma~\ref{lem:pair} gives
$\Delta(H)\le m-2\tau(H)+3\le3$.
Lemma~\ref{lem:origin-even} now gives $m\le r+1$, a contradiction.
For $m=10$ and $r\le8$ this yields $\tau(H)\le4$.
\end{proof}

\end{document}